\documentclass[10pt,twoside]{article}
\usepackage[paperwidth=160mm,paperheight=223.5mm,textwidth=135mm,
  textheight=193mm,top=17.4mm,inner=14mm,headheight=13pt,headsep=11pt]{geometry}
\usepackage[T1]{fontenc}
\usepackage{lmodern,amsmath,amssymb,amsthm}
\usepackage{microtype,booktabs,needspace,fancyhdr,titlesec,tikz}
\usetikzlibrary{arrows.meta}
\usepackage[sort,nocompress]{cite}
\usepackage[unicode,hidelinks,bookmarksnumbered,bookmarksopen,bookmarksopenlevel=0]{hyperref}
\hypersetup{
  pdftitle={Motivic barcodes of complex six-spheres},
  pdfauthor={Ludmil Katzarkov, Kyoung-Seog Lee, Ernesto Lupercio, Laurent Meersseman, Alberto Verjovsky},
  pdfsubject={The Dolbeault cubic, an infinite family with one barcode, and the geometry of punctured six-spheres},
  pdfkeywords={complex six-sphere, Dolbeault algebra, motivic barcode, Oka manifold, taming symplectic form, Hilbert square}}
\titleformat{\section}{\normalfont\centering\bfseries}{\thesection.}{.5em}{}
\titlespacing*{\section}{0pt}{17pt plus 4pt minus 3pt}{9pt plus 1pt minus 2pt}
\newcommand{\division}[1]{\par\addvspace{21pt plus 4pt minus 5pt}%
  {\centering\large\scshape #1\par}\nobreak\vspace{-4pt}\nobreak}
\newcommand{\sub}[1]{\par\addvspace{7pt plus 2pt minus 2pt}\noindent\emph{#1.}\enspace}
\newtheoremstyle{articlethm}{8pt plus 2pt minus 2pt}{8pt plus 2pt minus 2pt}
  {\itshape}{\parindent}{\normalfont\scshape}{.}{.55em}
  {\thmname{#1}\thmnumber{ #2}\thmnote{ \normalfont(#3)}}
\theoremstyle{articlethm}
\newtheorem{principal}{Theorem}

\newtheorem{theorem}{Theorem}
\newtheorem{lemma}[theorem]{Lemma}
\newtheorem{proposition}[theorem]{Proposition}
\newtheorem{corollary}[theorem]{Corollary}
\colorlet{ink}{black}
\colorlet{sea}{black!81}
\colorlet{rust}{black!60}
\colorlet{mist}{black!25}

\newcommand{\C}{\mathbb C}
\newcommand{\Z}{\mathbb Z}
\newcommand{\PP}{\mathbb P}
\newcommand{\LL}{\mathbb L}
\newcommand{\OO}{\mathcal O}
\newcommand{\BB}{\mathcal B}
\newcommand{\HH}{\mathsf H}
\newcommand{\VV}{\mathsf V}
\newcommand{\DD}{\mathsf D}
\newcommand{\ZZ}{\mathsf Z}
\newcommand{\bc}{\mathrm{BC}}
\newcommand{\barc}{\mu_{\mathrm{bar}}}

\newcommand{\dd}{\mathrm d}
\newcommand{\dlog}{\mathrm{dlog}}
\newcommand{\pbar}{\bar\partial}
\newcommand{\logom}{\Omega_X^1(\log W)}
\newcommand{\la}{\longrightarrow}
\newcommand{\dol}{H_{\bar\partial}}
\newcommand{\Sym}{\operatorname{Sym}}

\newcommand{\Bl}{\operatorname{Bl}}
\newcommand{\R}{\mathbb R}
\newcommand{\CP}{\mathbf{CP}}
\newcommand{\RP}{\mathbf{RP}}
\newcommand{\Sq}{\mathsf S^2}
\newcommand{\arr}{\mathcal R}
\newcommand{\mbc}{\mathfrak b}
\newcommand{\baseH}{\mathcal H}
\newcommand{\degreepair}[1]{\mathcal I(#1)}

\title{Motivic barcodes of complex six-spheres}
\author{Ludmil Katzarkov \and Kyoung-Seog Lee \and Ernesto Lupercio \and Laurent Meersseman \and Alberto Verjovsky}
\date{}
\newcommand{\byline}[3][.485\textwidth]{\begin{minipage}[t]{#1}
  \centering\textsc{#2}\par\vspace{3pt}{\fontsize{7.6pt}{8pt}\selectfont\itshape #3\par}
  \end{minipage}}
\newcommand{\contentsentry}[3]{\noindent\hyperref[#1]{\makebox[2.4em][r]{#2}\quad #3\nobreak\hspace{.5em}\dotfill\hspace{.5em}\pageref*{#1}}\par}
\begin{document}
\thispagestyle{empty}
\pdfbookmark[0]{Motivic barcodes of complex six-spheres}{title}
\vspace*{0pt}
\begin{center}
{\LARGE Motivic barcodes of complex six-spheres\par}
\vspace{8pt}
by\par\vspace{7pt}
\byline{Ludmil Katzarkov}{Simons Center for Geometry and Physics\\Stony Brook University\\Stony Brook, NY, USA}\hfill
\byline{Kyoung-Seog Lee}{Pohang University of Science and Technology\\Pohang, Republic of Korea}\par
\vspace{12pt}
\byline[.324\textwidth]{Ernesto Lupercio}{Cinvestav-IPN\\Ciudad de México, México}\hfill
\byline[.324\textwidth]{Laurent Meersseman}{Universit\'e d'Angers\\Angers, France}\hfill
\byline[.324\textwidth]{Alberto Verjovsky}{UNAM\\Cuernavaca, México}
\end{center}
\vspace{4pt}
\begingroup
\linespread{1.00}\fontsize{9}{10.85}\selectfont
\leftskip=.6em \rightskip=.6em
\setlength{\parindent}{1.6em}\setlength{\parskip}{1.5pt}
\setlength{\abovedisplayskip}{5pt}\setlength{\belowdisplayskip}{5pt}
\noindent\textsc{Abstract.}\enspace
We study the complex structures on $S^6$ for which there is a holomorphic map to the Riemann sphere whose general fibre is a two-dimensional complex torus. For every member of the $(3,4,\infty)$ period family we determine the Dolbeault algebra, its first Fr\"olicher differential and the barcode of the double complex of forms.

The Dolbeault algebra has dimension ten, with $h^{1,1}=2$ and $h^{1,2}=1$, and the barcode consists of two dots and eight arrows. The pullback of an area form on the Riemann sphere, though exact, represents a nonzero Dolbeault class. We show that the line it spans in $H^{1,1}$ consists precisely of the classes admitting closed representatives, and that one can recover this line from the multiplication alone. It is the double root of the cubic $\xi^3=0$. The simple root singles out a distinguished complement.

The threefolds of the period family have Kodaira dimension $-\infty$. By varying the multiplicities of two fibres we obtain infinitely many complex six-spheres of Kodaira dimension $1$ with the same Dolbeault algebra, the same differential and the same barcode. No two are stably bimeromorphic. Their classes in the analytic scissors ring are linearly independent even modulo the class of the affine line, and their differences generate a free abelian group of infinite rank in the kernel of the barcode measure.

For any connected compact complex manifold of dimension at least two we show how to recover its barcode from that of its Hilbert square, or from the virtual barcode of its unordered pairs of distinct points. For the six-spheres above the eight arrows give rise to sixty-four on the Hilbert square and forty on the complement of its exceptional divisor. We determine the barcodes of the resulting exotic complex structures on $\mathbf{CP}^3$ and $\mathbf{CP}^6$, and exhibit two nonbiholomorphic complex structures on $\mathbf{CP}^3$ with isomorphic Dolbeault algebras.

Removing a point from any complex six-sphere gives a complex structure on $\R^6$ which no symplectic form tames. The same obstruction occurs on the space of unordered pairs of distinct points, diffeomorphic to $T^*\mathbb{RP}^6$. Moving the omitted point along a local section of the original fibration gives a holomorphic family of pairwise nonbiholomorphic Oka manifolds, trivial to every infinitesimal order.

Finally, for a general line bundle $M$ on a member $X$ of the period family, we show that the entire cohomology of $T_X\otimes M$ consists of a single class in degree two. Its second direct image is a skyscraper sheaf of length one at infinity. Thus the index
\[
  \chi(X,T_X\otimes M)=\frac12\int_X c_3(T_X)=1
\]
is accounted for by the normalisation of a single nonnormal fibre.
\par\endgroup
\newpage

\pdfbookmark[0]{Contents}{contents}
\section*{Contents}
\begingroup
\linespread{1.00}\fontsize{9.4}{11.35}\selectfont
\leftskip=1em \rightskip=1em
\newcommand{\partentry}[2]{\par\addvspace{5pt}\noindent\hyperref[#1]{\textbf{#2}\hfill\pageref*{#1}}\par\nobreak}
\partentry{opening}{Introduction}
\partentry{partone}{I. The barcode and the Dolbeault algebra}
\contentsentry{dictionary}{\ref*{dictionary}.}{Double complexes and barcodes}
\contentsentry{generalSection}{\ref*{generalSection}.}{Zigzags on a complex six-sphere}
\contentsentry{overview}{\ref*{overview}.}{The differentials from bidegree \texorpdfstring{$(0,1)$}{(0,1)}}
\contentsentry{geom}{\ref*{geom}.}{The period family and its circle action}
\contentsentry{degree}{\ref*{degree}.}{Relative logarithmic forms at the cusp}
\contentsentry{period}{\ref*{period}.}{The determinant line}
\contentsentry{irreg}{\ref*{irreg}.}{The cusp divisor and the irregularity}
\contentsentry{middle}{\ref*{middle}.}{The middle Hodge numbers}
\contentsentry{arrows}{\ref*{arrows}.}{The barcode of the period family}
\contentsentry{mult}{\ref*{mult}.}{The Dolbeault algebra and its cubic}
\partentry{parttwo}{II. Punctures and the obstruction to taming}
\contentsentry{punctured}{\ref*{punctured}.}{The punctured six-sphere}
\contentsentry{smooth}{\ref*{smooth}.}{Taming forms near a puncture}
\contentsentry{cp3}{\ref*{cp3}.}{Two complex structures on \texorpdfstring{$\CP^3$}{CP³}}
\contentsentry{compare}{\ref*{compare}.}{Dolbeault algebras and anticanonical systems}
\partentry{partthree}{III. Reconstruction from unordered pairs}
\contentsentry{hilbert}{\ref*{hilbert}.}{The Hilbert square and its exceptional divisor}
\contentsentry{recovery}{\ref*{recovery}.}{Reconstruction by total degree}
\contentsentry{cp6}{\ref*{cp6}.}{A complex structure on \texorpdfstring{$\CP^6$}{CP⁶}}
\contentsentry{five}{\ref*{five}.}{Five entries of the Fr\"olicher sequence}
\contentsentry{countopen}{\ref*{countopen}.}{The virtual barcode of distinct pairs}
\partentry{partfour}{IV. Complex structures with the same barcode}
\contentsentry{cuts}{\ref*{cuts}.}{Fibre classes and Kodaira dimension}
\contentsentry{moving}{\ref*{moving}.}{The fibre through the omitted point}
\partentry{direct}{Appendices}
\contentsentry{direct}{\ref*{direct}.}{Direct images of \texorpdfstring{$\Omega_X^1$}{Ω¹\string_X} and \texorpdfstring{$\Omega_X^2$}{Ω²\string_X}}
\contentsentry{length}{\ref*{length}.}{The twisted tangent bundle at the cusp}
\contentsentry{generic}{\ref*{generic}.}{Twisted Dolbeault cohomology}
\contentsentry{special}{\ref*{special}.}{Specialisations of the barcode at \texorpdfstring{$\tau=\pm1$}{τ = ±1}}
\contentsentry{stable}{\ref*{stable}.}{Cancellation of projective factors}
\contentsentry{spectra}{\ref*{spectra}.}{Small eigenvalues and the first Fr\"olicher differential}
\partentry{inputs}{Bibliographical notes}
\partentry{thanksnote}{Acknowledgments}
\partentry{refs}{References}
\endgroup
\vfill
\begingroup
\footnotesize
\noindent\rule{.38\textwidth}{.35pt}\par
\noindent\emph{2020 Mathematics Subject Classification.} Primary 32Q55. Secondary 53D05, 14C35, 32L10.\par
\noindent\emph{Key words and phrases.} Complex six-sphere, Dolbeault algebra, motivic barcode, Oka manifold, taming symplectic form, Fr\"olicher spectral sequence, Hilbert square.\par
\noindent\emph{Corresponding author.} Ernesto Lupercio.\par
\endgroup
\newpage

\pdfbookmark[0]{Introduction}{intro}
\pdfbookmark[1]{The pullback of an area form}{initial-form}
\phantomsection\label{opening}
\section*{Introduction}

\noindent An area form on the two-sphere has no primitive. If we pull it back to the six-sphere by any smooth map, it has one. Let us see what becomes of the primitive when the map is holomorphic.

The maps we have in mind are the projections
\[
                            f:X\longrightarrow\PP^1
\]
of the $(3,4,\infty)$ period family \cite{AC}. Here $X=X(u)$ is a complex six-sphere, by which we mean a complex threefold diffeomorphic to $S^6$. The fibres of $f$ are two-dimensional complex tori except over $0,1,\infty$. We recall in Section~\ref{geom} how the six-sphere is put together and how the parameter $u$ enters the construction \cite{AC,LMV}.

Let $\omega$ be an area form of integral one on the Riemann sphere and choose a real one-form $\theta$ on $X$ such that $\dd\theta=f^*\omega$. If we write
\[
                 \theta=a+\overline a,\qquad a\ \hbox{of type }(0,1),
\]
then $\pbar a=0$, since $\dd\theta$ is of type $(1,1)$. Now any two primitives differ by a closed one-form and hence, on the six-sphere, by the differential of a function. Their $(0,1)$-parts therefore differ by the $\pbar$ of the same function, so that we have a well-defined class $[a]$ in the Dolbeault group $H^{0,1}(X)$.

It is worth observing that this class cannot vanish. For if $a=\pbar h$ we should have
\[
              f^*\omega=\dd(\pbar h+\partial\overline h)
                    =i\partial\pbar(2\operatorname{Im}h).
\]
The function $2\operatorname{Im}h$ would then be plurisubharmonic, since $f^*\omega$ is semipositive, and hence constant by compactness. But $f^*\omega$ is nonzero wherever $f$ is a submersion.

Let us now differentiate $a$ in the other direction. The operator $\partial$ induces on $\pbar$-cohomology the first differential $d_1$ of the Fr\"olicher spectral sequence. Since $f^*\omega=\partial a+\pbar\overline a$, we obtain
\[
                   H^{0,1}(X)\xrightarrow{\ d_1\ } H^{1,1}(X),\qquad [a]\longmapsto[\partial a]=[f^*\omega].
\]
The class at the head of the arrow is again nonzero. For if $\partial a=-\pbar b$ for some $(1,0)$-form $b$, then $\pbar\partial b=-\partial\pbar b=0$. Thus $\partial b$ would be a holomorphic two-form, and as $X$ has no nonzero such forms (Section~\ref{middle}), $a+b$ would be closed. It would therefore be the differential of a function, contrary to what we have just proved about $a$.

We have thus obtained two nonzero Dolbeault classes from an exact form, one represented by the form itself and the other by the $(0,1)$-part of any of its primitives.

Suppose now that we forget the map $f$, and even the differential $d_1$, retaining only the Dolbeault algebra of $X$. Can we still recognise the line in $H^{1,1}(X)$ which came from the two-sphere?

\newpage
\linespread{1.10}\selectfont

\pdfbookmark[1]{A. The barcode and the cubic}{initial-a}
\section*{The cubic on $H^{1,1}$}

\noindent If $x$ spans the line, we know at any rate that $x^2=0$, for the square of the area form vanishes even before we pull it back.

We shall find in Sections~\ref{middle}--\ref{mult} that $H^{1,1}$ is a plane and that $xy^2\ne0$ whenever $y$ is independent of $x$. Let us see what happens to the cube of $y$ as we vary $y$ along a line parallel to $x$. We have
\[
                            (y+cx)^3=y^3+3cxy^2.
\]
The two terms on the right belong to the same one-dimensional space $H^{3,3}$. Hence there is just one multiple of $x$ which we can add to $y$ to make its cube vanish. With this choice of $y$ we have
\[
                          (s x+t y)^3=3st^2\,xy^2 .
\]
Of the two points of $\PP H^{1,1}$ at which the cubic vanishes, the one we were looking for is therefore the double root. The simple root singles out a complement.

In the lower row of arrows on the left of Figure~1 the image of the first arrow is the kernel of the second. A closed $(1,1)$-form must represent a class in this kernel, and hence differs from a multiple of $f^*\omega$ by the $\pbar$ of a one-form.

\begin{center}
\begin{minipage}{\linewidth}\centering
\begin{tikzpicture}[x=1.12cm,y=.88cm,>=Stealth]
\foreach \offset/\captiontext in {0/{On $\pbar$-cohomology},6.2/{On $\partial$-cohomology}}{
\begin{scope}[xshift=\offset cm]
\foreach \i in {0,...,3}{
 \draw[mist] (0,\i)--(3,\i) (\i,0)--(\i,3);
 \node[font=\scriptsize,color=ink] at (-.31,\i){\i};
 \node[font=\scriptsize,color=ink] at (\i,-.36){\i};}
\foreach \i in {0,3}{\fill[ink](\i,\i) circle (2.4pt);}
\node[font=\small\bfseries,color=ink] at (1.5,3.68){\captiontext};
\node[font=\small] at (3.42,0){$p$};\node[font=\small] at (-.32,3.38){$q$};
\end{scope}}
\foreach \i/\j in {0/1,1/1,1/2,2/2}{
 \draw[sea,line width=1.2pt,->] (\i+.09,\j)--(\i+.91,\j);
 \begin{scope}[xshift=6.2cm]\draw[rust,line width=1.2pt,->] (\j,\i+.09)--(\j,\i+.91);\end{scope}}
\end{tikzpicture}
\parbox{.94\linewidth}{\small\textsc{Figure 1.} On the left $d_1$ pairs off eight of the ten basis vectors. Where arrows meet they use independent vectors. Interchanging $\partial$ and $\pbar$ gives the picture on the right. Only the two dots survive in either picture.}
\end{minipage}
\end{center}

\noindent The two pictures together give the \emph{barcode} $\mbc(X)$. Write $T_{pq}$ for the horizontal arrow from $(p,q)$ together with its conjugate from $(q,p)$, $1$ for the dot at the origin and $\tau$ for translation by $(1,1)$. As usual $h^{p,q}=\dim H^{p,q}$, and the cohomology of the first page $E_1=\bigoplus H^{p,q}$ with respect to $d_1$ is the second page $E_2$.

\begin{principal}[The barcode and the cubic]\label{main}
For every admissible $u$ the threefold $X(u)$ of the $(3,4,\infty)$ family with the standard gluing has barcode
\[
 \boxed{\displaystyle\mbc(X)=1+\tau^3+(1+\tau)(T_{01}+\tau T_{00}).}
\]
We have $h^{1,1}=2$, $h^{1,2}=1$ and $E_2=E_\infty$. The classes $\xi\in H^{1,1}$ admitting a $\dd$-closed representative are precisely those for which $\xi^2=0$. They form the line which occurs twice in the cubic $\xi^3=0$.
\end{principal}

\newpage
\pdfbookmark[1]{An infinite family with one barcode}{initial-many}
\section*{An infinite family with one barcode}

\noindent The fibres of $f$ at $0$ and $1$ have multiplicities three and four. Having recovered from the algebra the line which comes from the base, we might hope to recover these two integers as well. To see how they can escape us, let us look a little more closely at the calculation.

In \cite[Remark~9.21]{AC} the Hodge numbers were expressed in terms of a single undetermined integer, with $h^{1,1}=1+h^{1,2}$. The difference of one is accounted for by the very line we have been discussing. Indeed, multiplication by $[a]$ carries $H^{1,1}$ onto $H^{1,2}$ and kills just this line.

Let us choose a generator of $H^{0,1}=H^1(X,\OO_X)$ in terms of the fibre $W$ at infinity. The bundle $\OO_X(W)$, like every complex line bundle on $S^6$, is smoothly trivial and hence, by the exponential sequence, has a unique logarithm
\[
                \alpha\in H^1(X,\OO_X),\qquad \exp(2\pi i\alpha)=\OO_X(W).
\]
Since its canonical section has zeros, the bundle cannot be holomorphically trivial. Thus $\alpha$ is a nonzero multiple of $[a]$. Taking $x=d_1\alpha$, we obtain
\[
    0\longrightarrow\C x\longrightarrow H^{1,1}
       \xrightarrow{\ \alpha\smile\,} H^{1,2}\longrightarrow0,
                   \qquad \dim H^{1,2}=1 .
\]

On each smooth fibre $T$ multiplication by $\alpha$ amounts to taking the exterior product with a nonzero vector in the plane $H^1(T,\OO_T)$. To follow this operation across $W$ we allow one-forms with logarithmic poles there. The residue sequence accounts for the kernel $\C x$.

Among the translations of the tori there is a circle which acts on the whole threefold. On each torus the invariant differentials which annihilate its generator form a line. In finding the degree of the line bundle they give on the ordinary projective line, we have to take account of both multiplicities. The degree turns out to be $-1$.

The same calculation applies to the other sphere gluings of Section~\ref{geom} and to the spheres of Engel and Viaclovsky \cite{Engel,Via}. In Viaclovsky's construction we can vary both multiplicities without changing this degree, and hence without changing a single arrow of Figure~1 or a single product in the algebra.

The canonical bundle is more sensitive. When the multiplicities are changed from $(3,4)$ to $(21,32)$ the Kodaira dimension rises from $-\infty$ to $1$. Keep the second multiplicity equal to $32$ and let the first be $3r$, with $r$ odd and $r\ge7$. For the resulting sphere $X_r$ and every positive multiple $m$ of $96r$ we have
\[
                  h^0(X_r,K_{X_r}^m)=1+m\left(\frac5{96}-\frac1{3r}\right).
\]
All these spheres have Kodaira dimension one. Yet, given any finite number of them, we need only take a common multiple for $m$ to distinguish them all by a single plurigenus.

No two become bimeromorphic on taking products with projective spaces. Their classes in the analytic scissors ring are linearly independent even modulo the class of the affine line (Theorem~\ref{infinite}). Thus the differences $[X_r]-[X_7]$ generate a subgroup of infinite rank in the kernel of the barcode measure.

\newpage
\linespread{1.12}\selectfont
\pdfbookmark[1]{B. Unordered pairs}{initial-b}
\section*{Unordered pairs}

\noindent From the Hilbert square of a complex six-sphere one can recover the sphere up to biholomorphism \cite[Theorem~3.1]{LXX}. It follows that the spheres $X_r$ have pairwise distinct Hilbert squares. We shall see that once again the barcodes are all the same.

Let $M$ be a connected compact complex manifold of dimension at least two. To form its Hilbert square we begin with the unordered pairs of distinct points
\[
       V_M=\{\{x,y\}:x,y\in M,\ x\ne y\}.
\]
As the two points approach one another in a coordinate ball we keep track of the direction $[x-y]$. If both tend to $a$ and the direction has a limit, we obtain a line in $T_aM$, for a change of coordinates acts on the limiting direction by its derivative at $a$. The space obtained by adjoining $\PP(T_M)$ to $V_M$ in this way is the \emph{Hilbert square} $M^{[2]}$.

The barcode of a compact complex manifold is finite, though it may contain longer strings of arrows pointing alternately forwards and backwards, which we call zigzags. On an open manifold the Dolbeault groups need no longer be finite-dimensional.

We can nevertheless assign a finite invariant to $V_M$ by subtraction. In the analytic scissors ring of \cite{KLLM} we have $[V_M]=[M^{[2]}]-[\PP(T_M)]$. Applying the motivic measure $\barc$ of Section~\ref{dictionary} gives the \emph{virtual barcode}
\[
         \barc([V_M])=\mbc(M^{[2]})-\mbc(\PP(T_M)).
\]
Thus for $M=X$ we have subtracted the very barcode we wish to recover, once in its original position and twice translated along the diagonal.

\begin{principal}[Reconstruction from pairs]\label{hilb}
Let $M$ be a connected compact complex manifold of dimension $n\ge2$. Then
\begin{align}
 \mbc(M^{[2]})&=\Sq\mbc(M)+(\tau+\cdots+\tau^{n-1})\mbc(M),\label{eq:hilb}\\
 \barc([V_M])&=\Sq\big(\mbc(M)-1\big).\label{eq:conf}
\end{align}
Either left hand side determines $n$ and $\mbc(M)$ with all its multiplicities.
\end{principal}

\noindent Here $\Sq$ is the symmetric square with the usual signs for forms. Interchange of the factors introduces a minus sign when both have odd total degree.

The formulae follow from Stelzig's blow-up formula \cite{StBl} and descent under interchange of the two points. To read \eqref{eq:hilb} backwards we need only notice that on pairing with $1$ each class reappears in its original bidegree. We can therefore begin in degree zero and work upwards.

In \eqref{eq:conf} the very class with which we began the induction has disappeared. But we still have the volume class, and pairing with it raises both indices by $n$. We can therefore start at the other end. In Section~\ref{countopen} we recover in this way the eight arrows of Figure~1 from the forty on $V_X$.

\newpage
\pdfbookmark[1]{C. The obstruction to taming on R⁶}{initial-c}
\section*{The obstruction to taming on $\R^6$}

\noindent Let us fix one of the two points, say $p$, and allow the other to vary. For any complex six-sphere $X$ this gives a holomorphic embedding
\[
        U_p=X\setminus\{p\}\longrightarrow V=V_X,\qquad x\longmapsto\{p,x\}.
\]
By stereographic projection $U_p$ is diffeomorphic to $\R^6$. We can see at once that it cannot be biholomorphic to $\C^3$, for every holomorphic function on $U_p$ extends across $p$ by Hartogs' theorem and hence is constant.

There is a further distinction. The usual symplectic form on $\C^3$ induces a positive area form on each complex line. On the very same smooth manifold, with the complex structure of $U_p$, no symplectic form has this property. We say that a symplectic form $\omega$ \emph{tames} a complex structure $J$ if
\[
                       \omega(v,Jv)>0\qquad(v\ne0).
\]

For the sphere with which we began, choose a smooth torus fibre $F$ missing $p$. A taming form would give $\int_F\omega^2>0$. But on $\R^6$ the form $\omega$ is exact, and hence the integral vanishes.

For an arbitrary complex six-sphere we could argue in just the same way, integrating $\omega^3$ over $X$ itself, if only the form were defined at $p$. On cutting out a small ball about $p$ we are left in Stokes' formula with a boundary integral which we have no reason to suppose tends to zero as the ball shrinks.

We shall avoid taking a limit by changing the form inside the ball. The local assertion is closely related to the point blow-up theorem of Angella and Otiman \cite[Proposition~4.7]{AO}.

\begin{principal}[Taming forms on punctured manifolds]\label{untamed}
Let $p$ be a point of a complex manifold $M$ of complex dimension at least two. Given a taming symplectic form on $M\setminus\{p\}$ and any neighbourhood $B$ of $p$, there is a taming symplectic form on $M$ which agrees with the given form outside $B$.

For any complex six-sphere $X$, the induced complex structures on
\[
                U_p\cong_{\rm diff}\R^6,\qquad V\cong_{\rm diff}T^*\RP^6
\]
admit no taming symplectic form.
\end{principal}

\noindent Indeed, a taming form on $V$ would restrict to one on $U_p$, and on filling in $p$ we should have one on $X$. Its cube would be an exact volume form on a compact manifold. To see where $\RP^6$ enters, join the two points of the round sphere by a chord. Its direction gives a point of $\RP^6$ and its midpoint determines the cotangent vector (Section~\ref{smooth}).

\newpage
\linespread{1.10}\selectfont
\pdfbookmark[1]{The blow-up and the Hilbert square}{initial-table}
\section*{The blow-up and the Hilbert square}

\noindent If we let $x$ tend to $p$ in the pair $\{p,x\}$, we must specify a direction at $p$ to obtain a limit in $H=X^{[2]}$. In coordinates centred at $p$ the closure of the graph of $x\mapsto[x]$ is the blow-up at the origin. Thus the closure of $U=U_p$ in $H$ is $Y=\Bl_p X$.

We have indicated in the diagram the underlying smooth manifolds \cite{Planes,LXX} and what must be added to each of the open manifolds to compactify it.

\begin{center}
\begin{minipage}{\linewidth}\centering
\begin{tikzpicture}[>=Stealth]
\node at (0,1.88) [text=ink] {$Y\ \cong_{\rm diff}\ \CP^3$};
\node at (7.4,1.88) [text=ink] {$H\ \cong_{\rm diff}\ \CP^6$};
\node at (0,0) [text=ink] {$U\ \cong_{\rm diff}\ \R^6$};
\node at (7.4,0) [text=ink] {$V\ \cong_{\rm diff}\ T^*\RP^6$};
\draw[{Hooks[right]}-Stealth,sea,thick] (1.62,1.88)--(5.51,1.88);
\draw[{Hooks[right]}-Stealth,sea,thick] (1.62,0)--(5.51,0) node[midway,below,font=\small]{$x\mapsto\{p,x\}$};
\draw[{Hooks[right]}-Stealth,sea,thick] (0,.39)--(0,1.48) node[right,midway,font=\small]{$+\ \PP^2$};
\draw[{Hooks[right]}-Stealth,sea,thick] (7.4,.39)--(7.4,1.48) node[right,midway,font=\small]{$+\ \PP(T_X)$};
\end{tikzpicture}
\end{minipage}
\end{center}

\noindent The bottom row also gives a relation in the scissors ring. If from $V$ we remove the pairs $\{p,x\}$ and put back the pairs $\{x,x\}$ for $x\in U$, we exchange one copy of $U$ for another. Hence $[V]=[\Sym^2 U]$.

By restriction, Theorem~\ref{untamed} excludes a taming form on either $Y$ or $H$ \cite{Planes,LXX}. For the period threefold there is a second way to obtain a complex structure on $\CP^3$. We blow up the fixed curve of the circle action of \cite{LMV} and divide by the involution induced by $-1$ in the circle \cite{LLZ}. Let $Z$ be the quotient.

\begin{center}
\begin{minipage}{\linewidth}\centering\small
\renewcommand{\arraystretch}{1.1}
\begin{tabular}{@{}llrr@{}}
\toprule
Smooth manifold & Complex manifold & Dots & Arrows\\
\midrule
$S^6$ & Period threefold $X$ &2&8\\
$\R^6$ & Punctured sphere $U$ &1&8\\
$\CP^3$ & Point blow-up $Y$ &4&8\\
$\CP^3$ & Fixed-curve quotient $Z$ &4&8\\
$T^*\RP^6$ & Unordered pairs $V$ &1&40\\
$\CP^6$ & Hilbert square $H$ &7&64\\
\bottomrule
\end{tabular}
\par\smallskip
\parbox{.93\linewidth}{\small\textsc{Table 1.} The six manifolds associated with the period threefold. We count an arrow and its conjugate separately. The entries for $U$ and $V$ are virtual. None of the six complex structures admits a taming form.}
\end{minipage}
\end{center}

\noindent The agreement of the two entries for $\CP^3$ extends to the Dolbeault algebras. The squares of the anticanonical bundles distinguish the manifolds, for $K_Z^{-2}$ has two independent sections and $K_Y^{-2}$ at most one (Section~\ref{compare}).

On removing the exceptional plane from $Y$ we regain both sections of $K_X^{-2}$. Their ratio gives back $f$ on $U_p$, the three exceptional fibres fixing the coordinate on the base. Just one fibre is noncompact, so that $U_p$ determines $f(p)$.

Moving $p$ along a local section thus gives a family of pairwise nonbiholomorphic Oka manifolds \cite{DGKX}. Over every infinitesimal neighbourhood of a point of the base the family is a product (Theorem~\ref{pencil}).

\newpage
\linespread{1.12}\selectfont
\pdfbookmark[1]{D. The singular fibre and the index of T\string_X}{initial-d}
\section*{The singular fibre and the index of $T_X$}

\noindent In the calculation with which we began we could have replaced the area form on the Riemann sphere by a smooth two-form of integral one supported in a small disc about any point we pleased. Indeed, integration identifies $H^{1,1}(\PP^1)$ with $\C$, so that the difference of the two forms is the $\pbar$ of a one-form. Our class in $H^{1,1}(X)$ thus has a representative supported in any prescribed neighbourhood of any fibre of $f$.

There is another class for which the choice of fibre is forced.

The smooth fibres of $f$ are tori and the two reduced surfaces underlying the multiple fibres have finite unramified covers by tori. All have Euler characteristic zero. Thus the entire Euler characteristic of $S^6$ comes from the fibre $W$ at infinity.

Much the same is true of the holomorphic Euler characteristic of the tangent bundle. Since the first two Chern classes vanish on $S^6$, Hirzebruch--Riemann--Roch gives, for any holomorphic line bundle $M$,
\[
                   \chi(X,T_X\otimes M)=\tfrac12\int_X c_3(T_X)=1 .
\]
For general $M$ this integer counts a single cohomology class in degree two, which we can trace to the normalisation of $W$.

To describe the twists let us use once more the logarithm $\alpha$ of $\OO_X(W)$. The bundles $M_t=\exp(2\pi i\,t\alpha)$, $t\in\C$, exhaust $\operatorname{Pic}(X)$. Write $\C_\infty$ for a copy of $\C$ supported at $\infty$ and killed by a local parameter.

\begin{principal}[Direct images of the twisted tangent bundle]\label{cuspnumber}
Let $X=X(u)$ be any member of the $(3,4,\infty)$ family of Theorem~\ref{main} with the standard gluing. Outside a locally finite set of $t\in\C$, and for every real $t\notin\tfrac1{12}\Z$, we have
\[
         R^j f_*(T_X\otimes M_t)\simeq
         \begin{cases}
           \C_\infty & j=2,\\
           0 & j\ne2.
         \end{cases}
\]
In particular $H^2(X,T_X\otimes M_t)$ is one-dimensional and all the other cohomology groups vanish.
\end{principal}

\noindent Campana, Demailly and Peternell concluded that every meromorphic function on a complex six-sphere is constant \cite[Corollary~2.2]{CDP98}, \cite[Corollary~2.3]{CDP20}. Here $f$ itself supplies a nonconstant one. The difficulty occurs on the nonnormal fibre $W$, where a differential inherited from $X$ becomes torsion. Passing to differentials modulo torsion loses precisely the section we need.

The nonvanishing of $R^2 f_*(T_X\otimes M)$ for every $M$ and of $H^2(X,T_X\otimes M)$ for general $M$ was proved in \cite[Theorem~10.5]{AC}. Lupercio, Meersseman and Verjovsky showed that $H^2$ is nonzero for \emph{every} $M$ and that for general $M$ its dimension is the length of a cyclic module at $\infty$ \cite[Proposition~8.6 and Corollary~8.7]{LMV}. A cyclic torsion module may have any positive length. In Appendices~\ref{length} and~\ref{generic} we show why this one has length one.

\clearpage

\linespread{1.10}\selectfont
\pdfbookmark[0]{I. The barcode and the Dolbeault algebra}{part-one}
\phantomsection\label{partone}
\division{I. The barcode and the Dolbeault algebra}

\section{Double complexes and barcodes}\label{dictionary}
\noindent In Figure~1 the calculation ended when we had taken cohomology twice. To see how a further differential can arise, consider a class in the kernel of the first differential and choose a representative $a$. We have
\[
              \pbar a=0,\qquad \partial a=-\pbar b
\]
for some $b$, so that our first attempt to complete the given form to a closed one leaves us with $\dd(a+b)=\partial b$. It is the term $\partial b$ which gives rise to the second differential.

Let $\mathcal A_M^{p,q}$ be the space of smooth complex-valued $(p,q)$-forms on a compact complex manifold $M$. If we draw $\partial$ to the right and $\pbar$ upwards, taking cohomology first up the columns gives the Fr\"olicher spectral sequence
\[
 E_1^{p,q}(M)=H^q(M,\Omega_M^p),\qquad
 d_r^{p,q}:E_r^{p,q}\longrightarrow E_r^{p+r,q-r+1}.
\]
We write $h^{p,q}(M)=\dim E_1^{p,q}(M)$. In the example above the class of $\partial b$ on the second page is $d_2[a]$, and its bidegree differs from that of $a$ by $(2,-1)$, as the formula predicts. Beginning with the rows gives the conjugate spectral sequence. We call a morphism of double complexes an \emph{$E_1$-equivalence} if it induces isomorphisms on both first pages.

\sub{Squares and zigzags}By the decomposition theorem of Stelzig \cite{St}, every bounded double complex over $\C$ is a direct sum of squares and zigzags. A square has a generator $a$ and three further basis vectors $\partial a,\pbar a,\partial\pbar a$. In a zigzag there is one basis vector at each vertex of a path along which the arrows point alternately forwards and backwards. Here are four examples.

\begin{center}
\begin{minipage}{\linewidth}\centering
\begin{tikzpicture}[>=Stealth,x=1.03cm,y=.73cm]
\foreach \x/\y in {0/0,2.35/0,3.35/0,5.25/0,5.25/1,7.55/1,8.55/1,8.55/0,9.55/0}
 \fill[ink] (\x,\y) circle (2.2pt);
\draw[->,sea,thick] (2.45,0)--(3.24,0);
\draw[->,rust,thick] (5.25,.12)--(5.25,.86);
\draw[->,sea,thick] (7.65,1)--(8.44,1);
\draw[->,rust,thick] (8.55,.12)--(8.55,.86);
\draw[->,sea,thick] (8.65,0)--(9.44,0);
\foreach \x/\name in {0/{\tau},2.85/{\HH_{01}},5.25/{\VV_{10}},8.55/{\ZZ_2(0,2)}}{
 \node[below,font=\small] at (\x,-.14){$\name$};}
\end{tikzpicture}
\end{minipage}
\end{center}
\noindent A zigzag consisting of a single vertex is called a \emph{dot}. The dot at $(0,0)$ is the unit for tensor product, while tensoring with the Tate dot $\tau$ at $(1,1)$ raises both indices by one. We write $\HH_{pq}$ and $\VV_{pq}$ for the horizontal and vertical arrows issuing from $(p,q)$. As complex conjugation interchanges the axes, the arrows on $M$ occur in pairs
\[
                       T_{pq}=\HH_{pq}+\VV_{qp}.
\]

In the last path put $a$ at the upper left and $b$ at the lower middle vertex, choosing the sign of $b$ as in our opening calculation. Taking cohomology up the columns cancels the two middle vertices, so that no horizontal arrow remains on the first page. On the second page, however, $d_2$ carries $[a]$ at $(0,2)$ to $[\partial b]$ at $(2,1)$. In general the path $\ZZ_r(p,q)$ starts at $(p,q)$ and proceeds alternately to the right and downwards, ending with a step to the right. Its $2r$ vertices account for one unit of rank of $d_r^{p,q}$, and its transpose does the same for the row spectral sequence. A zigzag with an odd number of vertices contributes one class to de Rham cohomology.

\sub{The barcode ring}A square disappears whichever way we take cohomology first, whereas every zigzag contributes at least one endpoint to one of the two first pages. As both pages are finite-dimensional for $M$, only finitely many zigzags remain when we discard the squares. Their shapes, positions and multiplicities constitute the \emph{barcode} $\mbc(M)$, which is preserved by $E_1$-equivalences \cite{St}.

To add two barcodes we superpose the pictures, adding the multiplicities wherever the same zigzag occurs in both. To multiply them we take the tensor product of the double complexes with the signs of total degree, decompose it and discard the squares. This operation is well defined, for by the K\"unneth formula on the two first pages the tensor product of a square with any double complex is again a sum of squares. On allowing formal differences we obtain the split Grothendieck ring of finite-dimensional first-quadrant double complexes modulo squares, with the zigzags as an additive basis.

For example, the powers of the hyperplane class give
\[
                       D_n:=\mbc(\PP^n)=1+\tau+\cdots+\tau^n .
\]
If we remove the hyperplane at infinity, subtraction gives $D_n-D_{n-1}=\tau^n$. In particular, on removing a point from the projective line we are left with the top dot, although the constant functions are still there and have acquired a great many companions.

What we have computed by subtraction is a \emph{virtual} barcode. Write $[S]$ for the class of a space in the analytic scissors ring of \cite{KLLM}, in which the defining relation for a closed subspace $Z$ is $[S]=[Z]+[S\setminus Z]$. The motivic measure $\barc$ of \cite[Theorems B and C]{KLLM} sends a compact complex manifold $M$ to $\mbc(M)$ and $\LL=[\C]$ to $\tau$. Its value $\barc([S])$ may have negative coefficients. In Section~\ref{punctured} we shall compare it with ordinary cohomology on a punctured sphere.

The word \emph{space} here requires some qualification. We work in the definable analytic category of \cite{KLLM}, with a fixed o-minimal expansion of $\R_{\rm an}$, and for the open sets of the introduction we specify the structure by giving a compactification. Thus the structure on $U=X\setminus\{p\}$ comes from $X$, and those on $\Sym^2 U$ and $V=V_X$ from $\Sym^2 X$. On $V$ the Hilbert--Chow map identifies this structure with the one induced by $H=X^{[2]}$, and we adopt the same convention for $V_M$.

\section{Zigzags on a complex six-sphere}\label{generalSection}
\noindent Let us give $S^6$ any complex structure and denote the resulting threefold by $X$. The constant function $1$ and a volume form of integral one split off as dots, the two retractions being evaluation at a point and integration. We shall determine the possible shapes and positions of the zigzags which lie between them.

Observe first that $X$ carries no nonzero holomorphic three-form. Indeed, such a form $\theta$ would be closed and hence exact, since $H^3(X,\C)=0$, so that by Stokes' theorem
\[
                       \int_X\theta\wedge\overline\theta=0 .
\]
As the integrand is a nonnegative density up to a constant of modulus one, it follows that $\theta=0$.

We have therefore, by Serre duality, $h^{0,3}=h^{3,0}=0$, and since $H^2(X,\Z)=0$ the Hirzebruch--Riemann--Roch formula gives
\[
        1-h^{0,1}+h^{0,2}=\chi(\OO_X)=\tfrac1{24}\int_X c_1c_2=0.
\]
In particular $h^{0,1}\geq1$, whereas $H^1_{\rm dR}(X)=0$. The irregularity $h^{0,1}$ has a second interpretation as the dimension of the space of holomorphic line bundles, for the exponential sequence identifies $\operatorname{Pic}(X)$ with $H^1(X,\OO_X)$ in view of the vanishing of $H^1$ and $H^2$ with integral coefficients.

Every complex six-sphere therefore has a nonzero Dolbeault class of type $(0,1)$, though none can survive to the last page. To see how such classes disappear we recall the restrictions on the Fr\"olicher spectral sequence \cite{Uga,Ang} and express them in terms of zigzags. For the original period example Popovici and Ugarte \cite[Theorem~1.4 and Remark~4.4]{PU} already deduce degeneration at $E_2$ and the relation $h^{1,1}=1+h^{1,2}$. We write $h_{\bc}^{p,q}$ for the dimension of the Bott--Chern group $(\ker\partial\cap\ker\pbar)/\operatorname{im}(\partial\pbar)$ in bidegree $(p,q)$ \cite{McH}.

\needspace{16\baselineskip}
\begin{theorem}\label{general}
For any complex six-sphere $X$, the Fr\"olicher spectral sequence degenerates by $E_3$. The Dolbeault numbers and $h_{\bc}^{2,1}$ determine $\mbc(X)$. Apart from the dots at $(0,0)$ and $(3,3)$, the only possible summands are listed below. Each row gives the common multiplicity of two column zigzags $\ZZ_r(p,q)$ and their two transposes.
\end{theorem}
\begin{center}
\begin{minipage}{\linewidth}\centering
\renewcommand{\arraystretch}{1.15}
\begin{tabular}{@{}c c c c l@{}}
\toprule
Page $r$ & Source & Dual source & Rank & Formula\\
\midrule
$1$&$(0,1)$&$(2,2)$&$a$&$h^{0,1}-u$\\
$1$&$(1,0)$&$(1,3)$&$b$&$h^{1,0}$\\
$1$&$(0,2)$&$(2,1)$&$c$&$h^{0,2}-v$\\
$1$&$(1,1)$&$(1,2)$&$d$&$h^{1,1}-a$\\
\midrule
$2$&$(0,1)$&$(1,3)$&$u$&$h^{2,0}-h^{1,0}$\\
$2$&$(0,2)$&$(1,2)$&$v$&$h_{\bc}^{2,1}-h^{2,1}$\\
\bottomrule
\end{tabular}
\end{minipage}
\end{center}
\begin{proof}
Of the two possible differentials on the third page, that from $(0,2)$ to $(3,0)$ has zero target and that from $(0,3)$ to $(3,1)$ has zero source. The higher differentials vanish for dimensional reasons. As the unit and the top dot account for the whole de Rham cohomology, there can be no further odd zigzags.

Integration pairs complementary bidegrees perfectly on $E_1$, and the product rule makes the differentials adjoint up to sign, so that the pairing remains perfect on each successive page. In particular $d_r$ has the same rank at $(p,q)$ and at $(3-p-r,2-q+r)$. Thus, for example, the arrow from $(0,1)$ to $(1,1)$ is paired with the arrow from $(2,2)$ to $(3,2)$. On omitting the zero groups and the two permanent dots we are left with the six pairs in the table. Counting the endpoints of the column zigzags gives
\[
\begin{aligned}
 h^{0,1}&=a+u,& h^{1,0}&=b,& h^{2,0}&=b+u,\\
 h^{0,2}&=c+v,& h^{1,1}&=a+d,& h^{2,1}&=c+d+v .
\end{aligned}
\]
These equations give $c+v$ but leave us unable to separate $c$ and $v$, for on the first page we see only the endpoints of a column zigzag. In Bott--Chern cohomology, on the other hand, each vertex with no outgoing arrow contributes one class, since $\partial\pbar$ vanishes on a zigzag and squares contribute nothing. At $(2,1)$ the single arrows contribute $c+d$, while the path $(0,2)\to(1,2)\leftarrow(1,1)\to(2,1)$ and its transpose each contribute $v$. Hence $h_{\bc}^{2,1}=c+d+2v$.
\end{proof}

\section{The differentials from bidegree \texorpdfstring{$(0,1)$}{(0,1)}}\label{overview}
\noindent Suppose we are given a $\pbar$-closed form $\alpha$ of type $(0,1)$. To make it into a closed one-form by adding a form $\beta$ of type $(1,0)$ we have to solve the two equations
\[
                  \partial\alpha=-\pbar\beta,\qquad \partial\beta=0 .
\]
The obstruction to solving the first is $d_1[\alpha]$. If it vanishes we are free to change the solution by a holomorphic one-form, so that the obstruction to solving the second is represented by $\partial\beta$ modulo $\partial$ of holomorphic one-forms. This is precisely $d_2[\alpha]$. Since no differential enters $(0,1)$ and no class in this bidegree can survive, as $b_1=0$, we have
\[
       \operatorname{rk} d_1^{0,1}+\operatorname{rk}d_2^{0,1}
                   =h^{0,1}=1+h^{0,2}.
\]
In the notation of the table this says that $a+u=1+c+v$. The letters $u,v$ there denote ranks and have no connection with the geometric parameters which we shall use below.

For a member $X=X(u)$ of the period family the first obstruction already suffices \cite[Corollary~9.22]{AC}. We shall be concerned with its value on one particular class.

Let $W$ be the fibre over infinity. As the canonical section of $\OO_X(W)$ has zeros, the bundle is nontrivial on the compact manifold $X$ and, by the exponential sequence, has a unique logarithm
\[
           \alpha\in H^1(X,\OO_X),\qquad \exp(2\pi i\alpha)=\OO_X(W).
\]
The class $d_1\alpha$ determines a line in $H^{1,1}$, and we shall see that cup product with $\alpha$ kills this line and maps the quotient isomorphically onto $H^{1,2}$. In particular we shall obtain the value of $h^{1,2}$ predicted in \cite[Remark~1.3]{AC}.

To compute with $\alpha$ we shall need to follow the invariant one-forms on the tori all the way to the singular fibre. Let us first see what happens to the tori themselves.

\section{The period family and its circle action}\label{geom}
\noindent If we could choose an origin in each fibre, the choice varying continuously over the whole base, we should have a section of $S^6\to S^2$. The identity of $H_2(S^2,\Z)$ would then factor through zero.

Over the sphere with three points removed, the family of \cite{AC,LMV} does have a zero section, though we shall lose it as we fill in two of the punctures. Translations, however, make sense independently of the choice of origin, and one circle of translations survives all three fillings. It is by dividing out this circle that Lupercio, Meersseman and Verjovsky recognise the sphere. We shall use the same circle to pick out a line of holomorphic differentials.

\sub{The period matrix}Each fibre over $\PP^1\setminus\{0,1,\infty\}$ is a copy of $\C^2$ modulo four periods, which we obtain by choosing a basis of the first integral homology of one fibre and continuing it along paths. On the upper half-plane uniformising the base with its two marked points of orders three and four, the periods are the columns of
\[
 \Pi=\begin{pmatrix}6\mu&\sigma&1&0\\ \beta&\mu&0&1\end{pmatrix},
 \qquad \operatorname{Im}\sigma>0 .
\]
Here $\sigma$ is the elliptic period denoted by $\tau$ in \cite{AC}. The functions $\mu,\beta$ are chosen in such a way that on going round a loop we change the basis of the lattice and the complex coordinates together, and so return to the same torus.

The transformation and cusp conditions of \cite[Definition~3.1]{AC} leave one free constant. Fixing a solution $\beta_*$, we put $\beta=\beta_*+u$ and call $u\in\C$ \emph{admissible} if, everywhere on the covering half-plane,
\[
        \operatorname{Im}(\beta_*+u)
        -\frac{6(\operatorname{Im}\mu)^2}{\operatorname{Im}\sigma}<0.
\]
To see the significance of this inequality, take imaginary parts, thereby dividing out the real span of the last two columns. The determinant of the remaining two columns is $-\operatorname{Im}\sigma$ times the expression on the left, so that the four periods are independent over $\R$. The inequality holds for all sufficiently negative $\operatorname{Im}u$ \cite[Theorem~3.4]{AC}, \cite[Lemma~5.3]{LMV}.

With the standard gluings of \cite[Setup, p.~2]{AC} we denote the resulting threefold by $X(u)$, or simply by $X$ when $u$ is fixed. The construction works for every admissible $u$ \cite[Remark~6.4]{AC}.

Up to sign there is just one primitive cycle fixed by all the monodromies \cite[Lemma~2.7]{AC}, namely the one represented by the fourth column. The corresponding circle acts by
\[
       (\zeta_1,\zeta_2)\longmapsto(\zeta_1,\zeta_2+\theta),
               \qquad \theta\in\R/\Z .
\]
If we allow $\theta$ to be complex we obtain an action of $\C/\Z\simeq\C^*$. The line of differentials we shall follow consists of the translation-invariant one-forms on a fibre which annihilate the infinitesimal generator, that is, the multiples of $\dd_{\rm rel}\zeta_1$.

\sub{The multiple fibres}At $0$ and $1$ the monodromies have orders $m=3$ and $4$, respectively. If $t$ is a local parameter at either point, then after the base change $t=s^m$ the family of tori extends smoothly across $s=0$. The deck rotation $s\mapsto e^{-2\pi i/m}s$ acts linearly between the tori, and in particular fixes the origin of the central fibre. Before taking the quotient we compose this action with translation by an $m$-torsion point.

To see how to choose the translation, it suffices to follow one real coordinate. Write a point of the torus as $\Pi r$, with $r\in\R^4/\Z^4$. In the marking of \cite[(5.2), (6.16)--(6.17)]{LMV} the translation adds $v/m$ to $r$, where
\[
       v=(1,2,-4,0)\quad\hbox{at }0,\qquad v=(-1,-3,3,0)\quad\hbox{at }1 .
\]
The respective linear monodromies fix these vectors and preserve the first coordinate $r_1$, so that every nonidentity power of the new generator changes $r_1$ by a nonintegral amount. The action is therefore free even after we have divided out the circle translating $r_4$.

Over the punctured disc we can undo the translation simply by changing the origin. Indeed, if we add $(\log s)/(2\pi i)$ times the invariant period $\Pi v$ to the fibre coordinate, a clockwise turn through $2\pi/m$ cancels the translation, while a whole turn changes the answer by a period. This gives the attaching map of \cite[Proposition~6.4]{LMV}.

The quotient is smooth and its reduced central fibre $S_m$ is a bielliptic surface, a free finite quotient of a product of elliptic curves \cite[Section~5.3]{AC}. The function $t=s^m$ vanishes to order $m$ there, and we now see why the zero section cannot extend. If it did, the pullback of the divisor $mS_m$ along the section would be a single point of multiplicity one.

\sub{The toric filling at infinity}At infinity the monodromy has infinite order. Putting $x_j=\exp(2\pi i\zeta_j)$ divides out the last two periods and leaves us with $(\C^*)^2$. In terms of a parameter $q$ at infinity the two remaining periods act, up to factors which are holomorphic units on the base, by
\[
       (x_1,x_2)\longmapsto(x_1,q^{-1}x_2),\qquad
       (x_1,x_2)\longmapsto(qx_1,x_2)
\]
\cite[(5.33)--(5.34)]{LMV}. It is useful to recall first what happens in one variable. For $0<|q|<1$ the quotient of $\C^*$ by the powers of $q$ is an elliptic curve, and at $q=0$ we put in the nodal cubic obtained from a projective line by identifying $0$ with $\infty$.

In two variables we begin with the triangular tiling of the plane obtained by drawing the same diagonal in each unit square of the integral lattice. In the toric filling a vertex gives a surface, an edge a double curve, and a triangle a triple point. To see which surface occurs, consider the six edges issuing from a given vertex. These give the six rays of the fan of $\PP^2$ blown up at the vertices of its coordinate triangle, and on this surface the three exceptional curves alternate with the proper transforms of the sides to form a hexagon.

Since the exponents of $q$ above generate the full lattice of translations \cite[Sections~3 and~6]{LMV}, there remain up to translation just one vertex, three edges and two triangles. Thus the fibre $W$ is irreducible, with three double curves meeting at two triple points. The normalisation map $\nu:\widetilde W\to W$ identifies opposite sides of the hexagon.
\begin{center}
\begin{minipage}{\linewidth}\centering
\begin{tikzpicture}[>=Stealth]
\foreach \i in {0,...,5}{
  \coordinate (r\i) at (30+60*\i:1.36);
  \draw[thin] (0,0)--(r\i);}
\draw[thin] (r0)--(r1)--(r2)--(r3)--(r4)--(r5)--cycle;
\draw[line width=1.4pt] (r1)--(r4);
\foreach \i in {0,2,4}{\fill (60*\i:.77) circle (2.1pt);}
\foreach \i in {1,3,5}{\draw[fill=white,thick] (60*\i:.77) circle (2.1pt);}
\draw[->] (1.57,0)--(2.41,0);
\begin{scope}[shift={(4.28,0)}]
\foreach \i in {0,...,5}{\coordinate (v\i) at (60*\i:1.34);}
\foreach \i/\j/\thickn/\lab in {0/1/.58/D_1,1/2/1.4/C,2/3/.58/D_2,3/4/.58/D_1,4/5/1.4/C,5/0/.58/D_2}{
 \draw[line width=\thickn pt] (v\i)--(v\j);
 \node[font=\small] at (60*\i+30:1.46){$\lab$};}
\foreach \i in {0,2,4}{\fill (v\i) circle(2.1pt);}
\foreach \i in {1,3,5}{\draw[fill=white,thick] (v\i) circle(2.1pt);}
\node at (0,0){$\widetilde W$};
\end{scope}
\draw[->] (6.06,0)--(7.03,0) node[midway,above]{$\nu$};
\draw[line width=1.4pt] (7.85,0) .. controls (8.5,1.38) and (9.95,1.38)..(10.6,0) node[midway,above]{$C$};
\draw (7.85,0)--(10.6,0) node[midway,above]{$D_1$};
\draw (7.85,0) .. controls (8.5,-1.38) and (9.95,-1.38)..(10.6,0) node[midway,below]{$D_2$};
\fill (7.85,0) circle(2.1pt) node[left]{$p_+$};
\draw[fill=white,thick] (10.6,0) circle(2.1pt) node[right]{$p_-$};
\end{tikzpicture}

\parbox{.94\linewidth}{\small\textsc{Figure 2.} Each edge through the central vertex gives a side of the hexagon, and each triangle a corner. The black and white dots distinguish the two translation classes of triangles, and hence the two triple points of $W$. The heavy edges give the fixed curve $C$. Compare \cite[Fig.~1]{LMV}.}
\end{minipage}
\end{center}

\noindent Each triangle gives a smooth chart of the threefold in which $q$ is the product of three coordinates. Hence $W$ is reduced and has normal crossings, though the branches we see in the chart all belong to the same irreducible surface. We shall need this distinction in Appendix~\ref{length}.

The three fillings together give a proper flat holomorphic map with connected fibres
\[
 f:X\longrightarrow\PP^1,\qquad
 f^*(0)=3S_3,\quad f^*(1)=4S_4,\quad f^*(\infty)=W .
\]

\sub{The local orbit space}As the circle rotates $x_2$, the edges parallel to this lattice direction give a single fixed rational curve $C$ in $W$, and everywhere else the action is free. At either triple point we can choose coordinates in which
\[
 q=\xi\eta z,\qquad
 \lambda\cdot(\xi,\eta,z)=(\lambda^{-1}\xi,\lambda\eta,z),\qquad |\lambda|=1 .
\]
An orbit is completely specified by
\[
                 a=\xi\eta,\qquad r=|\eta|^2-|\xi|^2,\qquad z .
\]
Indeed $a$ and $r$ determine the two absolute values, while $a$ fixes the sum of the arguments whenever both are defined. The map on the quotient can now be written
\[
                              q=az .
\]
We recognise the usual smoothing of a node, with a real parameter $r$ to spare.

It is important here to distinguish the image of the fixed set from the critical set of the map on the quotient. The image of $C$ has equations $a=r=0$, whereas the critical set has equations $a=z=0$. The two double curves $D_1,D_2$ give intervals in the quotient which join at their ends to form a critical circle, meeting the image of $C$ at $p_+$ and $p_-$. For compatible smooth charts on the orbit space $Q=X/S^1$ see \cite[Proposition~7.2]{LMV}.

\sub{The quotient and the six-sphere}A regular fibre of $Q\to\PP^1$ is a real three-torus, one of whose primitive cycles collapses at the cusp. Indeed, over a small disc about the cusp the quotient is the product of a circle with an elliptic degeneration having one node \cite[Corollary~3.6]{LMV}. The topology of the quotient depends on which cycle collapses. With the attaching maps above one finds
\[
                       \pi_1(Q)=1,\qquad H_2(Q,\Z)=0
\]
\cite[Theorem~4.1 and Proposition~7.4]{LMV}.

Let us indicate how the attaching maps enter the calculation. The collapsing cycle and a conjugate of it kill two of the three fibre generators in the fundamental group. Denoting the third by $c$ and the two finite meridians by $a,b$, we are left with the relations
\[
                       a^3=c,\qquad b^4=c^{-1},\qquad ab=1.
\]
Thus $a^3=a^4$, and all three generators disappear.

To compute $H_2$ we cut the base along the boundary of the cusp disc. On the side containing the two finite fillings there remain two classes. To obtain an integral basis, sweep two invariant circles of a regular fibre round the boundary. Both of the resulting tori bound on the cusp side, and conversely the two surviving fibre classes on the cusp side bound on the other. The Mayer--Vietoris maps from the common boundary are integral isomorphisms in degrees one and two \cite[(4.14)]{LMV}.

We can now see why the sphere appears upstairs \cite[Theorem~2.1]{LMV}. On removing the image $\overline C$ of the fixed sphere from $Q$ we are left with a simply connected space. This follows by general position, since $\overline C$ has real codimension three. As duality gives $H_3(Q,\Z)=0$, it follows from the homology sequence of the pair and the Thom isomorphism that
\[
 \pi_2(Q\setminus\overline C)\simeq H_2(Q\setminus\overline C,\Z)
                     \simeq\Z ,
\]
with generator a small two-sphere linking $\overline C$. The circle bundle over this sphere is the Hopf bundle, for on conjugating $\xi$ we make both weights $+1$. Hence the boundary map to $\pi_1(S^1)$ is an isomorphism, and the homotopy sequence gives $\pi_1=\pi_2=0$ upstairs, first on $X\setminus C$ and then on $X$, since $C$ has real codimension four.

Finally $\chi_{\rm top}(X)=\chi_{\rm top}(C)=2$, as all other orbits are circles. By duality and the universal coefficient theorem $H_3(X,\Z)$ is free, and hence the Euler characteristic forces it to vanish. Thus $X$ is a homotopy six-sphere, and every smooth homotopy six-sphere is diffeomorphic to $S^6$ \cite[Section~8]{AC}.

\sub{The gluing parameters}\phantomsection\label{othergluing}For the calculation of the barcode we can vary the two translation vectors used in identifying the orbit space. In the notation of \cite[Sections~5--7]{AC}, take any admissible invariant vectors at the finite fillings and write $\ell_1,\ell_2$ for their first coordinates. Let $\ell_0$ be the first coordinate of the winding of the translating section at the cusp, with the convention of \cite[Section~6.4]{AC}. Admissibility means $\gcd(\ell_1,3)=\gcd(\ell_2,4)=1$. Whenever
\[
                    |12\ell_0-4\ell_1-3\ell_2|=1,
\]
the fundamental group is trivial and the integral homology is that of $S^6$ \cite[Theorems~7.17 and~7.22]{AC}, so that the same homotopy argument identifies the smooth manifold with $S^6$. Our original choices give $(\ell_0,\ell_1,\ell_2)=(0,1,-1)$.

The new translations commute with the distinguished circle and preserve relative differentials, while the argument with the first coordinate still proves freeness at the finite fillings. The entire cusp block is unchanged, including the normalisation of $W$ and the weights $-1,1$ at the triple points. In particular the vertical holomorphic vector field is still a nonzero translation on the covering tori and has the same logarithmic weights at the cusp.

We shall also use Engel's construction, which starts from a rational elliptic surface \cite[Theorem~4.1 and Remark~8.1]{Engel}. We denote his multiplicative parameter by $v$ to distinguish it from the additive constant $u$ used here.

\sub{The orbifold base}Let us return to the line of one-forms annihilating the circle direction. Near $0$ and $1$ we should like to work with the smooth families of tori in the coordinate $s$ and to take invariants only at the end. For this purpose we use the orbifold curve $\pi:\BB\to\PP^1$ which records the covering discs and their cyclic groups. It is the root stack of orders $3,4$ at $0,1$. We write $P_3,P_4$ for the marked points of this curve and $P$ for the ordinary point over $\infty$.

Put $p_3=0$ and $p_4=1$. On $X$ the equality $mS_m=f^*(p_m)$ exhibits $\OO_X(S_m)$ with its canonical section as an $m$th root of the pulled-back divisor bundle with section, and hence gives the factorisation
\[
                         X\xrightarrow{\,g\,}\BB\xrightarrow{\,\pi\,}\PP^1.
\]
Pulling $g$ back to either covering disc gives the smooth family of tori. We mean these tori whenever we speak of the fibres of $g$ at a marked point.

We write $H^{p,q}=\dol^{p,q}(X)\simeq H^q(X,\Omega_X^p)$ and $h^{p,q}=\dim H^{p,q}$.

\needspace{7\baselineskip}
\section{Relative logarithmic forms at the cusp}\label{degree}
\noindent On a complex torus a cotangent vector at one point extends uniquely to an invariant one-form, so that on each smooth fibre two such forms suffice to frame the cotangent bundle. We should like to follow such a frame up to the double curves of $W$.

For this purpose consider the open torus in the normalisation. Its invariant differentials $\dd x_1/x_1$ and $\dd x_2/x_2$ have logarithmic poles along the boundary hexagon, and it is just such poles that we shall allow on the threefold.

\sub{Hypotheses}Let $X$ be a smooth compact complex threefold with the rational cohomology of $S^6$, and suppose given a proper flat map $g:X\to\BB$ with connected fibres as in Section~\ref{geom}. We now allow the two marked points $Q_1,Q_2$ to have arbitrary orders $m_1,m_2\ge2$. Away from $P$ the fibres in the covering charts are smooth complex tori of dimension two, and at each marked point the cyclic group acts freely on the central torus with quotient of geometric genus zero, as for the bielliptic surfaces of Section~\ref{geom}.

Over $P$ we retain the reduced irreducible fibre $W$ with normal crossings. We require its normalisation $\nu:\widetilde W\to W$ to be a smooth complete toric surface and the inverse image of the double locus to be its toric boundary $D$.

Of the circle action we shall need only a vertical holomorphic vector field $v$ inducing a nonzero translation field on each smooth torus in the covering charts. At some crossing of $W$ we require the contraction $E\to\OO_X$ with $v$ to be nonzero, where $E$ is the bundle we now describe.

Put $\baseH=\pi^*\OO_{\PP^1}(1)=\OO_{\BB}(P)$ and $A=K_{\BB}(P)$. By dividing out the logarithmic forms coming from the base we obtain the sheaf $E$ of relative logarithmic one-forms, defined by the exact sequence
\begin{equation}\label{log}
 0\la g^*A\la\logom\la E\la0 .
\end{equation}
Near a point with $j$ branches a local coordinate $t$ at $P$ pulls back to $z_1\cdots z_j$, and hence $\dd t/t$ pulls back to $\sum_{i=1}^j\dd z_i/z_i$. As we may take this sum for the first member of a logarithmic frame, $E$ is locally free of rank two. On taking determinants the poles cancel, since $g^*P=W$, and we obtain $\det E=K_X\otimes g^*K_{\BB}^{-1}=\omega_{X/\BB}$.

\begin{lemma}\label{F}
Put $F=g_*E$ and $L=\det F$. The bundle $F$ has rank two and evaluation gives an isomorphism $g^*F\simeq E$. Contraction with the vertical field gives an exact sequence
\[
 0\la L\la F\la\OO_{\BB}\la0 .
\]
In particular $K_X=g^*(K_{\BB}\otimes L)$.
\end{lemma}
\begin{proof}
Each point of the normalisation singles out one branch, say $z_i=0$, and taking the residue on this branch gives an exact sequence
\[
 0\to\Omega^1_{\widetilde W}(\log D)\to\nu^*\logom
 \xrightarrow{\mathrm{res}_{\rm branch}}\OO_{\widetilde W}\to0 .
\]
Indeed the residue is the coefficient of $\dd z_i/z_i$ on the branch, and when this coefficient vanishes the remaining terms restrict to a logarithmic form on the branch, with poles allowed where it meets the other branches. This identifies the kernel. Since $\dd t/t$ has residue one it splits the sequence, and dividing by its span gives
\[
 \nu^*E\simeq\Omega^1_{\widetilde W}(\log D)\simeq\OO_{\widetilde W}^{\,2}.
\]
The last isomorphism is obtained by taking logarithmic differentials of a basis of the character lattice of the torus. At each corner of $D$ the two toric coordinates give just such a basis.

Both forms descend to $W$. Indeed, since $W$ is reduced, pullback embeds $H^0(W,E|_W)$ in $\C^2$. On the other hand there are two independent sections on every nearby fibre, and hence by semicontinuity at least two on $W$. The two descended forms frame $E|_W$, since their pullbacks are independent at every point and $\nu$ is onto. Grauert's theorem now gives local freeness and base change for $F$, and evaluation is an isomorphism on every fibre, hence on $X$.

On restricting the identity $v(z_1\cdots z_j)=0$ to the $i$th branch we find that $v(z_i)=z_i b_i$ with $b_i$ holomorphic. Thus contraction with $\dd z_i/z_i$ gives the regular function $b_i$. Replacing $z_i$ by $hz_i$ for a unit $h$ adds $v(h)/h$ to $b_i$. At a zero of $v$ its value is therefore intrinsic and gives the normal weight of the field along the branch.

As contraction kills $g^*A$, it gives a map $E\to\OO_X$, necessarily the pullback of a map $F\to\OO_{\BB}$ since $g_*\OO_X=\OO_{\BB}$. The contraction is nonzero on each smooth torus and by hypothesis at some crossing of $W$. Hence the map on the base is surjective. Its kernel is $\det F$, and the identity $\omega_{X/\BB}=\det E=g^*L$ gives the formula for $K_X$.
\end{proof}

\noindent In the triple point chart of Section~\ref{geom}, for example, $v$ vanishes on $C$, though its contractions with $\dd\log\xi$ and $\dd\log\eta$ are $-1$ and $1$ even on $C$.

\section{The determinant line}\label{period}
\noindent To specify a line bundle on the orbifold curve $\BB$ we need an integer and two characters. In the case of $L$ we write
\[
 L=\baseH^\ell(a_1Q_1+a_2Q_2),\qquad 0\le a_i<m_i .
\]
Indeed $\OO_{\BB}(Q_i)$ has local frame $s^{-1}$ in the covering coordinate $s$, and the character of this frame generates the character group at $Q_i$. By twisting we can therefore remove the two characters, in just one way if we impose the indicated bounds, and the resulting bundle descends to the projective line.

For $L$ both characters are nontrivial. Indeed on the covering torus the exterior product identifies the determinant of the invariant one-forms with the line of holomorphic two-forms. A generator fixed by the group would descend to a nonzero two-form on the quotient, which has geometric genus zero.

\sub{Direct images on the coarse curve}Since a pole of order $k$ at $\pi(Q_i)$ pulls back to a pole of order $m_i k$ at $Q_i$, counting the allowed poles gives
\begin{equation}\label{coarse}
 \pi_*\big(\baseH^n(b_1Q_1+b_2Q_2)\big)=
 \OO_{\PP^1}\big(n+\lfloor b_1/m_1\rfloor+\lfloor b_2/m_2\rfloor\big).
\end{equation}
This formula holds also for negative $b_i$, and since taking invariants under a finite group is exact over $\C$ we may compute cohomology after applying $\pi_*$. Writing products for tensor products, we have
\[
 K_{\BB}=\baseH^{-2}\Big(\sum_i(m_i-1)Q_i\Big),\qquad
 \pi_*(K_{\BB}L)=\OO_{\PP^1}(\ell).
\]
In the second formula each marked point contributes one, since $0<a_i<m_i$, and by Lemma~\ref{F} we now have $h^0(X,K_X)=h^0(\PP^1,\OO(\ell))$. The argument by Stokes' theorem in Section~\ref{generalSection} used only $H^3(X,\C)=0$, so that the left hand side vanishes and hence $\ell\le-1$.

\sub{The modular discriminant}To calculate $\ell$ for the family of Section~\ref{geom} we use the fact that the orders are $3$ and $4$, so that $L^{12}$ descends to the projective line. The modular discriminant supplies a section of this power, and it remains to count its zeros.

In the period matrix $\Pi$ we have written $\sigma$ for the elliptic period denoted by $\tau$ in \cite[Setup, p.~2]{AC}. On the uniformising half-plane the differential $\eta=\dd_{\rm rel}\zeta_1$ annihilates the marked translation and hence by Lemma~\ref{F} spans $L$. The generators $g_1,g_2$ send $\sigma$ to $(\sigma-1)/\sigma$ and $-1/\sigma$ respectively. To find the corresponding transformation of $\eta$, write $\Pi(g_i z)=R_i(z)\Pi(z)T_i^t$ with the integral monodromy matrices of \cite{AC}. The first rows of $\Pi T_i^{\,t}$ are
\[
 (6\mu-6,1-\sigma,-\sigma,0),\qquad (6\mu+6\sigma,-1,\sigma,0).
\]
As the fourth column is fixed, $(R_i)_{12}=0$, and normalising the third entry of the first row to $1$ gives
\[
               g_1^*\eta=-\eta/\sigma,\qquad g_2^*\eta=\eta/\sigma
\]
as in \cite[Lemma~9.14]{AC}. The translations used in the gluings leave relative differentials unchanged, and the additive constant in $\beta$ plays no part in the calculation.

The discriminant $\Delta$ has weight twelve, so that $\Delta(\sigma)\eta^{\otimes12}$ is an invariant section, nowhere zero over the upper half-plane, even at the centres of the covering discs. At the cusp $q=e^{2\pi i\sigma}$ is a local parameter times a unit, and $\Delta=q+O(q^2)$.

To conclude that the section has a simple zero we must still see that $\eta$ itself has neither a zero nor a pole at the cusp. In the exponential coordinates of Section~\ref{geom} it is $(2\pi i)^{-1}\dd_{\rm rel}\log x_1$, and the deck transformations multiply $x_1$ by functions of the base alone, which disappear on taking the relative logarithmic differential.

On the component of the toric cover indexed by the vertex $0$, the functions $x_1,x_2$ are coordinates on the open torus. Choose a local section of $g$ lifting through a point of this torus. Along the section $\eta$ extends as a regular, nonzero relative form annihilating $v$, and by the evaluation isomorphism of Lemma~\ref{F} this one section suffices to extend $\eta$ as a frame of $L$ at $P$.

We have thus found a section of $L^{12}$ with divisor $P$, so that $L^{12}=\baseH$, or
\[
             12\ell+4a_1+3a_2=1,\qquad 0<a_1<3,\quad 0<a_2<4 .
\]
On reducing modulo $3$ and $4$ we find $a_1=1$, $a_2=3$ and hence $\ell=-1$. The two coefficients are the negatives, modulo $3,4$, of the pullback exponents $2,1$ in \cite[Lemma~9.10]{AC}, as one would expect from our choice of the frame $s^{-1}$. In the notation of Section~\ref{geom} we obtain
\[
 L=\baseH^{-1}(P_3+3P_4),\qquad K_{\BB}L=\OO_{\BB}(-2P_4).
\]
On pulling back to $X$ and using $4S_4=f^*(1)$ we recover \cite[Proposition~9.11]{AC} in the form
\[
          K_X=\OO_X(-2S_4),\qquad K_X^{-2}=f^*\OO_{\PP^1}(1).
\]
In Section~\ref{moving} the second equality will tell us which fibre has lost a point.

\sub{Logarithmic transformations}To vary the orders $3$ and $4$ it is convenient to start with Engel's description of the family \cite[Sections~2--4]{Engel}. We write $v$ for his multiplicative parameter, denoted by $u$ there, which varies in a sufficiently small punctured disc. By following the invariant differential directly in this description we can dispense with a comparison of the two parameters.

\phantomsection\label{higherorders}\noindent
Let $r,s$ be positive integers with $\gcd(3r,4s)=1$. For each $X_{3r,4s}(v)$ of \cite[Theorem~1.1 and Corollary~4.6]{Via}, with logarithmic transformation data satisfying~(3.9) there, the hypotheses of Section~\ref{degree} hold and
\[
                  L=\baseH^{-1}(rQ_1+3sQ_2).
\]
This includes the multiplicities $3,4$ of \cite[Theorem~4.1]{Engel}.

\noindent We start from a rational elliptic surface having fibres of types $\mathrm{IV}^*,\mathrm{III},I_1$ over $0,1,\infty$ respectively. Over an ordinary value $t$ we take a line bundle of degree zero on the elliptic curve, remove the zero section and divide by an infinite cyclic group whose generator covers a translation of the curve. The quotient is a two-dimensional complex torus \cite[Proposition~2.6]{Engel}.

The vector field generating scalar multiplication in the line bundle passes to the quotient. So does the pullback of an invariant differential on the elliptic curve, since translations preserve the differential. This form annihilates the field and hence spans the line $L$ of Lemma~\ref{F}, although the projection to the elliptic curve need not itself pass to the quotient.

Over $0$ and $1$ the field and the \emph{line} of invariant differentials extend on the smooth reduction charts of degrees $3$ and $4$. Indeed, on these charts one makes the same construction over a smooth elliptic family \cite[Proposition~3.1 and Corollaries~3.2--3.3]{Engel}. A regular local frame of invariant elliptic differentials thus gives a frame of $L$, in which the particular differential used below will have a pole.

Viaclovsky pulls back the two charts by the power maps of degrees $r$ and $s$ and composes the cyclic actions with translations. The quotients are smooth and their reduced fibres bielliptic \cite[Section~2.1, Proposition~2.3]{Via}. Since the translations in the actions and in the gluings preserve both the field and the relative differentials, the stabiliser characters on $L$ factor through the original cyclic groups of orders $3$ and $4$.

At infinity we use coordinates $(z,w)$ on a multiplicative cover of the torus, where $z$ is the Tate coordinate of the elliptic curve and $w$ the coordinate along the line bundle. The field $w\partial_w$ extends by the torus action on the hexagonal filling \cite[Propositions~2.7--2.8]{Engel}, \cite[(2.10)]{Via}. At a triple point at least one of the three characters giving the local coordinates has nonzero weight on this field, for the three characters form a lattice basis. The filling is semistable with the same toric normalisation and boundary as before, and the argument we used at the cusp shows that $\dd_{\rm rel}\log z$ extends as a frame of $L$.

\sub{The divisor of the invariant differential}Adapting the calculation of \cite[Proposition~5.6.2]{Planes}, we use the equation of the elliptic surface \cite[Section~2]{Engel}
\[
                 y^2=x^3-3t^3(t-1)x+2t^4(t-1)^2
\]
to regard $\dd_{\rm rel}x/y$ as a meromorphic section of $L$. The following changes of coordinates on the covering discs give its divisor, the last column recording the order in a regular frame.
\begin{center}
\begin{tabular}{@{}llllr@{}}
\toprule
 & Base coordinate & $x$ & $y$ & Order\\
\midrule
$0$ & $t=h^{3r}$ & $h^{4r}X_0$ & $h^{6r}Y_0$ & $-2r$\\
$1$ & $t=1+h^{4s}$ & $h^{2s}X_1$ & $h^{3s}Y_1$ & $-s$\\
$\infty$ & $t=1/q$ & $q^{-2}X_\infty$ & $q^{-3}Y_\infty$ & $1$\\
\bottomrule
\end{tabular}
\end{center}
\noindent In the first two rows the new cubics are smooth at $h=0$, so that to obtain the two negative entries we have only to remember that $h$ is constant when we differentiate along the fibre.

In the last row the limiting cubic is
\[
              Y_\infty^2=(X_\infty-1)^2(X_\infty+2).
\]
On its normalisation the coordinate $a=Y_\infty/(X_\infty-1)$ gives
$\dd X_\infty/Y_\infty=2\,\dd a/(a^2-3)$, whose residues at the two points over the node are nonzero. Equivalently, the period round the vanishing cycle tends to $\pm2\pi i/\sqrt3$, as one sees by integrating on a small fixed circle about $X_\infty=1$ on one sheet. Since the period of $\dd_{\rm rel}\log z$ on the same cycle is $\pm2\pi i$, the ratio of the two invariant differentials extends as a unit. This proves the last entry.

Since $3rQ_1$ and $4sQ_2$ both represent $\baseH$, we have proved
\begin{equation}\label{highline}
 L=\OO_{\BB}(P-2rQ_1-sQ_2)=\baseH^{-1}(rQ_1+3sQ_2).
\end{equation}
It follows that $L^{12}=\baseH$ and $\ell=-1$ for every one of these examples.

\noindent In the family of Liu and Rollenske \cite[Definition~2.13, Theorem~5.1 and Remark~5.2]{LR} only one of the two finite special fibres undergoes a logarithmic transformation, while the fibre over $1$, coming from an elliptic fibre of type $\mathrm{II}$, is left in place. We therefore lack the two smooth torus charts with bielliptic quotients required in Section~\ref{degree}.

\section{The cusp divisor and the irregularity}\label{irreg}
\noindent Since the line bundle $\OO_X(W)$ comes from the base, its restriction to each fibre is trivial. On the period threefold, however, its logarithm restricts to a nonzero class on every fibre, even on $W$ \cite[Lemma~8.4]{LMV}. The point is that a logarithm of the trivial bundle need only be integral.

We return to the hypotheses of Section~\ref{degree}. To allow for torsion in $H^2(X,\Z)$ we choose $N>0$ with $Nc_1(\OO_X(W))=0$. Such an $N$ exists since $H^2(X,\mathbb Q)=0$, and on a six-sphere we may take $N=1$. As $H^1(X,\Z)=0$, the exponential sequence now gives a unique class
\[
 \alpha\in H^1(X,\OO_X),\qquad \exp(2\pi i\alpha)=\OO_X(NW).
\]
The canonical section vanishes along $W$, whereas a nonzero section of the trivial bundle on a compact connected manifold vanishes nowhere. Thus $\alpha\ne0$. Put $G=R^1g_*\OO_X$. Since $H^1(\BB,\OO)=H^2(\BB,\OO)=0$, the Leray edge map identifies $\alpha$ with a nonzero section $s$ of $G$.

\begin{lemma}\label{G}
The section $s$ vanishes nowhere. We have
\[
 0\to\OO_{\BB}\xrightarrow{s}G\to L^{-1}\to0,\qquad
 \bigwedge^2G\xrightarrow[\simeq]{\smile}R^2g_*\OO_X=L^{-1}.
\]
In particular the irregularity $k=h^{0,1}(X)$ is $-\ell$.
\end{lemma}
\begin{proof}
Each fibre $T$ in a covering chart is compact, connected and reduced, and as a hypersurface it is Gorenstein. Its dualising sheaf is trivial by adjunction and Lemma~\ref{F}, so that $h^0(\OO_T)=h^2(\OO_T)=1$. By flatness we have $\chi(\OO_T)=0$ as on the smooth tori, and hence $h^1(\OO_T)=2$ even at the cusp.

Grauert's theorem therefore gives local freeness and base change for all three direct images, and relative duality identifies $(R^2g_*\OO_X)^\vee$ with $g_*\omega_{X/\BB}=L$. On trivialising the dualising sheaf of $T$ we see that the cup product on $H^1(T,\OO_T)$ is the perfect pairing of Serre duality. This proves the assertion about $\bigwedge^2 G$.

Over a small disc in a base chart the divisor $NW$ is principal, so that the restriction of $\alpha$ lifts to an integral cohomology class. On each fibre $T$ the map
\[
                     H^1(T,\Z)\longrightarrow H^1(T,\OO_T)
\]
is injective by the exponential sequence, since the holomorphic units on $T$ are constant. If $s$ vanished at the centre of the disc, the integral lift would therefore restrict to zero on the central fibre. But by proper base change this restriction is the germ of the induced section of $R^1g_*\Z$, so the section would vanish on a neighbourhood of the centre. It follows that $s$ too would vanish on this neighbourhood and hence everywhere, a contradiction.

The quotient by the line generated by $s$ is therefore $\det G=L^{-1}$. By \eqref{coarse} we have $\pi_*L^{-1}=\OO(-\ell-2)$, and since $\ell\le-1$ we find on taking sections that $k=1+h^0(L^{-1})=-\ell$.
\end{proof}

\noindent We can now use the irregularity to bound the middle Hodge number from below.

\begin{proposition}\label{bound}
Under the hypotheses of Section~\ref{degree}, $h^{1,2}\geq h^{0,1}\geq1$.
\end{proposition}
\begin{proof}
Since at a crossing the residues on the different branches can be prescribed independently, the residue sequence takes the form
\begin{equation}\label{res}
 0\la\Omega_X^1\la\logom\xrightarrow{\rm res}\nu_*\OO_{\widetilde W}\la0 .
\end{equation}
The residue sheaf has no higher cohomology since $\nu$ is finite and $\widetilde W$ is rational. Hence $H^{1,2}\simeq H^2(\logom)$. Furthermore \eqref{coarse} gives $\pi_*(AL^{-1})=\OO(k-1)$, so that by Leray $H^3(g^*A)=H^1(AL^{-1})=0$. We thus obtain two successive surjections
\[
 H^{1,2}\twoheadrightarrow H^2(g^*F)\twoheadrightarrow H^0(FL^{-1}).
\]
The first comes from \eqref{log} and Lemma~\ref{F}, and the second is the Leray edge map, which is surjective because the base has cohomological dimension one. To count the sections on the right, tensor the sequence of Lemma~\ref{F} with $L^{-1}$. Since $H^1(\BB,\OO)=0$, we obtain $h^0(FL^{-1})=1+h^0(L^{-1})=k$.
\end{proof}

\section{The middle Hodge numbers}\label{middle}
\noindent Under the hypotheses of Section~\ref{degree} we have seen that $h^{1,2}\ge1$, and we shall now show that equality holds when $k=h^{0,1}=1$. The calculation comes down to finding the rank of a linear map from a plane to a line, so that it will suffice to exhibit one vector on which the map does not vanish. We shall obtain such a vector from the logarithm $\alpha$ of Section~\ref{irreg}.

\sub{The Leray edge maps}Since $\ell=-1$, we have $\pi_*L=\OO(-1)$ and hence $H^1(L)=0$. The extension classes of Lemmas~\ref{F} and~\ref{G} both belong to this group, so we may choose splittings
\[
 F=\OO e\oplus L,\qquad G=\OO s\oplus L^{-1},
\]
where $e$ lifts $1$ and $s$ is the image of $\alpha$. For any vector bundle $B$ on $\BB$ we have by the projection formula
\[
 R^jg_*(g^*B)=B\otimes\bigwedge^jG,\qquad 0\le j\le2 .
\]
For $B=\OO,A,F$ the only line bundles which occur on the right are $\OO,L,L^{-1},A$ and $AL^{-1}$. By \eqref{coarse} their direct images on the projective line have degrees $0,-1,-1,-1,0$, respectively, so that none has any first cohomology. It follows that the Leray edge maps
\[
 H^j(X,g^*B)\longrightarrow H^0(\BB,B\otimes\bigwedge^j G)
\]
are isomorphisms. It remains only to count the summands of degree zero.
\begin{center}
\begin{minipage}{\linewidth}\centering
\begin{tabular}{@{}l cccc l@{}}
\toprule
Sheaf on $X$ & $h^0$ & $h^1$ & $h^2$ & $h^3$ & Leray term for $H^2$\\
\midrule
$\OO_X$ & 1&1&0&0 & $H^0(L^{-1})$\\
$g^*A$ & 0&1&1&0 & $H^0(AL^{-1})$\\
$g^*F$ & 1&2&1&0 & $H^0(\OO\oplus L^{-1})$\\
\bottomrule
\end{tabular}
\end{minipage}
\end{center}

\sub{Holomorphic forms}On taking the exterior square in \eqref{log} we obtain
\[
 0\to g^*(A\otimes F)\to\Omega_X^2(\log W)\to g^*L\to0 .
\]
Since $H^0(L)=0$, every holomorphic two-form on $X$ comes from a section of $A\otimes F$. Near a smooth point of $W$ we may write it as $(\dd t/t)\wedge\eta$, and its residue is the restriction of the relative form represented by $\eta$. This residue must vanish if the two-form is to be regular. But by Lemma~\ref{F} evaluation at a single smooth point of $W$ detects every vector of $F_P$, so our section of $A\otimes F$ must vanish at $P$. Now
\[
 H^0\big(A(-P)\otimes F\big)=H^0(K_{\BB}\otimes F)=0
\]
by \eqref{coarse}, and hence $h^{2,0}=0$. In particular every holomorphic one-form is closed, and as $b_1=0$ it has a primitive which is holomorphic and therefore constant. For the period threefold this recovers \cite[Proposition~9.20]{AC}.

\sub{The residue sequence and $d_1\alpha$}No differential enters $(0,1)$, and after the first page the only possible target of a differential leaving it is $E_2^{2,0}=0$. Since $H^1_{\rm dR}(X)=0$, the class $\alpha$ must therefore disappear on the first page \cite[Corollary~9.22]{AC}. Thus $x=d_1\alpha$ is nonzero.

The residue sequence gives another description of $x$. To lift the constant $1$ locally in \eqref{res} we take the logarithmic differential of a local equation for $W$. On an overlap the difference of two such lifts is the logarithmic differential of the ratio of the two equations, so that the boundary of $1$ is, up to sign,
\[
       \dlog\OO_X(W)=\frac{2\pi i}{N}x .
\]
Indeed we obtain the transition functions of $\OO_X(NW)$ by exponentiating a cocycle for $2\pi i\alpha$. The boundary map is therefore injective, and as $H^{1,0}=0$ and $H^1(\widetilde W,\OO)=0$ we obtain $H^0(\logom)=0$ and
\[
 0\to\C x\to H^{1,1}\to H^1(\logom)\to0 .
\]

\sub{Cup product with $\alpha$}Of the connecting maps $\delta_i:H^i(g^*F)\to H^{i+1}(g^*A)$ of \eqref{log} we need the first two,
\[
 \delta_0:\C e\longrightarrow\C,\qquad \delta_1:\C^2\longrightarrow\C .
\]
The injectivity of $\delta_0$, which follows from $H^0(\logom)=0$, gives us a way of testing $\delta_1$ on a single vector.

Indeed, multiplication by $\alpha$ commutes up to sign with the connecting maps, so that
\[
 \delta_1(e\smile\alpha)=\pm\,\delta_0(e)\smile\alpha .
\]
The edge maps above are given by restriction to the fibres, where by Lemma~\ref{G} cup product with $\alpha$ becomes exterior multiplication by $s$. Now $\delta_0(e)$ spans $H^0(A\otimes G)=H^0(AL^{-1})$, since $H^0(A)=0$. In the decomposition $G=\OO s\oplus L^{-1}$, wedging with $s$ carries the second summand isomorphically onto $\bigwedge^2G$, and hence $\delta_0(e)\smile\alpha$ spans $H^2(g^*A)$.

Thus $\delta_1$ is onto. From the cohomology sequence of \eqref{log} we now obtain
\[
 H^1(\logom)\simeq\ker\big(\delta_1:\C^2\to\C\big),\qquad
 H^2(\logom)\simeq H^2(g^*F)\simeq\C .
\]
As we pass back to regular forms, the residue sequence restores the line $\C x$ in degree one and leaves degree two unchanged. Hence
\[
 \boxed{h^{1,1}=2,\qquad h^{1,2}=1.}
\]
For the period threefold this settles the question left open in \cite[Remarks~1.3 and~9.21]{AC}. More generally, under the hypotheses of Section~\ref{degree}, the calculation taken together with Proposition~\ref{bound} shows that $h^{1,2}=1$ if and only if $h^{0,1}=1$.

\section{The barcode of the period family}\label{arrows}
\noindent We can now read the ranks of the first differentials from the Hodge table and the vanishing of the intermediate de Rham groups.

\begin{proof}[Proof of the barcode formula in Theorem~\ref{main}]
For the period threefold the calculation of $L$ in Section~\ref{period} gives $\ell=-1$, and hence $k=1$ by Lemma~\ref{G}. For the rest of the argument it suffices to assume $k=1$ and the hypotheses of Section~\ref{degree}. On the left we give the Hodge numbers obtained by combining the preceding calculation with Serre duality, and on the right the ranks of the outgoing differentials $d_1^{p,q}$.
\[
\begin{array}{c|rrrr}
 q\backslash p&0&1&2&3\\\hline
 3&0&0&0&1\\
 2&0&1&2&1\\
 1&1&2&1&0\\
 0&1&0&0&0
\end{array}
\qquad\qquad
\begin{array}{c|rrrr}
 q\backslash p&0&1&2&3\\\hline
 3&0&0&0&0\\
 2&0&1&1&0\\
 1&1&1&0&0\\
 0&0&0&0&0
\end{array}
\]
To deduce the second table from the first, observe that for $r\ge2$ no two nonzero entries of the first are separated by $(r,1-r)$. Thus $E_2=E_\infty$. The two middle rows must therefore be exact, for all their terms have total degrees between one and five, where the de Rham cohomology vanishes. In each row the three consecutive dimensions are $1,2,1$, so both maps have rank one.

The unit and a volume class give the two dots. The horizontal arrows in row $q=2$ are the translates by $(1,1)$ of those in row $q=1$, so that on adjoining the conjugate arrows we obtain
\[
                \mbc(X)=1+\tau^3+(1+\tau)(T_{01}+\tau T_{00}).
\]
\end{proof}

\noindent The calculation is independent of $u$ and applies equally to the other sphere gluings of Section~\ref{geom}, since translations leave the relative differentials unchanged. For the spheres $X_{3r,4s}(v)$ the same conclusion follows from \eqref{highline}. In all these examples $\ell=-1$, the only numerical fact we shall need to compute the products.

\section{The Dolbeault algebra and its cubic}\label{mult}
\noindent If a class in $H^{1,1}$ admits a closed representative, it is killed by $d_1$ and hence by exactness belongs to the line $\C x$. Conversely, if $a$ is a $\pbar$-closed representative of $\alpha$, then $\partial a$ is a closed representative of $x$.

Thus differentiation distinguishes one line in the plane $H^{1,1}$. Multiplication alone will enable us to recognise the same line and at the same time to single out a complement.

Indeed, the cube of a class in $H^{1,1}$ lies in the one-dimensional space $H^{3,3}$, so that its vanishing defines a cubic on the projective line $\PP H^{1,1}$.

\needspace{11\baselineskip}
\begin{theorem}[The double root of the cubic]\label{ring}
Under the hypotheses of Section~\ref{degree} with $h^{0,1}=1$, the cubic $\xi^3=0$ has a double root and a simple root. The double root is the line of classes admitting a $\dd$-closed representative,
\[
       \operatorname{im}(H_{\bc}^{1,1}\to H^{1,1})
       =\operatorname{im}d_1^{0,1}=\C x .
\]
Choose a generator $y$ of the simple root and put $z=d_1y$. Then $\alpha yz$ spans $H^{3,3}$ and
\[
       \boxed{(ax+by)^3=6ab^2\,\alpha yz\qquad(a,b\in\C).}
\]
The Dolbeault algebra has the presentation
\[
 E_1\simeq
 \frac{\C[x,y]\otimes\Lambda(\alpha,z)}
 {(\alpha x,\ x^2,\ xz,\ xy-2\alpha z,\ \alpha y^2,\ y^3,\ y^2z)} .
\]
The differential $d_1$ sends $\alpha$ to $x$ and $y$ to $z$, and kills $x$ and $z$.
\end{theorem}
\begin{proof}
We may begin with \emph{any} $y$ independent of $x$, since by exactness $z=d_1y$ then spans $H^{2,1}$. We shall presently adjust $y$ by a multiple of $x$ without changing $z$.

Observe first that $H^q(\Omega_X^1)\to H^q(\logom)$ kills $x$ in degree one and is an isomorphism in degree two. Since this map commutes with multiplication by $\alpha$, it follows that $\alpha x=0$, and applying $d_1$ gives $x^2=0$.

\smallskip
\noindent\emph{The top class $\alpha yz$.}
In the plane on which we computed $\delta_1$, the image of $y$ spans the kernel of $\delta_1$. With respect to the decomposition
\[
 H^1(g^*F)=H^0(F\otimes G)
       =\C(e\otimes s)\ \oplus\ H^0(L\otimes L^{-1})
\]
its second coordinate is nonzero, since $\delta_1(e\smile\alpha)\ne0$. Now wedging with $s$ kills the first summand and carries the second isomorphically onto $H^0(F\otimes\bigwedge^2G)$, so that under the isomorphisms
\[
 H^{1,2}\xrightarrow{\sim}H^2(\logom)
 \xrightarrow{\sim}H^2(g^*F)
\]
the class $\alpha y$ maps to a generator. Its Serre pairing with $z$ is therefore nonzero, and hence $\alpha yz\ne0$.

\smallskip
\noindent\emph{The roots of the cubic.}
By bidegree $\alpha y^2$ belongs to $H^{2,3}=0$. Applying $d_1$ and taking account of the odd total degree of $\alpha$, we find
\[
            0=d_1(\alpha y^2)=xy^2-2\alpha yz .
\]
In particular $xy^2\ne0$. As $x^2=0$, we have
\[
                       (y+cx)^3=y^3+3cxy^2 .
\]
The two terms on the right belong to the same one-dimensional space, so there is just one value of $c$ for which they cancel. Taking this new class for $y$, we find on expanding that $(ax+by)^3=3ab^2xy^2=6ab^2\alpha yz$. Thus $\C x$ is given by the double factor $b^2$ and $\C y$ by the simple factor $a$.

We can now recognise the double root simply by squaring. If $\xi=ax+by$ and $\xi^2=0$, then $0=x\xi^2=b^2xy^2$ and hence $b=0$. Conversely $x^2=0$, as we have seen. This proves the remaining assertion of Theorem~\ref{main}.

\smallskip
\noindent\emph{Generators and relations.}
By the identity just proved the class $xy-2\alpha z$ pairs trivially with $y$, and it pairs trivially with $x$ since $x^2=\alpha x=0$. Hence $xy=2\alpha z$ by Serre duality. Applying $d_1$ we find that $xz=2xz$, and so $xz=0$. Finally $y^2z=0$ by bidegree.

With these relations we can reduce every monomial to a linear combination of
\[
 1,\ \alpha,\ x,\ y,\ z,\ \alpha y,\ \alpha z,\ y^2,\ yz,\ \alpha yz .
\]
To see that the two classes in $H^{2,2}$ are independent, multiply $y^2$ and $\alpha z$ by $x$ and, separately, by $y$. The first multiplication kills only $\alpha z$ and the second only $y^2$. In the remaining bidegrees independence follows from the choice of $x,y$ and the nonvanishing of $\alpha yz$. These ten classes account for all the Dolbeault numbers.
\end{proof}

\sub{The Bott--Chern product}The multiplication becomes particularly simple if we require \emph{both} factors to be represented by closed forms.

\begin{corollary}\label{BC}
Under the hypotheses of Theorem~\ref{ring}, the ideal of positive total degree in the Bott--Chern algebra has square zero.
\end{corollary}
\begin{proof}
A form closed for both differentials defines a class in each of the two cohomologies, and the resulting algebra map
\[
 H_{\bc}=\frac{\ker\partial\cap\ker\pbar}{\operatorname{im}(\partial\pbar)}
 \longrightarrow H_{\pbar}\oplus H_{\partial}
\]
is injective in our case. Indeed, squares contribute nothing to $H_{\bc}$, while a dot survives in both factors and the target of a single arrow in exactly one. By Section~\ref{arrows} these are the only possibilities.

In positive degree the image in $H_{\pbar}$ is therefore spanned by the top class and the four targets of $d_1$,
\[
 x,\qquad z,\qquad \alpha z=d_1(\alpha y),\qquad yz=\tfrac12d_1(y^2).
\]
By Theorem~\ref{ring} all their pairwise products vanish, and by conjugation the same holds in the other factor. The assertion follows by injectivity.
\end{proof}

\sub{Bott--Chern numbers}Counting the targets in both directions and adding the two dots, we find
\[
\big(h_{\bc}^{p,q}(X)\big)_{q,p}=
\begin{array}{c|rrrr}
 q\backslash p&0&1&2&3\\\hline
 3&0&0&1&1\\
 2&0&1&2&1\\
 1&0&2&1&0\\
 0&1&0&0&0
\end{array}
\]
In particular $h_{\bc}^{2,1}=h^{2,1}=1$, in agreement with $v=0$ in Theorem~\ref{general}. The two Bott--Chern classes at $(1,1)$ are the targets of the first arrow and its conjugate. Only the horizontal target survives in Dolbeault cohomology, where it spans the line which occurs twice in the cubic.

\needspace{11\baselineskip}
\pdfbookmark[0]{II. Punctures and the obstruction to taming}{part-two}
\phantomsection\label{parttwo}
\division{II. Punctures and the obstruction to taming}

\section{The punctured six-sphere}\label{punctured}
\noindent On removing a point $p$ from a sphere $X$ as in Theorem~\ref{main} we lose the dot at the origin of Figure~1, but keep all eight arrows. Indeed, put
\[
 \arr=(1+\tau)(T_{01}+\tau T_{00}),\qquad U=U_p=X\setminus\{p\}.
\]
By additivity the virtual barcode of $U$ is
\[
             \barc([U])=\mbc(X)-1=\tau^3+\arr .
\]
For $\C^3$ we should have just $\tau^3$. It is instructive to compare this calculation with what we find by studying holomorphic functions and forms on $U$ itself.

The constant functions, of course, are still there. In fact they are the only holomorphic functions on $U$, for near $p$ such a function is defined on a punctured ball in $\C^3$ and hence by Hartogs' theorem extends to the whole of $X$, where it must be constant.

As the argument applies to \emph{any} complex six-sphere, each puncture gives an exotic complex structure on the ordinary smooth $\R^6$, for $U_p$ cannot be biholomorphic to $\C^3$. By applying Hartogs' theorem to three functions at once we can say rather more.

\begin{proposition}\label{point}
Every biholomorphism $U_p\to U'_{p'}$ between punctured complex six-spheres extends uniquely to a biholomorphism $X\to X'$ taking $p$ to $p'$.
\end{proposition}
\begin{proof}
The map extends as a homeomorphism of the one-point compactifications, so that a sufficiently small punctured neighbourhood of $p$ is mapped into a coordinate ball about $p'$. The pullbacks of the three coordinates extend holomorphically across $p$ by Hartogs' theorem, and their values there are prescribed by continuity. Thus the extended map is holomorphic, and the same argument applies to its inverse.
\end{proof}

\noindent The biholomorphism classes of the manifolds obtained by puncturing $X$ therefore correspond precisely to the orbits of $\operatorname{Aut}(X)$ on $X$, to which we shall return in Section~\ref{moving}.

\sub{Restriction in degrees zero and one}The extension property persists one degree further. In fact, for any locally free coherent sheaf $\mathcal E$ on $X$, restriction gives isomorphisms
\begin{equation}\label{restriction}
 H^q(X,\mathcal E)\xrightarrow{\ \sim\ }H^q(U,\mathcal E|_U),\qquad q=0,1,
\end{equation}
by Scheja's extension theorem \cite{Sch}, since $p$ has codimension three. Taking $\mathcal E=\Omega_X^j$ for each $j$ and observing that restriction commutes with $\partial$, we recover the whole row $q=1$ of the first page of the Fr\"olicher sequence of $X$, together with its differential. For the sphere of Theorem~\ref{main} the two arrows
\[
                \alpha\longmapsto x,\qquad y\longmapsto z
\]
therefore occur in the ordinary Dolbeault cohomology of the exotic $\R^6$.

\sub{The Picard group}Every smooth complex line bundle on $\R^6$ has a nowhere vanishing section. The canonical bundle of $U$, however, has no nonzero \emph{holomorphic} section, since any such section would extend to a holomorphic three-form on $X$. From the exponential sequence and \eqref{restriction} we obtain
\[
 \operatorname{Pic}(X)\simeq H^1(X,\OO_X)\simeq H^1(U,\OO_U)\simeq\operatorname{Pic}(U).
\]
In particular $\operatorname{Pic}(U)$ is a complex vector space, and $K_U$, being nonzero, has infinite order. In our example the space is a line, with the logarithm of the line bundle of the cusp fibre as a basis.

\sub{Cohomology of unordered pairs}As the diagonal in $X^2$ also has codimension three, we may remove it without changing coherent cohomology with locally free coefficients in degrees zero and one. The interchange of the factors now acts freely, so that to pass to the unordered pairs $V=V_X$ we have only to take invariants. In degree one the K\"unneth decomposition gives two copies of $H^1(X,\OO_X)$, and the invariant classes are precisely the pairs $(a,a)$. Thus
\[
 H^0(V,\OO)=\C,\qquad H^1(V,\OO)\simeq H^1(X,\OO)\simeq H^1(U,\OO).
\]

\noindent In extending a holomorphic function we kept its values at every point of the complement. In filling the puncture with a symplectic form we shall allow ourselves to alter the form in a small ball.

\section{Taming forms near a puncture}\label{smooth}
\noindent Given a symplectic form $\omega$ taming the complex structure on $M\setminus\{p\}$, we wish to find a taming form on the whole manifold which agrees with it outside a prescribed neighbourhood $B$ of $p$.

For a K\"ahler form this is Miyaoka's extension theorem \cite[Proposition~A]{Miy}, and Fino and Tomassini have studied the corresponding problem for pluriclosed metrics \cite[Theorem~4.3 and Proposition~4.4]{FT}. Angella and Otiman \cite[Proposition~4.7]{AO} prove that a complex manifold of dimension at least two admits a taming form, also called a Hermitian-symplectic form, if and only if its blow-up at a point does. In proving descent they remove the exceptional divisor and appeal to the work of Fino and Tomassini. We start with an arbitrary taming form on the punctured manifold and give the local argument, including the case of a complex surface.

Let us write the form as a sum of its components of pure type,
\[
             \omega=\eta+\gamma+\overline\eta,\qquad
             \eta=\omega^{2,0},\qquad \gamma=\omega^{1,1}.
\]
Since only $\gamma$ enters the inequality $\omega(v,Jv)=\gamma(v,Jv)>0$, it is only for $\gamma$ that we can hope to obtain a bound from positivity. To recover $\eta$ we use the equation $\dd\omega=0$, which gives
\[
          \pbar\eta=-\partial\gamma,\qquad
          \partial\eta=0,\qquad \partial\pbar\gamma=0 .
\]
The last identity says that $\gamma$ is pluriclosed. Once we have shown that this identity continues to hold across $p$, we shall be able to solve the first equation there and to remove the ambiguity in the solution by Hartogs' theorem.

\begin{proof}[Proof of Theorem~\ref{untamed}, first assertion]
Choose a coordinate ball about $p$ contained in $B$, taking $p$ as the origin. Put $n=\dim_{\C}M$, $t=|z|^2$ and $\dd^c=\tfrac{i}{2}(\pbar-\partial)$, and consider the two forms
\[
                 \beta=\dd\dd^c t,\qquad \lambda=\dd\dd^c\log t .
\]
Up to a constant factor $\beta$ is the Euclidean form, whereas $\lambda$ vanishes in the radial complex direction and is positive on the complex tangent space of each sphere $S_r=\partial B_r$.

\smallskip
\noindent\emph{The mass estimate.}
Give $S_r$ its boundary orientation and put
\[
             A(r)=\int_{S_r}\omega\wedge\dd^c\log t\wedge\lambda^{n-2}.
\]
Only the restriction of $\omega$ to the complex tangent space enters this integral, since $\dd^c\log t$ annihilates that space. The integrand is therefore $\dd^c\log t\wedge\lambda^{n-1}$ multiplied by the mean of the eigenvalues of $\gamma$ relative to $\lambda$ on the complex tangent space. In particular $A(r)>0$.

Applying Stokes' theorem on the annulus $s<|z|<r$ gives
\[
 A(r)-A(s)=\int_{B_r\setminus B_s}\omega\wedge\lambda^{n-1}
          =\int_{B_r\setminus B_s}\gamma\wedge\lambda^{n-1}\geq0.
\]
The first equality uses the closedness of $\omega$, and the second follows on discarding the terms which vanish by type.

We now repeat the calculation with $t$ in place of $\log t$. As the restrictions to $S_r$ of $\dd^c t$ and $\beta$ are $r^2\dd^c\log t$ and $r^2\lambda$, respectively, we obtain for $0<s<r<r_0$
\[
 \int_{B_r\setminus B_s}\gamma\wedge\beta^{n-1}
       =r^{2n-2}A(r)-s^{2n-2}A(s)
       \leq r^{2n-2}A(r_0).
\]
The integral on the left measures the trace of $\gamma$, which, by positivity, bounds the absolute value of each matrix entry. Letting $s$ tend to zero we see that all the coefficients of $\gamma$ are locally integrable across the origin and that the resulting current $\widetilde\gamma$ has mass $O(r^{2n-2})$ in $B_r$.

\smallskip
\noindent\emph{The $\partial\bar\partial$-equation at the origin.}
To prove that $\partial\pbar\widetilde\gamma$ vanishes we test it against a smooth compactly supported form $\phi$ of bidegree $(n-2,n-2)$. Suppose first that $\phi$ has constant coefficients near zero. Then $\pbar\phi$ is supported away from zero, so that by closedness of the original form
\[
 \int\widetilde\gamma\wedge\partial\pbar\phi
          =\int\omega\wedge\dd(\pbar\phi)=0 .
\]

To reduce the general case to this one, choose a smooth cutoff $\chi$ equal to one on $B_1$ and supported in $B_2$, and put
\[
          \phi_r(z)=\phi(z)-\chi(z/r)\big(\phi(z)-\phi(0)\big),
\]
where $\phi(0)$ is the constant form with the given values at zero. Even when both derivatives fall on the cutoff, the factor $\phi(z)-\phi(0)$ saves one power of $r$, so that $\|\partial\pbar(\phi-\phi_r)\|_\infty=O(r^{-1})$. Combining this with the mass estimate on $B_{2r}$ we find that the error in the integral is $O(r^{2n-3})$. It tends to zero even for $n=2$.

\smallskip
\noindent\emph{The component of type $(2,0)$.}
Since $\partial\widetilde\gamma$ is now known to be $\pbar$-closed, the Dolbeault--Grothendieck lemma for currents gives us a $(2,0)$-current $T$ on a smaller ball such that
\[
                       \pbar T=-\partial\widetilde\gamma .
\]
Off the origin $\eta$ satisfies the same equation, so that the distribution coefficients of $T-\eta$ are annihilated there by $\pbar$ and are therefore holomorphic. Subtracting the Hartogs extension of this difference from $T$, we have $T=\eta$ off the origin and $\pbar\partial T=\partial^2\widetilde\gamma=0$ everywhere. Thus $\partial T$ is holomorphic, and as it vanishes off the origin it vanishes identically. We have obtained a real closed current
\[
                 \widetilde\omega=T+\widetilde\gamma+\overline T
\]
which agrees with $\omega$ wherever both are defined, and hence continues by $\omega$ itself to the whole of $M$.

\smallskip
\noindent\emph{Regularisation of the current.}
Choose $\rho>0$ so that $\overline B_{3\rho}$ lies in the smaller ball, and let $\psi$ be a smooth function equal to one on $B_{2\rho}$ and supported in $B_{3\rho}$. For $|a|<1$ and $\varepsilon$ sufficiently small the maps
\[
                z\longmapsto z+\varepsilon\psi(z)a
\]
extend by the identity to diffeomorphisms of $M$. We average the pullbacks of $\widetilde\omega$ against a smooth nonnegative density of integral one supported in $|a|<1$. Since each pullback is closed, the average is closed and agrees with $\omega$ outside $B_{3\rho}$.

On $B_\rho$ we are simply averaging translates. The result is smooth by convolution, and its $(1,1)$-part is strictly positive since $\widetilde\gamma$ is positive definite almost everywhere. On the closed annulus $\rho\leq|z|\leq3\rho$ the maps need no longer be holomorphic, but their images stay away from zero and they tend uniformly in $C^1$ to the identity. By compactness, therefore, all the pullbacks tame $J$ there for small $\varepsilon$. So does their average.
\end{proof}

\sub{Pluriclosed forms on surfaces}On a punctured ball in $\C^2$ the form $\gamma_0=\beta/t$ is positive and pluriclosed, since $|z|^{-2}$ is harmonic there. On the other hand
\[
 \int_{S_r}\dd^c\gamma_0=-\int_{S_r}\dd^c\log t\wedge\lambda\ne0.
\]
Thus by Stokes' theorem there can be no smooth pluriclosed filling agreeing with $\gamma_0$ on an outer annulus. In this dimension a current of bidegree $(2,2)$ supported at a point can be a point mass, so that the support argument in the proof of \cite[arXiv version, Proposition~4.4, pp.~9--10]{FT} requires an extra condition. In the case of a taming form it was the equation $\dd\omega=0$ which, by the test with constant coefficients, excluded precisely this point mass.

\needspace{8\baselineskip}
\pdfbookmark[2]{The cotangent bundle of RP⁶}{cotangent}
\sub{The cotangent bundle of $\RP^6$}Let $X$ again be a complex six-sphere. A taming form on $U_p$ would now give us a symplectic form on $X$, which is impossible by Stokes' theorem. It follows at once that there is no taming form on $V$ either, for its restriction to the pairs $\{p,x\}$ would still be positive on complex lines and hence nondegenerate.

It remains to recognise the smooth manifold $V$. Following Liu, Xia and Xu \cite[Section~3.2]{LXX}, join the two points by a chord of the unit sphere. Its direction gives us a point of $\RP^6$, and for each direction the possible midpoints fill an open six-ball. To identify this ball with the tangent space at the corresponding point we must take account of a sign.

Identify $\R^7$ with the imaginary octonions and write $\times$ for their cross product. For distinct unit vectors $a,b$ put
\[
 m=\tfrac12(a+b),\qquad n=\frac{a-b}{|a-b|},\qquad
 w=\frac{n\times m}{\sqrt{1-|m|^2}}.
\]
The midpoint $m$ lies in $n^\perp=T_nS^6$. Reversing the chord leaves $m$ unchanged, whereas a tangent vector to $\RP^6$ is represented by a pair $(n,w)$ subject to the identification $(n,w)\sim(-n,-w)$. The cross product supplies just the required sign. Since on $n^\perp$ the map $v\mapsto n\times v$ is an isometry whose square is $-1$, we obtain the inverse formulae
\[
 m=-\frac{n\times w}{\sqrt{1+|w|^2}},\qquad
 \{a,b\}=\left\{m\pm\frac{n}{\sqrt{1+|w|^2}}\right\}.
\]
The round metric identifies $T\RP^6$ with $T^*\RP^6$. As the diameters correspond to the zero section, the antipodal pairs form a deformation retract of $V$. This completes the proof of Theorem~\ref{untamed}.

\needspace{10\baselineskip}
\section{Two complex structures on \texorpdfstring{$\CP^3$}{CP³}}\label{cp3}
\noindent In compactifying $U_p$ we may put back the single point $p$, or we may put back one point for each complex direction in which we can approach $p$. In the latter case the points we add form a plane $\PP(T_pX)$ and the compactification is the blow-up
\[
                         Y=\Bl_p X .
\]
In coordinates centred at $p$ the map sending a unit vector to the complex line it spans is the Hopf map $S^5\to\PP^2$. The effect of blowing up is to replace a ball by the disc bundle of $\OO_{\PP^2}(-1)$, with the same five-sphere as boundary. Thus on the underlying oriented manifolds the construction of Hirzebruch and Tosatti \cite[Section~2.2]{LXX} gives
\[
                  Y\cong S^6\mathbin{\#}\overline{\CP}^{\,3}\cong\CP^3 .
\]
The bar indicates reversal of orientation, which in odd complex dimension is effected by complex conjugation \cite[Section~2.2]{Planes}. The obstruction to taming $Y$ found in \cite[Theorem~2.1.1]{Planes} is already present on its open subset $U_p$, as we have seen in Theorem~\ref{untamed}.

For the rest of this section and the next let $X=X(u)$ be as in Theorem~\ref{main}. The circle action gives us a second way of constructing a complex structure on $\CP^3$. Following Liang, Liu and Zhang, we blow up the fixed rational curve $C$ and divide by the involution induced by $-1$ in the circle. Writing $\iota$ for the lifted involution, we obtain
\[
 X\xleftarrow{\ \rho\ }\widehat X=\Bl_C X
   \xrightarrow{\ q\ } Z=\widehat X/\langle\iota\rangle .
\]
Liang, Liu and Zhang \cite[Theorem~1.1]{LLZ} identify the underlying smooth manifold of $Z$ with $\CP^3$. Their argument applies for every admissible $u$, since the circle action, its fixed rational curve and the normal bundle used in the construction are available throughout the family \cite[Section~7, in particular Proposition~7.2]{LMV}.

In place of the exceptional plane we now have a quadric. Indeed, by \cite[Proposition~7.2]{LMV} the normal bundle of $C$ is $\OO(-1)\oplus\OO(-1)$, so that its projectivisation is $\PP^1\times\PP^1$, the two projections recording the point of $C$ and the normal direction there. The involution fixes the quadric pointwise.

\begin{proposition}\label{two}
Neither $Y$ nor $Z$ admits a taming symplectic form. With $e$ the integral class of the exceptional plane on $Y$, we have
\[
 \boxed{\mbc(Y)=\mbc(Z)=D_3+\arr,\qquad
 c_1(Y)=-2e,\qquad c_1(Z)=0.}
\]
On each threefold the first two pages of the Fr\"olicher spectral sequence have total dimensions $12$ and $4$, respectively.
\end{proposition}
\begin{proof}
Blowing up a point adds $\tau+\tau^2$ to the barcode \cite{StBl}, so that the two dots of $X$ become the four dots of projective space and all eight arrows remain. As $H^2(X,\Z)=0$, the formula for the canonical bundle of a blow-up gives $c_1(Y)=-2e$. The restriction of $e$ to the plane is the first Chern class of $\OO(-1)$, whence $\int_Y e^3=1$.

\smallskip
\noindent\emph{The branch quadric.}
The circle acts freely off $C$, and along $C$ the involution acts by $-1$ in each normal direction. In a blow-up chart it therefore fixes the ratio of the two normal coordinates and changes the sign of the remaining transverse coordinate. Thus $Z$ is smooth, and near the exceptional divisor $E=\PP(N_{C/X})$ the quotient map takes the form $(z,w)\mapsto(z^2,w)$, where $w$ gives coordinates on $E$. In particular $q$ identifies $E$ with $B=q(E)$ and $q^*B=2E$. As the normal bundle of $E$ is the tautological line $\OO(-1,-1)$, that of $B$ is $\OO(-2,-2)$.

Now $\rho$ and $q$ have the same Jacobian divisor $E$. Cancelling it gives the isomorphisms
\[
                q^*K_Z\simeq K_{\widehat X}(-E)\simeq\rho^*K_X
\]
induced by the two Jacobian maps \cite[Proposition~5.7.1]{Planes}. Both maps commute with the involution, a fact we shall use in Section~\ref{compare}. For the moment we need only observe that $q^*c_1(Z)=0$, and hence, since $q_*q^*=2$ and $H^2(Z,\Z)$ has no torsion, $c_1(Z)=0$ \cite[Proposition~4.2]{LLZ}.

\smallskip
\noindent\emph{Descent of invariant forms.}
In the same coordinates the coefficients of an invariant holomorphic form are even in $z$ except in the terms containing $\dd z$, where they are odd. Putting $s=z^2$ and observing that $z\,\dd z=\dd s/2$, we see that every invariant form descends holomorphically. Thus
\[
                 \Omega_Z^j=(q_*\Omega_{\widehat X}^j)^\iota .
\]
Since $q$ is finite and averaging is exact, passage to cohomology identifies the first page for $Z$ with the invariant part of the first page for $\widehat X$. Complex conjugation gives the corresponding identification for the other first page.

In the blow-up formula the extra summand comes from $C$ by way of $E$, and hence is fixed by the involution. To see its effect on the classes from $X$ it is convenient to consider the whole circle. As the circle preserves the cusp divisor $W$, it fixes the unique logarithm $\alpha$ of $\OO_X(W)$ and its differential $x$. It also preserves the line $\C y$, the simple root of the cubic in Theorem~\ref{ring}. If the circle acts on $y$ by a character $\chi$, it acts on $z=d_1y$ by the same character, and the invariance of the nonzero integral $\int_X\alpha yz$ gives $\chi^2=1$. By connectedness $\chi=1$.

We have thus accounted for every generator of the Dolbeault algebra, so that the involution fixes the pullbacks from $X$ as well as the exceptional summand. By conjugation it fixes the other first page too. It follows that $q^*$ is an $E_1$-equivalence and
\[
 \mbc(Z)=\mbc(\widehat X)=\mbc(X)+\tau\mbc(C)=\mbc(X)+\tau+\tau^2 .
\]
In each case the four horizontal arrows contribute eight endpoints on $E_1$ and none on $E_2$, giving the asserted dimensions.

Finally, if $F$ is a smooth torus fibre of $X$, its lift to $\widehat X$ misses $E$, so that $q$ is locally biholomorphic along it. A taming form on $Z$ would therefore pull back to a symplectic form on $F$. Now $H^2(\widehat X,\R)$ is generated by the class of $E$, since $H^2(X,\R)=0$ and $C$ is connected, and this class restricts to zero on $F$. Once more we should have an exact symplectic form on a compact manifold.
\end{proof}

\sub{Uniqueness of the exceptional plane}The first Chern class distinguishes $Y$ and $Z$ from one another and from standard projective space, where $c_1$ is four times the hyperplane class. From $Y$ alone we can in fact recover the sphere and the point we blew up.

For there is only one exceptional plane. A second would also have cube one and hence the same integral class $e$, since $H^2(Y,\Z)\simeq\Z$. Its defining section would then restrict to a nonzero section of $\OO(-1)$ on the first plane, which is impossible. Every biholomorphism between two point blow-ups therefore identifies their open complements and so, by Proposition~\ref{point}, gives an isomorphism of the pointed spheres. Conversely, every such isomorphism lifts \cite[Theorem~2.1.1]{Planes}. In particular the disc of inequivalent punctures in Section~\ref{moving} gives a disc of inequivalent blow-ups \cite[Corollary~5.6.1]{Planes}.

\sub{Persistence of the exceptional plane}If we vary the complex structure in a family, the plane deforms locally with the threefold, since its normal bundle has vanishing $H^1$, and the deformation is unique since $H^0$ vanishes as well. The difficulty lies in continuing the plane over the whole family.

To see how this is done in \cite[Sections~3--5]{Planes}, consider a disc of parameters. Any limit of the planes as compact cycles is again an exceptional plane, and hence by Bishop's compactness theorem the only way to lose the plane would be for its volume to tend to infinity.

It is here that the Picard group enters the argument. On dividing the line bundle of the moving plane by a reference bundle we obtain holomorphic coordinates $z(b)$ in a local description of the Picard group. For a smooth family of Gauduchon metrics the volume has the form
\[
 V(b)=a(b)+\operatorname{Re}\bigl(\lambda(b)\cdot z(b)\bigr),
 \qquad \|z(b)\|\leq C(1+V(b))
\]
by the degree formula and \cite[Proposition~4.3.1]{Planes}. As the coefficients $a,\lambda$ are smooth across a putative boundary point $b_0$, the error in replacing $\lambda(b)$ by $\lambda(b_0)$ is $o(V(b))$ as $b$ tends to $b_0$, and in particular is at most $V(b)/2$ near $b_0$ once the volume is large. The reciprocal of $\lambda(b_0)\cdot z(b)$ then has positive real part and extends continuously by zero over the missing parameters. By Rad\'o's theorem the extension is holomorphic, and its real part would attain its minimum at $b_0$.

The full result \cite[Theorem~1.1]{Planes} applies to a proper holomorphic submersion over a connected complex manifold with fibres of oriented smooth type $\CP^3$. The presence of an exceptional plane in a single fibre gives a family of planes which can all be contracted simultaneously.

In the scissors ring, on the other hand, the choice of centre disappears, for we have
\[
                      [Y]-[\PP^2]=[U_p]=[X]-1 .
\]
We shall meet the same difference $[Y]-[X]=\LL+\LL^2$ again when we cut up the cusp fibre.

\section{Dolbeault algebras and anticanonical systems}\label{compare}
\noindent The first page carries a multiplication, and it might seem that by taking the cube of the exceptional divisor and integrating we could tell whether the centre of the blow-up was a point or a curve. The two integrals are indeed different. To use them, however, we should have to recognise the exceptional classes in the algebra.

\begin{proposition}\label{products}
The differential bigraded algebras $(E_1(Y),d_1)$ and $(E_1(Z),d_1)$ are isomorphic over $\C$. Both are obtained from the algebra of Theorem~\ref{ring} by adjoining a generator $e$ of bidegree $(1,1)$ with
\[
 d_1e=0,\qquad e\alpha=ex=ey=ez=0,\qquad e^3=\alpha yz .
\]
\end{proposition}
\begin{proof}
Since $q^*$ identifies the algebra of $Z$ with that of $\widehat X$, we have only to compare the two blow-ups. Keep the letters $\alpha,x,y,z$ for the classes pulled back from $X$ and, for the moment, let $e$ denote the Dolbeault class of the exceptional divisor on either blow-up. As it has a closed curvature representative, $d_1e=0$. Restricting to the exceptional divisor gives
\[
 \int_Y e^3=1,\qquad \int_{\widehat X}e^3=-\deg N_{C/X}=2 .
\]
In the second integral we are squaring the first Chern class of $\OO(-1,-1)$ on the quadric. Since every $(2,2)$-class from $X$ restricts to zero on the centre and hence pairs trivially with $e$, the nonvanishing of the cube shows that $e^2$ lies outside the space of pullbacks. Together $e$ and $e^2$ account for the two extra dimensions in the blow-up formula.

The classes $\alpha,x,z$ all restrict to zero on either centre. For $\alpha$ this follows from $H^1(C,\OO_C)=0$, for $x$ from $x=d_1\alpha$, and for $z$ from its bidegree. The projection formula therefore gives $e\alpha=ex=ez=0$.

It remains to arrange that $ey=0$. By Serre duality it suffices to pair this product with $x,y,e$, and the first pairing already vanishes. We can make the other two vanish and restore the relation $y^3=0$ by three successive changes of generators, choosing in each column the scalar for which the integral beneath it vanishes.
\[
 \begin{array}{c@{\qquad}c@{\qquad}c}
 y\gets y+\lambda e & e\gets e+\mu x & y\gets y+\nu x\\[2pt]
 \int ye^2=0 & \int ey^2=0 & \int y^3=0 .
 \end{array}
\]
Each equation is linear in the new scalar, with coefficients $\int e^3$, $\int xy^2$ and $3\int xy^2$, respectively, all nonzero. Since $xe=x^2=0$, the two integrals $\int e^3$ and $\int xy^2$ stay fixed and each substitution preserves the vanishings already obtained. Thus $ey=0$.

The substitutions also preserve $d_1y=z$, $xy=2\alpha z$ and the top product $\alpha yz$, and the remaining relations follow from the vanishings above and the bidegrees. We can now rescale $e$ to make $e^3=\alpha yz$. The ten monomials of Theorem~\ref{ring}, together with $e,e^2$, span the resulting algebra and hence form a basis, since its dimension is twelve.
\end{proof}

\noindent To distinguish the two manifolds we can count the sections of powers of the anticanonical bundle. On the point blow-up the count even tells us whether $p$ lies on the fibre of multiplicity four.

\begin{proposition}\label{anti}
For $m\ge1$ write $2m=4k+r$ with $0\le r<4$. Then
\[
 h^0(Y,K_Y^{-m})=\begin{cases}1&p\in S_4,\\0&p\notin S_4,\end{cases}
 \qquad h^0(Z,K_Z^{-m})=k+1 .
\]
\end{proposition}
\begin{proof}
By Section~\ref{period} we have $K_X^{-m}=\OO_X(2mS_4)$, and as $4S_4=f^*(1)$ the projection formula and \eqref{coarse} identify its sections with the pullbacks of the sections of $\OO_{\PP^1}(k)$ multiplied by the canonical section of $\OO_X(rS_4)$. Their divisors are precisely
\[
                   rS_4+f^*D,\qquad D\ge0,\quad\deg D=k .
\]

On blowing up $p$ the canonical divisor acquires twice the exceptional plane, so that the sections we can keep are exactly those vanishing to order at least $2m$ at $p$. Off $S_4$ the order is at most $3k$, even at a triple point of $W$, and $3k<2m$. On $S_4$, however, the order is $r+4\operatorname{mult}_1D$. Thus the only possibility is $D=k[1]$, and this occurs precisely when $p\in S_4$.

For $Z$ we have to take invariants. The equivariant isomorphism $q^*K_Z\simeq\rho^*K_X$ identifies the sections of $q^*K_Z^{-m}$ with those of $K_X^{-m}$, since $\rho_*\OO_{\widehat X}=\OO_X$. The section $\sigma$ of $K_X^{-1}$ with divisor $2S_4$ is an eigenvector for the involution, and we can read off its eigenvalue at any point of $C$. There the section is nonzero and the involution has determinant $1$, so $\sigma$ is invariant. Dividing any section of $K_X^{-m}$ by $\sigma^m$ gives a meromorphic function pulled back from the base, on which the involution acts trivially. Hence all $k+1$ sections descend.
\end{proof}

\noindent Already for $K^{-2}$ we obtain the dimensions $2$ on $Z$, $1$ on $Y$ when $p\in S_4$, and $0$ on $Y$ otherwise.

The exceptional plane over $p$ contributed two new dots to the barcode. As we let the point vary over $X$, each of these dots will give us a copy of the whole barcode of $X$.

\needspace{11\baselineskip}
\pdfbookmark[0]{III. Reconstruction from unordered pairs}{part-three}
\phantomsection\label{partthree}
\division{III. Reconstruction from unordered pairs}

\section{The Hilbert square and its exceptional divisor}\label{hilbert}
\noindent The interchange of the two factors of $M\times M$ fixes precisely the diagonal. As it acts by $-1$ on the normal bundle of the diagonal, it preserves every line in each fibre and so, on blowing up, fixes the whole exceptional divisor pointwise.

This observation allows us to apply Stelzig's blow-up formula \cite{StBl} to obtain both identities of Theorem~\ref{hilb}. We shall then see how to read each of them backwards.

\sub{The graded symmetric square}If $A$ is a sum of zigzags with nonnegative multiplicities, regarded as a double complex, we write $\Sq A$ for the barcode of the part of $A\otimes A$ fixed by
\[
             a\otimes b\longmapsto(-1)^{|a||b|}b\otimes a ,
\]
where $|a|$ denotes total degree. The sign is the one we obtain on interchanging two forms in an exterior product. Adding squares to $A$ has no effect, since every tensor product with a square vanishes on both first pages by K\"unneth and taking invariants is exact by averaging.

In the tensor square of $A\oplus B$ the two mixed terms are interchanged, so that projection onto $A\otimes B$ identifies the invariant part of their sum with this one summand. Thus
\[
                     \Sq(A+B)=\Sq A+AB+\Sq B .
\]

\sub{The ramification and branch divisors}For a connected compact complex manifold $M$ of dimension $n\ge2$ put $\widetilde P=\Bl_\Delta(M\times M)$ and let $\iota$ be the involution induced by the interchange. The quotient map
\[
                    q:\widetilde P\longrightarrow M^{[2]}
\]
takes the exceptional divisor $E$ isomorphically onto the locus of double points, both divisors being copies of $\PP(T_M)$. To see why the map has degree two off $E$ and is simply branched along it, let us follow the two points as they approach one another.

In a coordinate ball write the ordered pair as $a+zb$, $a-zb$, where $b_j=1$ in the chosen blow-up chart. Interchanging the points leaves the midpoint $a$ and the direction $b$ fixed and replaces $z$ by $-z$. If $u$ denotes the coordinates centred at $a$, the equations
\[
             u_i=b_i u_j\quad(i\ne j),\qquad u_j^2=s,\qquad s=z^2
\]
describe the unordered pair when $s\ne0$, and at $s=0$ the algebra still has basis $1,u_j$. The two points have coalesced into a double point with tangent direction $b$.

Conversely, given any length-two analytic subspace of the ball, we can recover the coordinates of the midpoint by taking half the traces of multiplication by the original coordinates in its two-dimensional algebra. The $u_i$ then lie in the one-dimensional space of elements of trace zero and must span it, since together with $1$ they generate the algebra. Thus they are multiples of any nonzero $u_j$, and by Cayley--Hamilton $u_j^2$ is a scalar. As these operations are holomorphic in families wherever $1,u_j$ form a basis, we obtain the asserted local description of $q$ in every dimension \cite[Section~1.1]{LXX}.

\begin{proof}[Proof of \eqref{eq:hilb} and \eqref{eq:conf}]
At a branch point an invariant smooth function need not descend to a smooth function. For example $|z|^2$ becomes $|s|$ downstairs. For holomorphic forms, however, we have
\[
              (q_*\Omega^p_{\widetilde P})^\iota=\Omega^p_{M^{[2]}} .
\]
Indeed, as in Section~\ref{cp3}, the coefficients of terms without $\dd z$ are even in $z$, while those of terms containing $\dd z$ are odd, and $z\,\dd z=\dd s/2$. Since $q$ is finite we can compute cohomology upstairs by taking cohomology of the direct image, and averaging then identifies Dolbeault cohomology downstairs with the invariant part upstairs. Conjugation gives the corresponding assertion for the rows, so that
\[
                 q^*:\mathcal A_{M^{[2]}}\longrightarrow
                      \mathcal A_{\widetilde P}^\iota
\]
is an $E_1$-equivalence.

\smallskip
\noindent\emph{The blow-up formula.}
Let $\pi:\widetilde P\to M^2$ be the blow-up and $\rho:E\to M$ the projection. Of the two components of Stelzig's comparison \cite{StBl}, the first pushes forms forward by $\pi$ to currents on $M^2$, while the second restricts them to $E$ modulo $\rho^*\mathcal A_M$. Both operations commute with the involution, and hence we may take invariants in the comparison.

In the first component we may replace currents by forms, since the inclusion is an equivariant $E_1$-equivalence. The exterior product gives the K\"unneth isomorphism on both first pages with precisely the sign computed above for the interchange, and hence the invariant part contributes $\Sq\mbc(M)$.

On the second component the involution acts trivially, for the exceptional divisor is fixed pointwise. By the projective bundle formula the powers $1,\xi,\ldots,\xi^{n-1}$ of the relative hyperplane class on $E$ give $n$ copies of the barcode of $M$, shifted successively by $(1,1)$. The first copy disappears on passing to the quotient by $\rho^*\mathcal A_M$, leaving the contribution
\[
                    J_n\mbc(M),\qquad J_n=\tau+\cdots+\tau^{n-1}.
\]
This proves \eqref{eq:hilb}.

\smallskip
\noindent\emph{The complement of the branch divisor.}
To pass to distinct pairs we remove the whole divisor of double points and hence subtract all $n$ copies. The $n-1$ shifted copies cancel, leaving
\[
 \barc([V_M])=\Sq\mbc(M)-\mbc(M)=\Sq\big(\mbc(M)-1\big).
\]
The last equality follows on writing $\mbc(M)=1+B$ and expanding $\Sq(1+B)$. Thus to deduce \eqref{eq:conf} from \eqref{eq:hilb} we need only additivity, without any assumption about the motivic measure of a general symmetric power.
\end{proof}

\section{Reconstruction by total degree}\label{recovery}
\noindent In the expansion $\Sq(1+B)=1+B+\Sq B$ the middle term gives us back $B$ itself. If $B$ begins in positive degree we can read off its lowest terms before the products in $\Sq B$ begin to contribute. In passing to distinct pairs we lose the constant, but we can still pair with the volume class and begin at the other end.

\sub{The lower and upper degrees of a zigzag}There is a small point about the meaning of degree here. Consider the zigzag
\[
                 (1,0)\longleftarrow(0,0)\longrightarrow(0,1).
\]
Although the zigzag passes through the origin, its middle vertex contributes to neither first page. Taking cohomology up the columns leaves only $(1,0)$, and taking it along the rows only $(0,1)$, so that for our purposes the zigzag lies entirely in degree one.

Accordingly, for any zigzag $Z$ we write $\degreepair{Z}$ for the set of total degrees occurring on at least one of its two first pages, and put
\[
 \ell(Z)=\min\degreepair{Z},\qquad u(Z)=\max\degreepair{Z}.
\]

\begin{lemma}\label{endpoint}
If $Z$ is a zigzag summand of $Z_1\otimes Z_2$, then
\[
 \ell(Z)\ge\ell(Z_1)+\ell(Z_2),\qquad
 u(Z)\le u(Z_1)+u(Z_2).
\]
The same bounds hold for summands of $\Sq Z_1$ on putting $Z_2=Z_1$.
\end{lemma}
\begin{proof}
By K\"unneth each degree on the first page of a tensor product is a sum of degrees on the corresponding first pages of the factors, whether we take the cohomology of the columns or of the rows first. No new degree can appear on passing to a direct summand, in particular to the image of the averaging projector.
\end{proof}

\begin{proof}[Completion of the proof of Theorem~\ref{hilb}]
The inclusion of the constants and evaluation at a point split off the unit dot, just as a volume form of integral one and integration split off the top dot $\tau^n$. On each first page the space in degree zero is one-dimensional by compactness and connectedness, and so is the space in degree $2n$ by Serre duality. Thus
\[
       \mbc(M)=1+R+\tau^n,\qquad
       1\le\ell(Z)\le u(Z)\le 2n-1\quad\text{for each summand $Z$ of $R$}.
\]
We can already recover $n$ from either formula of Theorem~\ref{hilb}. Pairing the volume class with itself gives the dot $\tau^{2n}$, and no other term reaches degree $4n$, by Lemma~\ref{endpoint}.

\smallskip
\noindent\emph{Ascending induction.}
For the Hilbert square, on putting $B=R+\tau^n$ in \eqref{eq:hilb}, we have
\[
                 \mbc(M^{[2]})=1+J_n+B+J_n B+\Sq B .
\]
Suppose we have recovered the summands of $B$ with $\ell<k$ and consider the terms on the left with $\ell=k$. We know the contribution of $J_n B$ to these terms, since each term of $J_n$ raises degree. We also know the contribution of $\Sq B$, for if one factor has $\ell\ge k$ the product has lower degree at least $k+1$ since the other factor begins in positive degree. On subtracting these contributions and those of $1+J_n$ we are left with precisely the summands of $B$ with $\ell=k$. We take $k=1,\ldots,2n$ in turn.

\smallskip
\noindent\emph{Descending induction.}
For the space of distinct pairs, by \eqref{eq:conf}, we have
\[
                    \barc([V_M])=\tau^{2n}+\tau^n R+\Sq R .
\]
Suppose we have recovered the summands of $R$ with $u>k$ and consider the terms on the left with $u=2n+k$. We know the contribution of $\Sq R$ to these terms, for if one factor has $u\le k$ the upper degrees of the two factors add up to at most $k+2n-1$. On subtracting this contribution and translating the remaining zigzags back by $(n,n)$ we are left with precisely the summands of $R$ with $u=k$. This time we take $k=2n-1,\ldots,1$ in turn.
\end{proof}

\noindent In Section~\ref{countopen} we shall carry out the second induction for the forty arrows of $V$. For the Hilbert square there is a related geometric result of Liu, Xia and Xu \cite[Theorem~3.1]{LXX}. Among connected compact complex manifolds of dimension at least three whose canonical bundle has nonnegative degree on every compact irreducible curve, the Hilbert square determines the manifold up to biholomorphism. On a complex six-sphere every such degree is zero, since $H^2(S^6,\Z)=0$.

\section{A complex structure on \texorpdfstring{$\CP^6$}{CP⁶}}\label{cp6}
\noindent In blowing up a point of a complex six-sphere $X$ we inserted a single projective plane. In the Hilbert square $H=X^{[2]}$ there is one such plane over each point of $X$, and together the planes form a divisor. Liu, Xia and Xu \cite[Theorem~1.1]{LXX} identify the underlying smooth pair
\[
                 (H,\PP(T_X))\simeq_{\rm diff}(\CP^6,Q^5),
\]
where $Q^5$ is a smooth quadric. On a line in one of the planes the first Chern class of $H$ has degree $3-2=1$. The tangent bundle of the plane contributes $3$ and the directions along the base contribute zero. The normal bundle of the divisor contributes $-2$, for the map $s=z^2$ of Section~\ref{hilbert} squares the tautological normal line of the blow-up. Thus, as observed in \cite[Section~1.1]{LXX}, $c_1(H)$ is primitive, whereas on ordinary projective space the first Chern class is seven times the hyperplane class. Liu, Xia and Xu also prove that no symplectic form tames $H$ \cite[Theorem~5.1]{LXX}, a fact which follows here by restriction to $V$ and Theorem~\ref{untamed}.

For any $X$ of Theorem~\ref{main} the two dots of $X$ account for all seven dots of $H$. Indeed in Theorem~\ref{hilb} they give
\[
          1+\tau^3+\tau^6+(\tau+\tau^2)(1+\tau^3)=D_6 .
\]
We have obtained the entire barcode of ordinary projective space before using a single arrow.

\sub{Products of arrows}Recall that $\arr=(1+\tau)(T_{01}+\tau T_{00})$ is the sum of the eight arrows of $X$. Since the tensor product of a horizontal arrow with a vertical one is a square, we need only work with the four horizontal arrows and transpose the answer at the end.

Two distinct horizontal arrows with sources $s,t$ contribute their tensor product, an exact row of dimensions $1,2,1$ which splits into two arrows with sources $s+t$ and $s+t+(1,0)$. In pairing an arrow $e\mapsto f$ with itself we must take account of parity. If $e$ is even we get $e^2\mapsto 2ef$, since $f^2=0$. If $e$ is odd we get $ef\mapsto f^2$, since $e^2=0$. The source is therefore $2s$ in the first case and $2s+(1,0)$ in the second.

Each of the four arrows occurs once with each dot and once in each of the two exceptional summands, giving sixteen arrows. The six pairs of distinct arrows give twelve more, and the four repeated pairs give four. Thus we have thirty-two horizontal arrows and as many vertical ones.

\sub{The source polynomial}If we represent a source $(p,q)$ by the monomial $u^pv^q$ and put $t=uv$, the source polynomial for $X$ is $F(u,v)=v(1+u)(1+t)$. The expression $\tfrac12(1+u)F^2$ counts the pairs of distinct arrows correctly, but gives a repeated source $(p,q)$ the weight $\tfrac12(1+u)$ at $(2p,2q)$. The required weight is $1$ or $u$ according as $p+q$ is even or odd, and hence the correction is $\tfrac12(1-u)(-1)^{p+q}$. Including also the translates contributed by the dots and the exceptional divisor, we obtain
\begin{align*}
 F_H(u,v)&=(1+t+t^2+t^3)F+
 \tfrac12\left((1+u)F^2+(1-u)F(-u^2,-v^2)\right)\\
 &=v(1+u)\big(1+4t+4t^2+4t^3+t^4+vt+ut^2\big).
\end{align*}
Writing $f_{pq}=[u^pv^q]F_H$, we have $\mbc(H)=D_6+\sum f_{pq}T_{pq}$. On taking $\pbar$-cohomology we lose the vertical arrows and retain both ends of each horizontal one, so that the Dolbeault polynomial is $\sum_{i=0}^6t^i+(1+u)F_H$.
\begin{center}
\begin{minipage}{\linewidth}\centering
\setlength{\tabcolsep}{8pt}\renewcommand{\arraystretch}{1.06}
\begin{tabular}{c|rrrrrrr}
$q\backslash p$&0&1&2&3&4&5&6\\\hline
6&0&0&0&0&0&0&1\\
5&0&0&0&0&1&3&1\\
4&0&0&0&4&9&4&0\\
3&0&1&6&11&6&1&0\\
2&0&4&9&4&0&0&0\\
1&1&3&1&0&0&0&0\\
0&1&0&0&0&0&0&0
\end{tabular}

\smallskip
{\small\textsc{Table 2.} Dolbeault dimensions of the Hilbert square of the period threefold.}
\end{minipage}
\end{center}
\noindent The entries add up to $71$, a sum we can check without computing a single bidegree. Of the ten basis vectors of $E_1(X)$ six are even and four odd, so their graded symmetric square has dimension $\binom72+6\cdot4+\binom42=51$. The two exceptional summands add twenty. On the next page only the seven dots remain.

The difference $71-7$ has a spectral interpretation as well. For any Hermitian metric exactly sixty-four positive eigenvalues of the Laplacian of $\pbar+h\partial$, counted with multiplicity, tend to zero as $h\downarrow0$, and each vanishes to order two. We give the proof and the count by degree in Appendix~\ref{spectra}.

\sub{The obstruction to a point blow-up}If we could obtain the smooth $\CP^6$ by blowing up a point on a compact complex sixfold $N$, removing the five extra cohomology classes of the blow-up would leave $N$ with the rational cohomology of $S^{12}$. Thus $c_1,\ldots,c_5$ would vanish rationally and $\int_N c_6=2$. On subtracting six trivial bundles from $T_N$ we remove the rank term in Hirzebruch--Riemann--Roch. Newton's identities give $\operatorname{ch}_6(T_N)=-6c_6/6!$, and hence
\[
 \chi(T_N)-6\chi(\OO_N)=\int_N\operatorname{ch}_6(T_N)=-\frac{2}{5!}.
\]
But the left hand side is an integer.

\section{Five entries of the Fr\"olicher sequence}\label{five}
\noindent For an arbitrary complex six-sphere $X$, four entries in the Hodge table of its Hilbert square almost suffice to recover the barcode of $X$. We need just one more number, this time from the second page, to separate the two ranks $c$ and $v$ of Section~\ref{generalSection}.

\begin{corollary}\label{fiveentries}
The barcode $\mbc(X)$ is determined by the following five dimensions on $H=X^{[2]}$,
\[
 g=h^{0,1}(H),\quad b=h^{1,0}(H),\quad j=h^{2,0}(H),\quad
 k=h^{1,1}(H),\quad l=\dim E_2^{0,2}(H).
\]
One of the six ranks of Theorem~\ref{general} is $b$ itself. The others are
\[
 \begin{aligned}
 u&=j-b-\tbinom{b}{2},& v&=l-\tbinom{u}{2},\\
 a&=g-u,& c&=g-1-v,\qquad d=k-1-bg-a.
 \end{aligned}
\]
\end{corollary}
\begin{proof}
On every page $r\ge1$ we have the decomposition
\[
 E_r(H)\simeq \Sym^2_{\mathrm{gr}} E_r(X)
 \ \oplus\ E_r(X)(1,1)\ \oplus\ E_r(X)(2,2),
\]
where $(i,i)$ denotes translation by $(i,i)$. For $r=1$ this is the calculation of Section~\ref{hilbert}, and we pass from one page to the next by applying K\"unneth to the page differential, since taking invariants commutes with taking cohomology.

In total degree one we can only pair a class with the unit, so that $g=h^{0,1}(X)$ and $b=h^{1,0}(X)$. In bidegree $(2,0)$ we must also count pairs of classes of type $(1,0)$, which contribute an exterior square as the classes are odd. In bidegree $(1,1)$ we can pair types $(1,0)$ and $(0,1)$, and there is one further class, the unit in the first exceptional summand. Thus
\[
 j=h^{2,0}(X)+\binom b2,\qquad k=h^{1,1}(X)+bg+1 .
\]

Now $E_2^{0,1}(X)$ and $E_2^{0,2}(X)$ both vanish on passing to the third page, and since neither admits an incoming differential their dimensions are the ranks $u,v$ of the outgoing differentials. To obtain type $(0,2)$ on $E_2(H)$ we can either pair the second space with the unit or take the exterior square of the first, whence $l=v+\binom u2$. Substitution in Theorem~\ref{general}, with $h^{0,2}(X)=g-1$, gives the stated formulae.
\end{proof}

\sub{The period family}For the Hilbert square of the period threefold we read the first four entries from Table~2, and as the second page consists of diagonal dots we have $l=0$. Thus
\[
 (g,b,j,k,l)=(1,0,0,3,0)\quad\Longrightarrow\quad
 (a,b,c,d,u,v)=(1,0,0,1,0,0).
\]
We shall now recover the same eight arrows of $X$ after removing the whole divisor of tangent directions.

\section{The virtual barcode of distinct pairs}\label{countopen}
\noindent Take again a sphere $X$ of Theorem~\ref{main}. Removing the exceptional plane from $Y$ costs us three dots, whereas in removing $\PP(T_X)$ from $H$ we lose three copies of the very barcode we wish to recover. Indeed
\[
 \barc([V])=\mbc(H)-(1+\tau+\tau^2)\mbc(X)=\tau^6+\tau^3\arr+\Sq\arr .
\]
Six dots and twenty-four arrows disappear, leaving one dot and forty arrows. With the notation of Section~\ref{cp6} we obtain
\begin{align*}
 F_V(u,v)&=F_H(u,v)-(1+t+t^2)F(u,v)\\
 &=v(1+u)\big(2t+2t^2+3t^3+t^4+vt+ut^2\big).
\end{align*}
As a check we find $F_V(1,1)=20$, and each horizontal arrow has a vertical transpose.

\sub{Inversion of the source polynomial}Suppose now that we are given only this virtual barcode. The top dot $\tau^6$ tells us that $\dim X=3$, and on writing $\mbc(X)=1+\tau^3+R$ we have to separate $\tau^3R$ from $\Sq R$. Since both terms have nonnegative multiplicities, any dot or longer zigzag in $R$ would still be visible after translation by $(3,3)$. There are none, so we need only look for arrows.

For a horizontal arrow the upper degree $u$ of Section~\ref{recovery} is the total degree of its target. In row $k$ of the table we list the \emph{sources} of those horizontal arrows whose \emph{targets} have degree $6+k$. By Lemma~\ref{endpoint} every pair contributing to the third column is known from earlier rows. To obtain the last column we subtract the third from the second and translate the remaining sources back by $(3,3)$. A coefficient indicates multiplicity.
\begin{center}
\begin{minipage}{\linewidth}\centering
\renewcommand{\arraystretch}{1.17}
\begin{tabular}{@{}clll@{}}
\toprule
$k$ & Observed sources & Contribution of $\Sq R$ & Recovered in $R$\\
\midrule
$5$ & $(5,5)$ & none & $(2,2)$\\
$4$ & $(4,5)$ & none & $(1,2)$\\
$3$ & $3(4,4)$ & $2(4,4)$ & $(1,1)$\\
$2$ & $3(3,4),\ (4,3)$ & $2(3,4),\ (4,3)$ & $(0,1)$\\
$1$ & $3(3,3)$ & $3(3,3)$ & none\\
\bottomrule
\end{tabular}
\end{minipage}
\end{center}
\noindent Consider, for example, the three arrows starting at $(4,4)$. Pairing $(2,2)$ with itself accounts for one. Pairing $(2,2)$ with $(1,2)$ gives the two sources $(3,4)$ and $(4,4)$, accounting for a second. The third must therefore be the translate of $(1,1)$. The five rows account for twelve of the twenty horizontal arrows of $V$. This suffices to recover the four horizontal arrows of $R$ and hence, by transposition, the other four. Thus $R=\arr$. The eight remaining horizontal arrows of $V$ all come from $\Sq R$ and have sources $2(1,2)$, $2(2,2)$, $(1,3)$ and $3(2,3)$.

\sub{The standard affine complements}If we remove the same smooth submanifolds from projective space with its usual complex structure we obtain the affine varieties $\C^3$ and $\PP^6\setminus Q^5$. To recognise the cotangent bundle in the second example, write $Q^5=\{z\cdot z=0\}$ and normalise a representative of a point in the complement by $z\cdot z=1$. Separating real and imaginary parts gives
\[
 z=\sqrt{1+|w|^2}\,n+iw,\qquad n,w\in\R^7,\quad |n|=1,\quad n\perp w.
\]
The only ambiguity is $(n,w)\sim(-n,-w)$, just as in Section~\ref{smooth}, and the round metric identifies the quotient with $T^*\RP^6$.

Since the quadric has one cell in each complex dimension from zero to five, the two complements have classes $\LL^3$ and $\LL^6$. Each has a single dot for its virtual barcode and admits an exact K\"ahler form by restriction from an affine embedding. On the same two smooth manifolds the spaces $U$ and $V$ of Theorem~\ref{untamed} have eight and forty arrows respectively, and neither admits a taming form.

\needspace{11\baselineskip}
\pdfbookmark[0]{IV. Complex structures with the same barcode}{part-four}
\phantomsection\label{partfour}
\division{IV. Complex structures with the same barcode}

\section{Fibre classes and Kodaira dimension}\label{cuts}
\noindent Having recovered the eight arrows on $X$ from the forty on the space of pairs, let us see how they are related to the fibration $f:X\to\PP^1$ of the period threefold of Theorem~\ref{main}.

When we blow up a point $p$ of $X$ we replace it by a plane, and the change this makes in the analytic scissors ring can be described in terms of a single fibre of $X$. In fact
\[
                         [\Bl_p X]-[X]=[W],
\]
where $W$ is the fibre over infinity. The choice of $p$ is immaterial.

\sub{The exceptional fibres}The left hand side is $\LL+\LL^2$, where $\LL=[\C]$. To calculate the right hand side recall the hexagon of Figure~2. The normalisation map $\widetilde W\to W$ is an isomorphism on the open torus, identifies the six open sides in pairs and sends the six vertices to two points. Hence
\[
              [W]=(\LL-1)^2+3(\LL-1)+2=\LL+\LL^2 .
\]
Although the other two exceptional fibres have multiplicities three and four, in cutting up $X$ we count each reduced surface just once. Both $S_3$ and $S_4$ are bielliptic and hence K\"ahler, with irregularity one, geometric genus zero and topological Euler characteristic zero. Thus $h^{1,1}=2$. Writing $\DD_{pq}$ for the dot in bidegree $(p,q)$, we obtain
\[
 \barc([S_3])=\barc([S_4])=(1+\tau)(1+\tau+\DD_{10}+\DD_{01}).
\]

\sub{The smooth part of the fibration}On removing the three exceptional fibres we are left with $X^\circ=f^{-1}(\PP^1\setminus\{0,1,\infty\})$. Subtracting the three contributions gives
\[
 \barc([X^\circ])=\barc([X])-(\tau+\tau^2)-2(1+\tau)(1+\tau+\DD_{10}+\DD_{01}).
\]
The cusp accounts for the whole Euler characteristic of $X$, and yet we can remove it, together with the two multiple fibres, without losing a single one of the eight arrows. Each fibre of $X^\circ$ is a torus, whose barcode consists entirely of dots, and the virtual barcode $\tau-2$ of the base is itself a difference of dots. It follows that even in the scissors ring the class of this smooth family differs from the product of the classes of the base and a fibre.

\sub{Specialisations at $\tau=0$ and $\tau=1$}As we shall see in Appendix~\ref{stable}, the arrows survive bimeromorphic modifications of smooth compact threefolds. On setting $\tau=0$ we lose every arrow which can be shifted one place down and to the left without leaving the first quadrant. Two remain,
\[
 \barc([X])\equiv 1+\HH_{01}+\VV_{10}\pmod{\tau}.
\]
Thus $[X]$ differs from $1+\LL^3$ modulo $\LL$, and by \cite[Theorem C]{KLLM} the same two arrows prevent $X$ from being stably bimeromorphic to a smooth compact K\"ahler manifold.

On setting $\tau=1$ we can compare the sphere with the fixed point set of the circle action. This is precisely the rational curve $C$, and $\chi_{\rm top}(X)=\chi_{\rm top}(C)=2$. One might therefore expect the classes of the sphere and the curve to agree when we put the class of the affine line equal to one. By Appendix~\ref{special}, however,
\[
  \barc([X]-[C])\equiv 2T_{01}+2T_{00}\ne0\pmod{\tau-1}.
\]
Thus $[X]\ne[C]$ modulo $\LL-1$. As we have compared two compact spaces, we need make no assumption about the definability of the action.

\sub{The Kodaira dimension}Even if we supplement the barcode by the whole multiplication table in Dolbeault cohomology, we cannot recover the Kodaira dimension. Recall that this is $-\infty$ if no positive power of the canonical bundle has a nonzero section, and otherwise is the largest dimension of the image of a meromorphic map given by such a power.

\begin{corollary}\label{kodaira}
There are two complex structures on $S^6$ with the same barcode and isomorphic Dolbeault algebras, one of Kodaira dimension $-\infty$ and the other of Kodaira dimension $1$.
\end{corollary}
\begin{proof}
In Viaclovsky's examples of Section~\ref{higherorders} we always have $\ell=-1$, and hence the calculations of Sections~\ref{middle}--\ref{mult} give the same arrows and the same products whatever the multiplicities. The canonical bundle, on the other hand, depends on both multiplicities. By Lemma~\ref{F},
\[
 K_X^{12rs}=f^*\OO_{\PP^1}(d),\qquad d=rs-4s-3r .
\]
Indeed, we have seen that $L^{12}=\baseH$, and the degree of the canonical bundle of the base is
\[
       \deg K_{\BB}=-2+\Big(1-\frac1{3r}\Big)+\Big(1-\frac1{4s}\Big).
\]
Raising $K_{\BB}\otimes L$ to the power $12rs$ kills the characters at both marked points, so that the resulting bundle descends to the projective line, where it is determined by its degree $d$. Since $f_*\OO_X=\OO_{\PP^1}$, the sections of $K_X^{12rsj}$ are precisely the pullbacks of the sections of $\OO_{\PP^1}(jd)$.

There is no loss in restricting ourselves to these exponents. For the products of $12rs$ sections of any given power of $K_X$ define the original meromorphic map followed by a Veronese embedding, and hence the image of the complete system at the new exponent has at least the original dimension.

For $(r,s)=(1,1)$ we have $d=-6$, whereas for $(r,s)=(7,8)$ the multiplicities $21$ and $32$ satisfy $32\cdot2-21\cdot3=1$ and we have $d=3$. In the first case there are no nonzero pluricanonical sections. In the second, the sufficiently divisible pluricanonical systems recover the projection to the Riemann sphere.
\end{proof}

\pdfbookmark[2]{An infinite family with one barcode}{family}
\sub{An infinite family}We may now keep the Kodaira dimension fixed and vary just one of the multiplicities. For each odd $r\ge7$ choose
\[
                        X_r=X_{3r,32}(v_r)
\]
as in Section~\ref{higherorders}. Since $\gcd(3r,32)=1$, we can choose the transformation data to satisfy \cite[(3.9)]{Via}, and may then take $v_r$ anywhere in the corresponding sufficiently small punctured disc \cite[Theorems~1.1 and~3.2, Corollary~4.6]{Via}.

\begin{theorem}[Independence modulo the affine line]\label{infinite}
The complex six-spheres $X_r$ have Kodaira dimension one, the barcode of Theorem~\ref{main} and isomorphic bigraded Dolbeault algebras with differential $d_1$. No two become bimeromorphic on taking products with projective spaces.

Their classes in the analytic scissors ring are linearly independent over $\Z$ modulo $\LL$. In particular the differences $[X_r]-[X_7]$, for odd $r>7$, lie in the kernel of $\barc$ and remain linearly independent on passage to this quotient.
\end{theorem}

\begin{proof}
As before, $\ell=-1$ gives the assertion about the barcode and the algebra. If $f_r$ denotes the projection of $X_r$, putting $s=8$ in the calculation above gives
\[
                K_{X_r}^{96r}=f_r^*\OO_{\PP^1}(5r-32).
\]
Since $5r-32$ is positive, the Kodaira dimension is one. For any positive multiple $m$ of $96r$ the $m$th plurigenus is
\begin{equation}\label{plurigenus}
        P_m(X_r)=h^0(X_r,K_{X_r}^m)
             =1+m\left(\frac5{96}-\frac1{3r}\right).
\end{equation}
Thus, given any finite number of our threefolds, we can distinguish them all by a single plurigenus, simply by taking a common multiple for $m$.

The plurigenera of the product of a threefold with a projective space of positive dimension all vanish, since its canonical bundle is negative on the projective fibres. The forms we have just counted, however, pull back to sections of the $m$th tensor power of the bundle of three-forms, whatever the dimension of the product. For a connected compact complex manifold $M$ of any dimension let us therefore put
\[
               a_m(M)=h^0\big(M,(\Omega^3_M)^{\otimes m}\big).
\]
These numbers are bimeromorphic invariants. Indeed, under a modification between manifolds the tensors on the source descend off a set of codimension at least two in the target, and hence extend by Hartogs' theorem. Pullback is inverse to this operation, and we can resolve the graph of any bimeromorphic map.

We claim that $a_m$ is unchanged even on passing to a projective bundle $\pi:P\to M$. The cotangent sequence
\[
         0\longrightarrow\pi^*\Omega_M^1\longrightarrow\Omega_P^1
             \longrightarrow\Omega^1_{P/M}\longrightarrow0
\]
gives a filtration of $(\Omega_P^3)^{\otimes m}$ beginning with $\pi^*((\Omega_M^3)^{\otimes m})$. Each of the remaining terms of the associated graded bundle contains at least one relative differential. On a positive-dimensional projective fibre the Euler sequence embeds the cotangent bundle in a sum of copies of $\OO(-1)$, while the factors coming from $M$ are trivial. Hence each such term restricts to a subbundle of a sum of negative line bundles and has no sections. All the sections therefore come from the first term, and $\pi_*\OO_P=\OO_M$ proves the claim. Taking trivial bundles we obtain the assertion about products with projective spaces.

For cutting and pasting it is useful to record each possible value of $a_m$ separately. Let $z$ be an indeterminate and assign to $M$ the single monomial
\[
                              z^{a_m(M)} .
\]
For a disjoint union we add the monomials of its components. In the blow-up relation
\[
               [\Bl_Z M]-[\PP(N_{Z/M})]=[M]-[Z]
\]
the first terms have the same image by bimeromorphic invariance, and the second by invariance under projective bundles. The presentation of \cite[Theorem~A]{KLLM} therefore gives an additive map from the analytic scissors ring to $\Z[z]$.

The map vanishes on the ideal $(\LL)$, for the compact manifolds generate the ring additively and
\[
                    \LL[M]=[\PP^1\times M]-[M]\longmapsto 0.
\]

Now suppose we have a relation among the $[X_r]$ modulo $\LL$. Choose $m$ as in \eqref{plurigenus} for the finitely many indices occurring in the relation. Since $a_m(X_r)=P_m(X_r)$ increases strictly with $r$, the relation becomes one among distinct powers of $z$, and hence all its coefficients vanish. In particular the differences in the statement are independent modulo $\LL$, while $\barc$ takes each of them to zero.
\end{proof}

\sub{Two open questions}Let us return to the period threefold $X$ of Theorem~\ref{main}. On setting $\tau=-1$ the barcode of the sphere vanishes, and indeed the factor $1+\tau$ in Theorem~\ref{main} occurs also in the virtual barcodes of all three exceptional fibres and of $X^\circ$. Is $[X]$ itself divisible by $1+\LL$ in the analytic scissors ring?

Although we used the fibration to find $x$, the double root of the Dolbeault cubic singles out the line it spans without any reference to the fibration. Does every complex six-sphere with the Hodge table of Section~\ref{arrows} have this cubic? The algebra of Appendix~\ref{special} shows why dimensions and duality alone cannot decide the question.

\needspace{10\baselineskip}
\section{The fibre through the omitted point}\label{moving}
\noindent Keep the threefold $X=X(u)$ of Theorem~\ref{main} fixed and remove a single point $p$. As $p$ moves, the class $[U_p]=[X]-1$ stays the same, whereas from the complex manifold $U_p$ we can recover the value $f(p)$.

Let us first see why every automorphism of $X$ preserves each fibre of $f$. As in the introduction, we shall integrate over a torus fibre.

If an effective divisor $D$ mapped onto the base, it would cut out a nonzero effective curve on a general torus fibre $T$. Giving $T$ a K\"ahler form $\kappa$ and recalling that $H^2(X,\Z)=0$, we should have
\[
        0<\int_{D\cap T}\kappa
        =\int_T c_1(\OO_X(D)|_T)\wedge\kappa=0 .
\]
The poles of a meromorphic function therefore lie in finitely many fibres, and on every other fibre the function is holomorphic and hence constant. Near each omitted value we can clear the poles by multiplying by a power of a local parameter on the base, after which the product descends since $f_*\OO_X=\OO_{\PP^1}$. Dividing again by the same power we obtain
\[
                  \mathcal M(X)=f^*\C(t)
\]
\cite[Proposition~8.1]{LMV}. An automorphism thus induces a M\"obius transformation of the base which preserves both the multiplicities of the fibres and the singularities of their reductions. The induced transformation fixes $0,1,\infty$ individually and hence is the identity \cite[Corollary~5.6.1]{Planes}.

By Proposition~\ref{point} this already distinguishes punctures on different fibres. We can, however, read off $f(p)$ directly on $U_p$. On the blow-up $Y$ the space of sections of $K_Y^{-2}$ has dimension at most one (Proposition~\ref{anti}), but as soon as we remove the exceptional plane we have a pencil.

\pdfbookmark[2]{A family of punctured six-spheres}{okafamily}
Although every holomorphic function on $U_p$ is constant, there are many holomorphic maps \emph{into} $U_p$. Du, Guo, Kusakabe and Xie \cite[Theorem~1.2]{DGKX} have shown that the complement of any finite set in the standard period threefold is an Oka manifold. For instance, a holomorphic map to $U_p$ from a neighbourhood of a compact convex set in $\C^n$ can be approximated uniformly on the set by holomorphic maps from all of $\C^n$.

\begin{theorem}[A family of punctured six-spheres]\label{pencil}
For every $X=X(u)$ of Theorem~\ref{main} the punctured manifold $U_p$ determines $f(p)$. If $s:D\to X$ is a holomorphic section over a disc of regular values, the projection
\[
             \mathcal U=(X\times D)\setminus\Gamma_s\longrightarrow D
\]
is a holomorphic family of pairwise nonbiholomorphic Oka manifolds diffeomorphic to $\R^6$. No symplectic form tames any of these complex structures. All the fibres have the same scissors class $[X]-1$ and the same virtual barcode
\[
       \barc([U_p])=\tau^3+(1+\tau)(T_{01}+\tau T_{00}).
\]
At each point of the disc the family is trivial to every infinitesimal order.
\end{theorem}

\begin{proof}
Every section of $K_{U_p}^{-2}$ extends across the missing point by \eqref{restriction}, and on $X$ we have $K_X^{-2}=f^*\OO_{\PP^1}(1)$ by Section~\ref{period}. Since $f_*\OO_X=\OO_{\PP^1}$, both maps
\[
 H^0(\PP^1,\OO(1))\xrightarrow{\ f^*\ } H^0(X,K_X^{-2})
              \xrightarrow{\ \mathrm{res}\ } H^0(U_p,K_{U_p}^{-2})
\]
are isomorphisms. The two sections of any basis have no common zero, and their ratio gives $f|_{U_p}$ up to a change of projective coordinate.

We fix the coordinate by assigning the value $0$ to the fibre of multiplicity three, $1$ to the fibre of multiplicity four and $\infty$ to the reduced singular fibre. Each of the three is still recognisable if it happens to contain $p$, for the multiplicities may be read at a general point and removing a point from $W$ leaves it singular along the rest of its double curves.

There is just one noncompact fibre. Indeed, every fibre other than the one through $p$ is intact and hence compact, whereas the punctured fibre accumulates at $p$ in $X$, having positive local dimension there. Its value in the coordinate we have just fixed is $f(p)$.

In particular, from the fibre $U_{s(t)}$ of $\mathcal U$ we recover $t$ itself, so that no two fibres are biholomorphic. Each is a six-sphere with a point removed. Theorem~\ref{untamed} excludes a taming form, and subtraction of the point in Theorem~\ref{main} gives the formula for the virtual barcode.

To apply \cite[Theorem~1.2]{DGKX} for every admissible $u$, let $\beta_0$ be the solution used there. In their notation our parameter is $a=u+(\beta_*-\beta_0)$, the difference in parentheses being constant. The left hand side of the inequality in Section~\ref{geom} is $\mathcal D_0+\operatorname{Im}a$, where $\mathcal D_0$ is the expression for $\beta_0$. Now $\mathcal D_0$ descends to a continuous function on the base away from the cusp and tends to $-\infty$ as we approach it. It therefore attains its maximum. Our inequality is therefore precisely $\operatorname{Im}a<-\sup \mathcal D_0$ \cite[Propositions~2.1--2.2]{DGKX}. The two translations of Section~\ref{geom} are those of \cite[(2.21)]{DGKX}, and at the cusp there is no translation. The comparison of the gluings in \cite[Lemma~2.27]{DGKX} thus identifies the two compactifications over the base.

Finally let $D_{t,k}$ be the $k$th infinitesimal neighbourhood of $t$ in $D$, the one-point space with local ring $\OO_{D,t}/\mathfrak m_t^{k+1}$. On passing to $D_{t,k}$ the graph of $s$ and the constant graph at $s(t)$ may well be different as subspaces of $X\times D_{t,k}$. But they have the same underlying closed set, and hence their open complements agree, with their structure sheaves. Thus
\[
             \mathcal U\times_D D_{t,k}=U_{s(t)}\times D_{t,k}
\]
by identifications compatible for all $k$.
\end{proof}

\needspace{7\baselineskip}
\noindent To put these complex structures on the same smooth $\R^6$, identify $X$ smoothly with the round sphere and fix a pole $a$. Since $D$ is contractible, the map $s$ lifts through $\mathrm{SO}(7)\to S^6$, $R\mapsto Ra$, to a smooth family of rotations $R_t$. We need only follow $R_t^{-1}$ by stereographic projection from $a$.

\sub{The Kodaira--Spencer maps}The product structure over $D_{t,1}$ implies that the Kodaira--Spencer map vanishes. We can see this directly, for the vector field $\partial/\partial t$ on $X\times D$ still splits the tangent sequence of the projection when we remove the graph of $s$. If we try to follow the field from $t$ to $t+h$, however small $h\ne0$ may be, we find that the point $s(t+h)$ belongs to the fibre from which we start and is missing from the one we wish to reach.

If we blow up the graph instead, the Kodaira--Spencer map becomes injective. To see this, put $p=s(t)$ and consider the exact sequence of \cite[Theorem~6.2.2]{Planes} describing the infinitesimal motion of the centre,
\[
 H^0(X,T_X)\xrightarrow{\ \mathrm{ev}_p\ }T_pX
         \xrightarrow{\ \delta_p\ }H^1(\Bl_p X,T_{\Bl_p X}).
\]
A vector field lifts to the blow-up precisely when it vanishes at $p$. To follow the moving centre, translate in a coordinate ball about $p$ and use the identity outside a smaller ball. The difference of the two velocities on the overlap represents $\delta_p(\dd s_t v)$, the Kodaira--Spencer class in the direction $v\in T_tD$. Now every global vector field on $X$ is vertical, since its flow acts trivially on the base, whereas $\dd f_p\,\dd s_t v=v$. Hence $\dd s_t v$ cannot be the value of a global vector field unless $v=0$ \cite[Corollary~6.2.3]{Planes}.

\sub{Punctures on a fixed torus fibre}Even if we keep $f(p)$ fixed and allow $p$ to vary only on a single smooth torus fibre $T$, we can choose a Cantor set of points giving pairwise inequivalent punctures.

For this we first recover the calculation $h^0(X,T_X)=1$ of \cite[Proposition~9.23]{AC}. A vertical field is tangent to every local branch of $W$, for it kills the product of the local equations, and in the covering charts at the multiple fibres it kills $s^m$ and hence $s$. It is therefore a section of $E^\vee=g^*F^\vee$, as we see by dualising \eqref{log} and applying Lemma~\ref{F}. From
\[
             0\to\OO_{\BB}\to F^\vee\to L^{-1}\to0,
             \qquad \pi_*L^{-1}=\OO_{\PP^1}(-1),
\]
and the equality $g_*\OO_X=\OO_{\BB}$ it follows that the distinguished field spans the space of global vector fields.

The group $\mathcal G=\operatorname{Aut}(X)$ is a second countable complex Lie group \cite[proof of Proposition~5.5.3]{Planes} acting on $T$, and we have just seen that $\dim_{\C}\mathcal G=1$. Thus the map
\[
               \mathcal G\times T\longrightarrow T\times T,\qquad (\varphi,p)\longmapsto(p,\varphi(p))
\]
has source of complex dimension three and target of dimension four, so that by Sard's theorem its image has measure zero.

Exhaust $\mathcal G$ by increasing compact sets $K_j$ containing the identity, so that the image of $K_j\times T$ is closed and nowhere dense. Starting with one ball in $T$, choose two points in each ball at stage $j$ in such a way that no two of the points chosen at this stage form a pair in this image \cite[Proposition~5.5.3]{Planes}. Indeed, since projection onto any two factors is open, each of the finitely many conditions holds on a dense open set of choices. The points are distinct, for the image contains the diagonal. We can therefore surround them by balls of diameter less than $2^{-j}$ with disjoint closures inside the old balls, taking them small enough to preserve the conditions on their closures.

The resulting Cantor set meets each orbit at most once. By Proposition~\ref{point} the punctured spheres $U_p$, as $p$ ranges over this set on a single fibre, therefore give pairwise inequivalent complex structures on $\R^6$.

\clearpage
\appendix
\linespread{1.16}\selectfont
\needspace{8\baselineskip}
\pdfbookmark[0]{Appendices}{appendices}
\division{Appendices}

\section{Direct images of \texorpdfstring{$\Omega_X^1$}{Ω¹\string_X} and \texorpdfstring{$\Omega_X^2$}{Ω²\string_X}}\label{direct}
\noindent In Section~\ref{middle} we took the cohomology of \eqref{log} on $X$. If we first take direct images, the same calculation will give us the cohomology of all the twists by $f^*\OO_{\PP^1}(n)$ at once. For the determination of the connecting maps it will suffice to look at a single fibre, the one at the cusp.

We retain the hypotheses of Section~\ref{degree} and assume that $k=1$, writing $\OO(j)$ for the line bundle of degree $j$ on the coarse projective line.

\begin{proposition}\label{directimages}
The direct images of $\Omega_X^1$ and $\Omega_X^2$ are
\renewcommand{\arraystretch}{1.32}\[
\begin{array}{c|ccc}
 & f_* & R^1 f_* & R^2 f_*\\ \hline
 \Omega_X^1 & \OO(-2)&\OO\oplus\OO(-1)^{\oplus2}&\OO\oplus\OO(-1)\\
 \Omega_X^2 & \OO(-2)\oplus\OO(-1)&\OO(-2)\oplus\OO(-1)^{\oplus2}&\OO .
\end{array}
\]
\end{proposition}
\begin{proof}
Over $\BB$ the first connecting map is the logarithmic Kodaira--Spencer map
\[
                        \theta:F\longrightarrow A\otimes G .
\]
To see that $\theta_P$ is an isomorphism we shall determine which relative forms on $W$ lift to sections of $\logom|_W$.

A point of the normalisation singles out a branch, and the residue of any such section on that branch is a holomorphic function of the point. As $\widetilde W$ is compact and connected, the residue is constant. On subtracting this constant times $\dd\log t$ we obtain, by the branch residue sequence of Lemma~\ref{F}, a section which pulls back to a logarithmic one-form on $(\widetilde W,D)$.

At a crossing $z_i=z_j=0$ the residue of this form on the $i$th branch along $z_j=0$ is just the restriction to the crossing of the residue on the $j$th branch after the subtraction, for both are given there by the coefficient of $\dd z_j/z_j$. Thus all the boundary residues vanish and the form is regular on the rational surface $\widetilde W$. It is therefore zero.

As $W$ is reduced, it follows that
\[
                      H^0(W,\logom|_W)=\C\,\dd\log t .
\]
Thus the only relative form which lifts is zero. Now the two outer terms of \eqref{log} satisfy base change by Lemmas~\ref{F} and~\ref{G}, so that $\theta_P$ is the connecting map on $W$. Being injective between spaces of dimension two, it is an isomorphism.

With respect to the splittings of Section~\ref{middle} the matrix of $\theta$ has the form
\[
 \begin{pmatrix}0&b\\c&d\end{pmatrix},
 \qquad b,c\in H^0(AL^{-1}),\qquad d\in H^0(AL^{-2}),
\]
since $H^0(A)=0$. As this matrix is invertible at the cusp, $b$ and $c$ must both be nonzero at $P$. On the coarse curve the corresponding maps are
$\OO(-1)\to\OO(-1)$ and $\OO\to\OO$, respectively, by \eqref{coarse}. Each is multiplication by a constant, which we have seen to be nonzero by evaluating at $P$. Hence $\pi_*\theta$ is an isomorphism.

For the next connecting map we have, by the cup product calculation of Section~\ref{middle},
\[
 F\otimes G\longrightarrow A\otimes\bigwedge^2G,\qquad
 \xi\otimes w\longmapsto\pm\theta(\xi)\wedge w .
\]
Indeed, we need only lift $\xi$ locally and multiply the differences of the lifts by $w$. On applying $\pi_*$ we obtain a map from $\OO^{\oplus2}\oplus\OO(-1)^{\oplus2}$ to $\OO$ whose restriction to the summand generated by $e\otimes s$ is multiplication by $\pm c$, and hence an isomorphism. Projection onto the remaining three summands therefore identifies the kernel with their direct sum.

Since $R^jf_*=\pi_*R^jg_*$, we can now read off from the long exact sequence of \eqref{log} that
\[
 \begin{aligned}
      f_*\logom&=\pi_*A=\OO(-1),\\
 R^1f_*\logom&=\OO\oplus\OO(-1)^{\oplus2},\\
 R^2f_*\logom&=\pi_*(FL^{-1})=\OO\oplus\OO(-1).
 \end{aligned}
\]
Passing to regular forms changes only the first of these bundles, for the residue term of \eqref{res} has direct image $\C_P$ and no higher direct images. As the local form $\dd\log t$ has residue $1$, the map $\OO(-1)\to\C_P$ is onto and its kernel is $\OO(-2)$.

This gives the first row of the table. As all its entries are locally free and $f$ is proper, flat and Gorenstein of relative dimension two, we have by relative duality
\[
 R^{2-j} f_*\Omega_X^2\simeq (R^j f_*\Omega_X^1)^\vee\otimes K_{\PP^1}.
\]
The second row follows at once.
\end{proof}

\noindent We see in particular that the two contributions to $H^{1,1}$ occur in different degrees on the base, one coming from $H^1(\OO(-2))$ and the other from $H^0(\OO)$. In the case of $H^{1,2}$ only $H^0(\OO)$ contributes.

For the period threefold the bundles $f^*\OO(n)$ correspond to the integral multiples of $\alpha$ in $\operatorname{Pic}(X)\simeq\C$. In Appendices~\ref{length} and~\ref{generic} we shall allow the parameter to range over the whole complex line.

\section{The twisted tangent bundle at the cusp}\label{length}
\noindent In this appendix and the next we fix a member $X=X(u)$ of the $(3,4,\infty)$ family with the standard gluing and allow a line bundle on $X$ to vary. By Sections~\ref{generalSection} and~\ref{irreg} we can use the class $\alpha$ at the source of the first arrow to give a coordinate on $\operatorname{Pic}(X)$,
\[
          M_t=\exp(2\pi i\,t\alpha),\qquad
          M_1=\OO_X(W),\qquad t\in\C .
\]
The same coordinate serves for $\operatorname{Pic}(U_p)$ by Section~\ref{punctured}. Our $M_t$ is the bundle $L_z$ of \cite[(8.21)]{LMV} with $z=t$. We write $P=\infty$, $\C_P=\C_\infty$, $W=f^{-1}(P)$ and $\mathcal T_t=T_X\otimes M_t$.

\sub{Torsion in the differentials of $W$}We begin with the difficulty pointed out in \cite[Section~10]{AC} and \cite[Section~8]{LMV}. As we saw in Section~\ref{moving}, $X$ has algebraic dimension one and its algebraic reduction $f$ is holomorphic, so that we are in the case considered in \cite[Theorem~2.2]{CDP20}. The proposed vanishing of $H^j(X,\mathcal T_t)$ for $j\ne1$ would give $\chi(X,\mathcal T_t)\le0$, whereas Riemann--Roch gives $1$.

To locate the difficulty, recall that the argument of \cite[Proposition~2.4 and Section~7]{CDP20} requires a line bundle for which $R^2f_*\mathcal T_t$ vanishes. The fibre of this direct image at $P$ is
\[
 (R^2 f_*\mathcal T_t)_P\otimes_{\OO_{\PP^1,P}}\C
       \simeq H^2(W,\mathcal T_t|_W)
       \simeq H^0(W,\Omega_X^1|_W\otimes M_{-t}|_W)^\vee .
\]
The first isomorphism follows by multiplication by a local parameter, since $R^3 f_*=0$ on coherent sheaves for a map with two-dimensional fibres. The second is Serre duality on the Cartier surface $W$, whose dualising sheaf is trivial by adjunction and Section~\ref{period}.

It matters here that we take the differentials on $X$ before restricting to the fibre. To see the distinction, put $N=M_{-t}|_W$ and $\widetilde\Omega_W^1=\Omega_W^1/\mathrm{torsion}$. On passing to the normalisation $\nu:\widetilde W\to W$ we have $\nu^*N\simeq\OO_{\widetilde W}$, since $\widetilde W$ is rational and $c_1(N)=0$. Hence
\[
 H^0(W,\widetilde\Omega_W^1\otimes N)
       \hookrightarrow H^0(\widetilde W,\Omega^1_{\widetilde W})=0.
\]
Indeed, the kernel of pullback of differentials to $\widetilde W$ consists precisely of the torsion, for $\nu$ is an isomorphism on the smooth locus and the sheaf of differentials on $\widetilde W$ is locally free. Thus the vanishing asserted in \cite[(11), p.~692]{CDP20} holds at $W$.

On the other hand, the kernel of $\Omega_X^1|_W\to\widetilde\Omega_W^1$ can be identified with $\nu_*\OO_{\widetilde W}$ once we have chosen a local parameter $q$ at $P$. In a chart in which $q=z_1\cdots z_j$, a function $a_i$ on the branch $z_i=0$ contributes the term
\[
                  a_i\Big(\prod_{l\ne i}z_l\Big)\dd z_i .
\]
Indeed, if the form vanishes on the tangent spaces of the smooth locus, the coefficient of $\dd z_i$ must vanish on all branches other than $z_i=0$, and hence be divisible by the indicated product. The coefficients of the differentials along the crossing must vanish on every branch.

The choice of lifts of the $a_i$ is immaterial, since $q=0$ on $W$. On the smooth locus each of the local maps is multiplication by $\dd q$, and they therefore agree everywhere, since $\Omega_X^1|_W$ is locally free on the reduced space $W$. Thus for the twisted ambient differentials we obtain
\[
       H^0(W,\Omega_X^1|_W\otimes N)
           \simeq H^0(\widetilde W,\nu^*N)\simeq\C .
\]
If $N$ is nontrivial we have $H^0(W,N)=0$, for a nonzero section would pull back to a nonzero constant and hence vanish nowhere. The ambient section we have found cannot therefore come from the conormal line $\OO_W\,\dd q$ after twisting, and its image in $\Omega_W^1\otimes N$ is a nonzero torsion section. At a double crossing the local model for such a section is $y\,\dd x=-x\,\dd y$ on $xy=0$.

Thus even for $N$ of infinite order it is the implication immediately preceding (11) in \cite[p.~692]{CDP20} that fails. The distinction made in \cite[Lemma~10.3 and Theorem~10.5]{AC} and \cite[Lemma~8.2 and Proposition~8.3]{LMV} concerns the case in which the algebraic reduction is holomorphic. The case of \cite[Theorem~2.1]{CDP20} is separate.

\sub{The second direct image}Since the fibre is one-dimensional for every $t$, the stalk needs just one generator. This leaves open which power of $q$, if any, annihilates it. Indeed the module $\OO_{\PP^1,P}/(q^r)$ has a one-dimensional fibre for every $r\ge1$, and so does the free module of rank one.

\begin{theorem}[The length at the cusp]\label{twist}
The bundle $M_t$ is trivial on $W$ precisely when $t\in\tfrac1{12}\Z$. For these parameters $R^2 f_*\mathcal T_t$ is locally free of rank one near $P$. For all other $t$, near $P$,
\[
        f_*\mathcal T_t=R^1f_*\mathcal T_t=0,\qquad
        R^2f_*\mathcal T_t\simeq\C_P .
\]
In particular the length $r_z$ in \cite[Proposition~8.6]{LMV} equals one throughout the range of that proposition.
\end{theorem}

\begin{proof}
Let us first determine which bundles are trivial on $W$. As in Lemma~\ref{G}, the class $\alpha$ lifts to an integral class over each small disc in the base. On any fibre $T$ of $g$ the restrictions of the lifts agree, since $H^1(T,\Z)\to H^1(T,\OO_T)$ is injective, and we obtain in this way a section $\lambda$ of $R^1g_*\Z$.

At $W$ we have in fact the stronger injection
\[
                  H^1(W,\C)\longrightarrow H^1(W,\OO_W).
\]
For if a locally constant cocycle is the coboundary of holomorphic functions, their differentials fit together on $\widetilde W$ to give a holomorphic one-form, which vanishes by rationality. The functions are therefore constant on each local branch, and the constants agree where the branches meet.

Suppose that $M_t|_W$ is trivial. The exponential sequence and the injection just proved show that $t\lambda_P$ is integral in $H^1(W,\C)$. By proper base change this is an equality of germs at $P$, so that $t\lambda$ is integral in a neighbourhood of $P$. It remains integral by continuation over the connected smooth locus of $g$, including the covering discs at the two marked points.

It follows that $M_t$ is trivial on every fibre in the orbifold charts. By Grauert's theorem $g_*M_t$ is a line bundle and evaluation identifies its pullback with $M_t$. Conversely, any bundle pulled back from $\BB$ is trivial on $W$.

Measured in units of $1/12$, the degrees of $\baseH$, $\OO(P_3)$ and $\OO(P_4)$ are $12,4,3$. It follows from the normal form of Section~\ref{period} that the degree in these units identifies $\operatorname{Pic}(\BB)$ with $\Z$, for reduction modulo $3$ and modulo $4$ recovers the two characters. The generator is $L$, with $L^{12}=\baseH$, and since $\operatorname{Pic}(X)$ is an additive complex line and $g^*\baseH=M_1$, we have $g^*L=M_{1/12}$. This proves the assertion about the lattice. In particular $M_t|_W$ has infinite order for $t\notin\mathbb Q$.

For $t$ in the lattice, both $M_t$ and $K_X$ are trivial over a disc about $P$, so that there $\mathcal T_t\simeq\Omega_X^2$. Local freeness in this case follows from Proposition~\ref{directimages}.

Suppose now that $M_t|_W$ is nontrivial. As neither the bundle nor its inverse has a nonzero section, Serre duality and the equality $\chi(W,M_t|_W)=0$ give
\[
                         H^\bullet(W,M_t|_W)=0 .
\]
Here we have used the constancy of the Euler characteristic in the flat family over a disc and its vanishing on the smooth tori. By the dual of \eqref{log} and Lemma~\ref{F}, the bundle $T_X(-\log W)|_W$ is an extension of trivial bundles, and its twist by $M_t$ is therefore acyclic. By semicontinuity and Grauert's theorem all direct images of $T_X(-\log W)\otimes M_t$ vanish near $P$.

It remains to take account of the normal component of a vector field on each branch. If $D$ denotes the boundary hexagon on $\widetilde W$, the sequence we need is
\begin{equation}\label{tan}
        0\to T_X(-\log W)\to T_X\to\nu_*\OO_{\widetilde W}(-D)\to0 .
\end{equation}
Indeed, the image of a vector field $v$ on the branch $z_i=0$ is
\[
                  v(q)|_{z_i=0}=v(z_i)|_{z_i=0}\prod_{l\ne i}z_l .
\]
The product on the right cuts out the boundary on this branch. Since the coefficients $v(z_i)$ can be lifted independently, the map is onto, and its kernel consists precisely of the logarithmic fields.

The last term of \eqref{tan} is unchanged up to isomorphism on twisting, since $\nu^*M_t$ is trivial. Now $\OO_{\widetilde W}(-D)=K_{\widetilde W}$, and as $\widetilde W$ is rational its only contribution is $H^2(\widetilde W,K_{\widetilde W})\simeq\C$. The parameter $q$ annihilates the last term of \eqref{tan} itself, and hence also its second direct image. Thus the length is one.
\end{proof}

\section{Twisted Dolbeault cohomology}\label{generic}
\noindent To decide when the singular fibre accounts for all the cohomology of $\mathcal T_t$ we first study the set of parameters for which the restriction of $M_t$ to some fibre has a nonzero section. We use the fibres of $g$, so that over the two points of multiplicity greater than one we work on the covering tori.

\begin{theorem}[The two twisted Dolbeault classes]\label{twisted}
Let $\Sigma_X$ consist of the parameters $t$ for which $M_t$ is trivial on some fibre of $g$. This set is locally finite in $\C$, and $\Sigma_X\cap\R=\tfrac1{12}\Z$. For $t\notin\Sigma_X$ the only nonzero dimensions $h^q(X,\Omega_X^p\otimes M_t)$ are
\[
        h^1(X,\Omega_X^1\otimes M_t)
          =h^2(X,\Omega_X^2\otimes M_t)=1 .
\]
\end{theorem}

\begin{proof}
On a smooth torus $T$ the projection to type $(0,1)$ is a real isomorphism
$H^1(T,\R)\to H^1(T,\OO_T)$, and hence for real $t$ the restriction $M_t|_T$ is trivial precisely when $t\lambda_T$ is integral. If this holds on one torus it holds on every torus by continuation, and semicontinuity then gives a nonzero section on $W$, which forces triviality there. Conversely, a bundle trivial on $W$ comes from $\BB$ by Theorem~\ref{twist}. This proves the assertion on the real axis.

In the marking $\lambda_T=k_0\gamma$ of \cite[Lemma~8.4]{LMV}, with $\gamma$ primitive, we obtain $|k_0|=12$ on comparing $\tfrac1{k_0}\Z$ with $\tfrac1{12}\Z$.

For complex $t$ we shall let the parameter and the fibre vary together. Exponentiating a \v Cech cocycle for $2\pi i\,t\alpha$ gives us a holomorphic line bundle on $X\times\C$. On each fibre $T$ of $g$ the existence of a nonzero section of $M_t|_T$ is equivalent to its triviality. We have seen this for $W$, and on a torus it follows from the fact that a nonempty effective divisor has positive K\"ahler area, whereas $c_1(M_t|_T)=0$.

By the semicontinuity theorem for proper flat families the pairs $(b,t)$ for which $h^0(g^{-1}(b),M_t|_{g^{-1}(b)})\ge1$ form an analytic set. At the marked points one may work on the covering discs and take the images under the finite maps to the coarse curve. The analytic subset of $\PP^1\times\C$ so obtained projects properly to $\C$, and hence its image $\Sigma_X$ is analytic by Remmert's theorem. The calculation on the real axis shows that the image is a proper subset of the complex line. It is therefore locally finite.

If $t\notin\Sigma_X$, neither $M_t$ nor $M_{-t}$ has a nonzero section on any fibre. As each fibre has trivial dualising sheaf and Euler characteristic zero, $M_t$ is acyclic on each, and hence $R^jg_*M_t=0$ for all $j$. By the projection formula the same is true after twisting by the pullback of any bundle on $\BB$. In particular \eqref{log} gives
\[
                  H^\bullet(X,\logom\otimes M_t)=0 .
\]
In the cohomology sequence of \eqref{res} the entire contribution now comes from the residues. The boundary map gives an isomorphism
\[
          H^0(\widetilde W,\OO_{\widetilde W})\xrightarrow{\ \sim\ }
                H^1(X,\Omega_X^1\otimes M_t)
\]
once we have chosen a trivialisation of $\nu^*M_t$. All the other groups in this column vanish, and the two remaining columns are obtained by applying Serre duality to the same calculation for $M_{-t}$.
\end{proof}

\begin{proof}[Proof of Theorem~\ref{cuspnumber}]
For $t\notin\Sigma_X$ we can now apply the dual of \eqref{log} to conclude that all the direct images of $T_X(-\log W)\otimes M_t$ vanish over the whole base. Indeed the two outer terms of the resulting sequence are tensor products of $M_t$ with pullbacks, and passage to the coarse curve is exact. It follows from \eqref{tan} that
\[
      R^j f_*\mathcal T_t\simeq
       H^j(\widetilde W,K_{\widetilde W})\otimes_\C\C_P .
\]
Since a sheaf supported at a point has no higher cohomology, Leray gives the same answer on $X$.

Finally, as $c_1(T_X)=c_2(T_X)=c_1(M_t)=0$, the Todd class has no term of positive degree in complex dimension three, and the top term of the Chern character of $T_X\otimes M_t$ is $c_3(T_X)/2$. Consequently
\[
   \tfrac12\int_X c_3(T_X)=\chi(X,\mathcal T_t)
       =\dim H^2(\widetilde W,K_{\widetilde W})=1 .
\]
The single class on the normalisation accounts for the whole index.
\end{proof}

\sub{Contributions away from the cusp}When $t\in\tfrac1{12}\Z$ the second direct image is locally free of rank one at $P$, so the assertion about direct images in Theorem~\ref{cuspnumber} fails. For any $t$ outside the lattice the contribution at the cusp is known, and we can measure precisely what the other fibres may add. Put
\[
     e_t=\sum_{b\ne P}\operatorname{length}_b R^2 f_*\mathcal T_t .
\]
By Theorem~\ref{twist} the direct images vanish on a punctured disc about $P$. As they are coherent sheaves on the compact base curve, their supports are therefore finite. The direct image in degree zero is torsion-free and hence zero, so that Leray and the index calculation give
\[
     h^2(X,\mathcal T_t)=1+e_t,\qquad h^1(X,\mathcal T_t)=e_t,
     \qquad h^0(X,\mathcal T_t)=h^3(X,\mathcal T_t)=0 .
\]
Thus the conclusion of Theorem~\ref{cuspnumber} holds precisely when $e_t=0$ for these $t$. By base change in top degree and Nakayama's lemma this amounts to checking that $H^2(f^{-1}(b),\mathcal T_t|_{f^{-1}(b)})=0$ for every $b\ne P$. Here it is essential to take the full fibres of $f$, with their multiplicities.

\sub{The first-order deformation}The two bidegrees of Theorem~\ref{twisted} appear already when we differentiate the transition functions at $t=0$, for the connecting map of the resulting first-order deformation is cup product with $2\pi i\alpha$. On omitting the common scalar we find by Theorem~\ref{ring} that the only nonzero values on our basis are
\[
            1\longmapsto\alpha,\qquad y\longmapsto\alpha y,\qquad
            z\longmapsto\alpha z,\qquad yz\longmapsto\alpha yz .
\]
Thus only $x$ and $y^2$ survive in cohomology, in bidegrees $(1,1)$ and $(2,2)$ respectively.

\sub{Multiplicities $3r$ and $4s$}The calculation of the length, the description of the two twisted Dolbeault classes and Theorem~\ref{cuspnumber} apply to every $X_{3r,4s}(v)$ of Section~\ref{higherorders} if we replace $\tfrac1{12}\Z$ by $\tfrac1{12rs}\Z$. Indeed, the degree on $\BB$, measured in units of $1/(12rs)$, takes the values $12rs,4s,3r$ on $\baseH,\OO(Q_1),\OO(Q_2)$, and since $\gcd(3r,4s)=1$ the same normal form argument identifies $\operatorname{Pic}(\BB)$ with $\Z$. Taking $J$ of degree $1/(12rs)$ we obtain
\[
       g^*J=M_{1/(12rs)},\qquad L=J^{rs},\qquad
       K_X=M_{(rs-4s-3r)/(12rs)} .
\]
Here $M_1=\OO_X(W)$ as before, and the bundles trivial on $W$ form precisely the indicated lattice of pullbacks. The argument on the real axis gives the same lattice on each covering torus. Neither the local sequence \eqref{tan} nor the argument by proper projection requires any further change.

\section{Specialisations of the barcode at \texorpdfstring{$\tau=\pm1$}{τ = ±1}}\label{special}
\noindent To give a meaning to the substitution $\tau=-1$ we need only recall that multiplication by the dot $\tau$ translates a zigzag one place along the diagonal. Translate the zigzag back by $(-1,-1)$ as often as possible without leaving the first quadrant. The resulting zigzag touches a coordinate axis, and we shall call it \emph{primitive}. Every zigzag is thus uniquely a power of $\tau$ times a primitive one. Since the zigzags form an additive basis, the barcode group is free over $\Z[\tau]$ on the primitive zigzags, and we can substitute a number for $\tau$ in each coefficient separately.

\sub{Recovery of the six ranks}For an arbitrary complex six-sphere $X$ two such substitutions will suffice to recover the whole barcode. To see this, group each column zigzag with its transpose and write
\[
 T_{pq}=\HH_{pq}+\VV_{qp},\qquad
 B_q=\ZZ_2(0,q)+\ZZ_2(0,q)^{t}\quad(q=1,2).
\]
On translating the entries of Theorem~\ref{general} back to the axes we obtain
\begin{align*}
 \mbc(X)={}&1+\tau^3+a(T_{01}+\tau^2 T_{00})+d\tau(T_{00}+T_{01})\\
 &+(b+c\tau)T_{10}+(c+b\tau)T_{02}
 +(u+v\tau)B_1+(v+u\tau)B_2 .
\end{align*}
The differential of rank $a$ starting at $(2,2)$, for example, contributes $a\tau^2T_{00}$ when we include its transpose. At $\tau=-1$ the two dots cancel and we are left with
\[
 (a-d)(T_{01}+T_{00})+(b-c)(T_{10}-T_{02})+(u-v)(B_1-B_2).
\]
As no primitive zigzag occurs in two of these three terms, the expression vanishes precisely when all three differences vanish. Thus
\[
 \boxed{(1+\tau)\mid \mbc(X)\quad\Longleftrightarrow\quad a=d,\quad b=c,\quad u=v.}
\]
At $\tau=1$, on the other hand, the coefficients of $T_{01},T_{10},B_1$ are the corresponding sums $a+d,b+c,u+v$. From the values at $1$ and $-1$ together we can therefore read off all six ranks and hence the entire barcode.

\sub{Divisibility by $1+\tau$}Suppose that the outer rows and columns of the Hodge table are as in Section~\ref{arrows}, and put $m=h^{1,2}(X)$. Since $a=1$, $d=m$ and $b=c=u=v=0$, the condition $m=1$ says precisely that the barcode is divisible by $\mbc(\PP^1)=1+\tau$. It is tempting to look for the fibre in the quotient, which is
\[
                   1-\tau+\tau^2+T_{01}+\tau T_{00}.
\]
But the dot at $(1,1)$ has multiplicity $-1$, so that no smooth compact fibre could have this barcode.

\sub{An algebra with vanishing cubic}The cubic of Theorem~\ref{ring} cannot be deduced from the eight arrows and Serre duality alone, for we can give the same diagram a different multiplication.

Take the direct sum $M$ of $\HH_{01},\HH_{11}$ and their transposes. By placing the dual of $M^{p,q}$ in bidegree $(3-p,3-q)$ we obtain a bigraded space $M^\vee$ which supplies the other four arrows. Adjoin a unit and a top class $\omega$ in bidegree $(3,3)$, and for $v\in M$ and $w\in M^\vee$ put $vw=w(v)\omega$. Extend the multiplication by graded commutativity, setting all remaining products of elements of positive degree equal to zero.

On $M^\vee$ take the signed transpose of each differential, choosing the sign so that for $D=\partial,\pbar$ we have
\[
                 (Dv)w+(-1)^{|v|}v(Dw)=0 .
\]
As $D\omega=0$, this is just the product rule. By pairing with $M$ we see that the two differentials still square to zero and anticommute. We have thus obtained an algebra with a perfect pairing and the prescribed barcode in which every product of three classes of positive degree vanishes. On the threefolds of Theorem~\ref{main}, by contrast, the single product $xy^2=2\alpha yz$ spans the top degree. The calculation leaves open whether any complex manifold realises the algebra with zero cubic.

\section{Cancellation of projective factors}\label{stable}
\noindent The substitution $\tau=0$ has a geometric interpretation. Two compact complex manifolds are said to be \emph{stably bimeromorphic} if they become bimeromorphic on taking products with projective spaces, in which case their barcodes agree modulo $\tau$ by \cite[Theorem C]{KLLM}. In the case of a complex six-sphere we can still read off $a,b,c,u,v$ in this quotient, as the formula in Appendix~\ref{special} shows. To recover the one missing rank $d$ we shall cancel the projective factors themselves.

\begin{lemma}\label{lines}
Let $M,N$ be connected compact complex manifolds with $c_1(N)=0$ in real cohomology. Every dominant meromorphic map
$\Phi:M\times\PP^r\dashrightarrow N$ factors meromorphically through $M$.
\end{lemma}
\begin{proof}
It suffices to show that $\dd\Phi$ kills every tangent vector along a projective fibre wherever $\Phi$ is holomorphic. If it failed to do so we should find a rational curve in $N$ on which $\det T_N$ has positive degree.

Suppose, then, that on some open set the derivative is nonzero in a fibre direction. By dominance we can choose a point $x$ of this set at which $\dd\Phi$ is surjective, and we may suppose that the fibre through $x$ meets the indeterminacy locus in codimension at least two, since the latter has codimension at least two in the product.

A general line $\ell$ through $x$ in this fibre misses the indeterminacy locus, and the restriction of the map to this line has nonzero derivative at $x$. Indeed, projection from $x$ sends the indeterminacy set in the fibre to a proper closed subset of the space of directions, and the directions killed by $\dd\Phi$ form a proper linear subspace.

Put $n=\dim N$. Along $\ell$ the bundle $T_{M\times\PP^r}$ is generated by its sections, for the summand coming from $M$ is trivial and $T_{\PP^r}$ is globally generated. We can therefore choose $n-1$ sections whose images under $\dd\Phi$ at $x$ complement the image of $T_x\ell$. Wedging their images with the differential of $\Phi|_\ell$ we obtain a map
\[
                    \OO_\ell(2)=T_\ell\longrightarrow(\Phi|_\ell)^*\det T_N
\]
which is nonzero at $x$. The target would thus have degree at least two, whereas by hypothesis it has degree zero.

It follows that $\Phi$ is constant wherever defined on each fibre, since the complement of a proper analytic subset of $\PP^r$ is connected. If we choose a constant section $M\times\{p\}$ meeting the holomorphic locus, the component of the restricted graph dominating $M$ is proper and generically one-to-one over $M$. It therefore defines a meromorphic map $M\dashrightarrow N$ whose pullback agrees with $\Phi$ on a dense open set.
\end{proof}

\begin{theorem}\label{cancel}
Stably bimeromorphic complex six-spheres are bimeromorphic and have identical barcodes.
\end{theorem}
\begin{proof}
Given a bimeromorphism $X\times\PP^r\dashrightarrow X'\times\PP^s$, compose it with the projection to $X'$ and compose its inverse with the projection to $X$. Since both targets have vanishing second cohomology, Lemma~\ref{lines} gives meromorphic maps $X\dashrightarrow X'$ and $X'\dashrightarrow X$. Composing on the products shows that the two maps are inverse to one another on dense open sets.

By analytic weak factorisation \cite[Theorem~0.3.1]{AKMW} we can pass from $X$ to $X'$ by smooth blow-ups and blow-downs. In dimension three the only centres that matter are points and smooth curves, whose barcodes consist entirely of dots. The blow-up formula \cite{StBl} therefore leaves the multiplicity of every zigzag of length greater than one unchanged at each step. At the two ends even the dots agree, since each sphere has just the unit and the top class.
\end{proof}

\noindent In particular, if two complex six-spheres had the same barcode modulo $\tau$ but different ranks $d$, they could not be stably bimeromorphic. We do not know whether such a pair exists.

\needspace{14\baselineskip}
\section{Small eigenvalues and the first Fr\"olicher differential}\label{spectra}
\noindent On the six-spheres of Theorem~\ref{main} ten Dolbeault classes give way to two de Rham classes. By varying the differential continuously we can follow the disappearance of the other eight.

Fix a Hermitian metric and, following Popovici \cite{Pop}, put
\[
 d_h=\pbar+h\partial,\qquad \mathcal D_h=d_h+d_h^*,\qquad
 \Delta_h=\mathcal D_h^2,\qquad h\ge0 .
\]
For $h>0$ multiplication by $h^p$ on $(p,q)$-forms conjugates $\dd$ to $d_h$, so that the kernel of $\Delta_h$ computes de Rham cohomology, whereas at $h=0$ it computes Dolbeault cohomology. The jump in dimension tells us how many positive eigenvalues tend to zero. In the four examples considered here the first differential tells us how fast they do so.

\begin{proposition}\label{spec}
Let $M$ be one of $X,Y,Z,H$ constructed from a member $X$ of the $(3,4,\infty)$ period family. In degree $j$ the number of positive eigenvalues of $\Delta_h$ tending to zero as $h\downarrow0$, counted with multiplicity, is
\[
 N_j(M)=\sum\nolimits_{p+q=j}h^{p,q}(M)-b_j(M).
\]
Each such branch has the form $ch^2+O(h^3)$ with $c>0$. There are eight branches in all for each of $X,Y,Z$ and sixty-four for $H$.
\end{proposition}
\begin{proof}
Choose $\epsilon>0$ so that $[-\epsilon,\epsilon]$ meets the spectrum of $\mathcal D_0$ only at zero, and for small $h$ let $P_h$ be the spectral projection of $\mathcal D_h$ onto this interval. As this is also the spectral projection of $\Delta_h$ onto $[0,\epsilon^2]$, it preserves total degree.

The operators $\mathcal D_h$ are self-adjoint and elliptic on the common Sobolev domain $H^1$, have compact resolvent and depend analytically on $h$. Integrating the resolvent round the circle of radius $\epsilon$ we therefore obtain an analytic family of finite-rank projections $P_h$. In degree $j$ the rank is constant and hence equal to its value $\sum_{p+q=j}h^{p,q}(M)$ at zero. Subtracting the dimension of the kernel for $h>0$ gives $N_j(M)$.

To find the rate of approach to zero we can work on a fixed finite-dimensional space. If we project an orthonormal basis of $\ker\mathcal D_0$ by $P_h$ and orthonormalise again, degree by degree, the resulting basis varies analytically for small real $h$. In this basis the matrix of $\mathcal D_h$ on $\operatorname{im}P_h$ vanishes at zero and has derivative
\[
 B=P_0(\partial+\partial^*)P_0\big|_{\ker\mathcal D_0}.
\]
The terms obtained by differentiating the basis vanish, since $\mathcal D_0$ is self-adjoint and kills the original basis. Now on $\pbar$-harmonic representatives the effect of applying $\partial$ and projecting back to harmonic forms is precisely that of the first Fr\"olicher differential $d_1$. Thus $B=d_1+d_1^*$, and on our finite-dimensional space
\[
          \Delta_h=h^2 B^2+O(h^3).
\]

By finite-dimensional Hodge theory the kernel of $B^2$ is $E_2$, and since in all four examples $E_2=E_\infty$, this kernel in degree $j$ already has dimension $b_j(M)$. For $h>0$ precisely this many eigenvalues of $\Delta_h$ are identically zero. The remaining eigenvalues on our space therefore correspond to the positive eigenvalues $c$ of $B^2$, and the min--max principle applied to $h^{-2}\Delta_h=B^2+O(h)$ gives the asserted estimate.
\end{proof}

\noindent Each horizontal arrow contributes once at its source and once at its target, so that the total equals the number of arrows counted in both orientations. The metric may affect the coefficients $c$ but leaves the count unchanged.

\begin{center}
\begin{minipage}{\linewidth}\centering
\begin{tikzpicture}[x=.89cm,y=.19cm]
\foreach \j/\N in {1/1,2/2,3/5,4/9,5/10,6/10,7/10,8/9,9/5,10/2,11/1}{
 \fill[sea] (\j-.275,0) rectangle (\j+.275,\N);
 \node[above,font=\footnotesize] at (\j,\N){\N};
 \node[below,font=\footnotesize] at (\j,0){\j};}
\draw[ink] (.4,0)--(11.6,0);
\node[right,font=\footnotesize] at (11.7,-.8){$j$};
\node[anchor=east,font=\small] at (.4,8){$N_j(H)$};
\end{tikzpicture}

\parbox{.94\linewidth}{\small\textsc{Figure 3.} The counts $N_j(H)$ by degree. For each of $X,Y,Z$ the counts in degrees one through five are $1,2,2,2,1$, whereas on standard projective space they all vanish.}
\end{minipage}
\end{center}

\linespread{1.10}\selectfont
\needspace{33\baselineskip}
\phantomsection\label{inputs}
\pdfbookmark[0]{Bibliographical notes}{bibliography}
\section*{Bibliographical notes}
\noindent The calculation of Theorem~\ref{main} can be approached in two ways. In Section~\ref{geom} we begin with the period matrix and the three fillings of \cite{AC}, to which we refer throughout by the numbering of the 108-page version whose main text begins on p.~3. For the circle action, the cusp and the recognition of the smooth sphere we follow \cite[Theorem~1.1 and Sections~3--7]{LMV}, where the surfaces we denote by $S_3,S_4$ are called $S_1,S_2$.

In Section~\ref{higherorders} we begin with the elliptic surface of Engel \cite{Engel} and allow the changes of multiplicity introduced by Viaclovsky \cite{Via}. In both constructions we can recognise the line of invariant differentials by the fact that they annihilate a vertical field, and so can carry out the calculation without identifying the two parameters. The logarithmic transformations used in Theorem~\ref{infinite} are to be distinguished from Viaclovsky's construction by combs \cite[Theorem~1.1]{Combs}, which gives complex six-spheres with $h^{0,1}=2m+1$ for $m\ge12$.

\sub{The underlying smooth manifolds}For the identifications of the underlying smooth manifolds we use \cite[Theorem~2.1.1 and Section~5.7]{Planes}, \cite[Theorem~1.1]{LLZ} and \cite[Theorem~1.1]{LXX}. The obstruction to taming on the punctured sphere and on the space of pairs applies to any complex six-sphere, by the local extension argument of Section~\ref{smooth}, where we explain its relation to \cite{Miy,FT,AO}. For the Oka property in Theorem~\ref{pencil} we use \cite[Theorem~1.2]{DGKX} with the standard gluing of Section~\ref{geom}.

\sub{Barcodes and direct images}For the passage from forms to zigzags and the blow-up calculation we use \cite{St,StBl}, and for open manifolds the analytic scissors realisation of \cite[Theorems B and C]{KLLM}. The independence assertion in Theorem~\ref{infinite} uses the presentation by compact manifolds and blow-ups in \cite[Theorem~A]{KLLM}. Our calculation at the nonnormal fibre takes as its starting point the nonvanishing proved in \cite[Theorem~10.5]{AC} and the distinction drawn in \cite[Proposition~8.6]{LMV} between the fibre of a direct image and the length of its stalk.

\begingroup
\rightskip=0pt plus 4em
\phantomsection\label{thanksnote}
\pdfbookmark[0]{Acknowledgments}{acknowledgments}
\section*{Acknowledgments}
\noindent Lupercio's work was supported by the Simons Foundation under grant \mbox{SFI-MPS-T-Institutes-00007697} and by the Ministry of Education and Science of the Republic of Bulgaria under grant \mbox{DO1-239/10.12.2024}. The author thanks Cinvestav for sabbatical leave, during which most of this work was performed, and the Institute for the Mathematical Sciences of the Americas (IMSA) at the University of Miami for hospitality and support during the preparation of this work.

\section*{Declaration of Generative AI and AI-Assisted Technologies}
All mathematical ideas, results, and proof strategies in this work are solely those of the authors. During the preparation of this manuscript, the authors used ChatGPT Astra 6.1 for transcribing handwritten notes into \LaTeX, proofreading, checking proofs, auditing bibliographic consistency, and assisting with specific symbolic calculations. All transcriptions, proofs, computations, references, and textual edits were independently verified by the authors, who take full responsibility for the mathematical accuracy and content of the publication.

\endgroup
\begingroup
\fontsize{9.4}{10.25}\selectfont
\clearpage
\phantomsection\label{refs}
\pdfbookmark[0]{References}{references}

\endgroup

\par\addvspace{14pt}
\needspace{188pt}
\pdfbookmark[0]{Authors' addresses}{addresses}
\begingroup
\fontsize{8.5}{8.7}\selectfont
\newcommand{\addressblock}[3]{%
  \begin{minipage}[t]{.478\textwidth}\raggedright
  \textsc{#1}\par\vspace{2pt}#2\par
  \href{mailto:#3}{\texttt{#3}}%
  \end{minipage}}
\noindent\addressblock{Ludmil Katzarkov}
{Simons Center for Geometry and Physics\\
	Stony Brook University\\
	Stony Brook, NY 11794, USA}
{l.katzarkov@miami.edu}\hfill
\addressblock{Kyoung-Seog Lee}
 {Department of Mathematics\\Pohang University of Science and Technology (POSTECH)\\77 Cheongam-Ro, Nam-Gu, Pohang\\Gyeongbuk 37673, Republic of Korea}
 {kyoungseog@postech.ac.kr}\par
\vspace{13pt}
\noindent\addressblock{Ernesto Lupercio}
 {Departamento de Matemáticas\\Centro de Investigación y de Estudios Avanzados del Instituto Politécnico Nacional (Cinvestav-IPN)\\Ciudad de México, México}
 {lupercio@math.cinvestav.mx}\hfill
\addressblock{Laurent Meersseman}
 {LAREMA, UMR CNRS 6093\\Universit\'e d'Angers\\2 boulevard Lavoisier\\49045 Angers Cedex 01, France}
 {laurent.meersseman@univ-angers.fr}\par
\vspace{11pt}
{\centering
\textsc{Alberto Verjovsky}\par\vspace{2pt}
Instituto de Matemáticas, Unidad Cuernavaca\\
Universidad Nacional Autónoma de México (UNAM)\\
Cuernavaca, México\par}
\endgroup
\end{document}